\documentclass{amsart}

\usepackage[utf8]{inputenc}
\usepackage{amsthm}
\usepackage{ragged2e}
\usepackage[english]{babel}

\usepackage{amsmath}

\usepackage{dsfont}
\usepackage{bbm}

\usepackage{amssymb}
\usepackage[utf8]{inputenc}
\usepackage{hyperref}
\hypersetup{
    colorlinks=true,
    linkcolor=blue,
    citecolor=blue,
    urlcolor=blue,
    pdfauthor={Juan Flores Torres},
    pdftitle={Moduli space of bi-invariant metrics}
}
\usepackage{tikz-cd} 
\usepackage{stmaryrd}
\usepackage{needspace}

\usepackage{enumitem}

\setlist[enumerate,1]{label=\roman*)}

\newcommand{\PartSize}{\LARGE}

\makeatletter
\renewcommand{\part}{%
  \@startsection{part}{0}%
  {\z@}%
  {\linespacing\@plus\linespacing}%
  {.5\linespacing}%
  {\normalfont\bfseries\raggedright\PartSize}%
}
\makeatother

\makeatletter
\renewcommand{\@secnumfont}{\bfseries}
\makeatother

\newtheorem{Thm}{Theorem}[subsection]

\newtheorem{Def}[Thm]{Definition}

\newtheorem{Prop}[Thm]{Proposition}

\newtheorem{Lema}[Thm]{Lemma}

\newtheorem{Coro}[Thm]{Corollary}

\newtheorem{Rem}[Thm]{Remark}

\newtheorem{Mthm}{Structure of the moduli space}

\newcommand{\PartFontSize}{15pt}
\newcommand{\PartLineSpacing}{19pt}

\makeatletter
\renewcommand{\part}{%
  \@startsection{part}{0}%
  {\z@}%
  {\linespacing\@plus\linespacing}%
  {.5\linespacing}%
  {\normalfont\bfseries\raggedright
   \fontsize{\PartFontSize}{\PartLineSpacing}\selectfont}%
}
\makeatother

\title{Moduli Space of Super Harish--Chandra Pairs, Superlinear Geometric Sructures  and Lorentz Supertransformations}
\author[J. Flores Torres]{Juan Flores Torres}
\address[J. Flores Torres]{Instituto de Matemáticas UNAM, México}
\email{juan.flores@ciencias.unam.mx}
\thanks{Supported by Secihti scholarship No. 848752.}

\date{\today}

\subjclass[2010]{58A50, 22E43, 17B40}
\keywords{Moduli space, Lie supergroups, Lorentz Supertransformations, Super Harish-Chandra Pairs}

\begin{document}

\pagestyle{plain}

\title{Moduli Space of Super Harish--Chandra Pairs, Superlinear Geometric Structures  and Lorentz Supertransformations}

\maketitle

\begin{abstract}

It is well known that the category of Lie supergroups is equivalent to
the category of super Harish--Chandra pairs. In this work, we introduce
the moduli space $\mathrm{HC}(G_{0},\mathfrak{g})$ of isomorphism classes of super Harish--Chandra pair structures on a
Lie group \(G_{0}\) and a Lie superalgebra
\(\mathfrak{g}=\mathfrak{g}_{0}\oplus\mathfrak{g}_{1}\), where
\(\mathfrak{g}_{0}=\operatorname{Lie}(G_{0})\). We prove that, when
\(G_{0}\) is connected, this space is either empty or consists of a
single point, whereas for disconnected groups it may exhibit a more
complicated topology. Using the characterization of superlinear and superbilinear
morphisms, we develop the notions of a metric, a quadratic superform,
and a superlinear isometry on \(\mathbb{R}^{k|k}\). For the geometric
model $\bigl(\mathbb{R}^{k|k},\mathbf{Q}_{B}\bigr),$ we construct a natural super Harish--Chandra pair structure associated
with the orthogonal group \(O(B_{\mathrm{red}})\). In particular, we
prove that $\mathrm{HC}\bigl(
O(B_{\mathrm{red}}),\mathfrak{o}(\mathbf{Q}_{B})
\bigr)
\neq\varnothing.$ Finally, we apply these constructions to the Lorentz group \(O(1,3)\)
and the Minkowski superspacetime $\mathbb{M}^{4|4}
=
\bigl(\mathbb{R}^{4|4},\mathbf{Q}_{\eta}\bigr).$ We prove that $\mathrm{HC}\bigl(
O(1,3),\mathfrak{o}(\mathbf{Q}_{\eta})
\bigr)$ consists of exactly two points. One determines the natural structure,
which acts on \(\mathbb{M}^{4|4}\) by global and infinitesimal
superlinear isometries. The other determines an exotic structure that
does not admit a faithful action of this type, but does admit an action
extending the classical Lorentz action and preserving the causal
structure of Minkowski superspace.

\end{abstract}

\tableofcontents

\section{Introduction}
During the second half of the nineteenth century, the work of Sophus
Lie and Felix Klein contributed decisively to shaping the way in which
a considerable part of modern geometry would develop. Their
perspective shifted the emphasis from geometric objects considered in
isolation to the transformations acting on a space and the properties
that remain invariant under such transformations; see
\cite{JiPapadopoulos}. In particular, Klein's Erlangen program placed
the action of transformation groups at the center of the study of
geometries.

This perspective proved remarkably fruitful in both mathematics and
physics. One of its most significant manifestations is found in
Noether's theorems, which establish a fundamental relationship between
continuous symmetries and conservation laws; see
\cite{KosmannSchwarzbachNoether}. It also played a central role in the
development of quantum mechanics, notably in Weyl's systematic use of
group theory to study quantum symmetries and their representations;
see \cite{WeylGroups}. These developments may be understood as part of
a broader structural and ontological perspective, according to which
a geometric or physical object is understood through its symmetries
and invariants. The present work is situated within this perspective
and seeks to explore its scope in the category of supermanifolds by
extending it to the supergeometric context.

Within supergeometry, there is an ongoing interest in extending certain
classical geometric theories to supersymmetric versions, as occurs,
for example, in Manin's extension of Penrose's twistor theory; see
\cite{Manin}. Since certain Lie groups play a central role in these
classical theories, it is natural to ask about their possible
extensions to Lie supergroups.

In geometry, Lie groups describe global symmetries, whereas their Lie
algebras describe infinitesimal symmetries. Lie supergroups and Lie
superalgebras play the corresponding roles in supergeometry: Lie
supergroups describe the global symmetries of a superspace,
while their Lie superalgebras encode its infinitesimal symmetries. The
essential new feature is that the odd part of a Lie superalgebra
describes infinitesimal symmetries that reverse parity.

It is well known that the category of Lie supergroups is
equivalent to the category of super Harish--Chandra pairs; see
\cite{Kostant,Vishnyakova}. This equivalence allows us to study a Lie
supergroup in terms of three pieces of data: $$
(G_{0},\mathfrak{g},\sigma),$$ where \(G_{0}\) is an ordinary Lie group and $\mathfrak{g}=\mathfrak{g}_{0}\oplus\mathfrak{g}_{1}$ is a Lie
superalgebra whose even part satisfies $\mathfrak{g}_{0}
=
\operatorname{Lie}(G_{0}),$ and $\sigma:
G_{0}
\longrightarrow
\operatorname{Aut}(\mathfrak{g})$ is a representation satisfying
\[
\left.\sigma(g)\right|_{\mathfrak{g}_{0}}
=
\operatorname{Ad}_{G_{0}}(g),
\qquad
(d\sigma)_{e}
=
\operatorname{ad}.
\]

In this work, we address, through the language of super
Harish--Chandra pairs, the problem of constructing Lie supergroups
whose reduced Lie group is \(G_{0}\). Once \(G_{0}\) and
\(\mathfrak{g}\) are fixed, there may still be freedom in the choice
of the representation \(\sigma\). This leads to the following
question: how many super Harish--Chandra pair structures can be
constructed from \(G_{0}\) and \(\mathfrak{g}\), up to isomorphism?

Motivated by this question, we introduce the
\textit{moduli space of isomorphism classes of super Harish--Chandra
pair structures}
\[
\mathrm{HC}(G_{0},\mathfrak{g}).
\]
This definition is relevant because a fixed pair
\((G_{0},\mathfrak{g})\) may admit distinct super Harish--Chandra pair
structures when \(G_{0}\) is disconnected. To describe this moduli
space, we first define the space of super Harish--Chandra pair
structures by
\[
\widetilde{\mathrm{HC}}(G_{0},\mathfrak{g})
:=
\left\{
\sigma:
G_{0}
\longrightarrow
\operatorname{Aut}(\mathfrak{g})
\;\middle|\;
\begin{array}{l}
\sigma\text{ is a representation},\\
\left.\sigma(g)\right|_{\mathfrak{g}_{0}}
=
\operatorname{Ad}_{G_{0}}(g),\\
(d\sigma)_{e}
=
\operatorname{ad}
\end{array}
\right\}.
\]

We define an equivalence relation on this space using the notion of
isomorphism of super Harish--Chandra pairs. More precisely, we write $\sigma\sim\sigma'$ if and only if there exist
\[
\Phi\in\operatorname{Aut}(G_{0}),
\qquad
\phi=\phi_{0}\oplus\phi_{1}
\in\operatorname{Aut}(\mathfrak{g}),
\]
such that $\phi_{0}
=
(d\Phi)_{e}$ and $\phi\circ\sigma(g)
=
\sigma'\bigl(\Phi(g)\bigr)\circ\phi$ for every \(g\in G_{0}\). The moduli space is then defined as the
quotient space
\[
\mathrm{HC}(G_{0},\mathfrak{g})
:=
\widetilde{\mathrm{HC}}(G_{0},\mathfrak{g})/\sim.
\] For a representation $\sigma_{e}:
(G_{0})_{e}
\longrightarrow
\mathrm{GL}(\mathfrak{g})_{0},$ we denote by $\mathrm{E}(\sigma_{e},G_{0})$ the set of all representations of \(G_{0}\) extending
\(\sigma_{e}\), that is,
\[
\mathrm{E}(\sigma_{e},G_{0})
:=
\left\{
\widetilde{\sigma}:
G_{0}
\longrightarrow
\mathrm{GL}(\mathfrak{g})_{0}
\;\middle|\;
\begin{array}{l}
\widetilde{\sigma}\text{ is a representation},\\
\left.\widetilde{\sigma}\right|_{(G_{0})_{e}}
=
\sigma_{e}
\end{array}
\right\}.
\]
Here, \(\mathrm{GL}(\mathfrak{g})_{0}\) denotes the group of
parity-preserving linear automorphisms of the underlying superspace of
\(\mathfrak{g}\).

Since the elements of
\(\widetilde{\mathrm{HC}}(G_{0},\mathfrak{g})\) integrate the
infinitesimal representation
\[
\operatorname{ad}:
\mathfrak{g}_{0}
\longrightarrow
\operatorname{Der}(\mathfrak{g})_{0},
\]
Lie's second theorem shows that their existence and uniqueness are
closely related to the topology of \(G_{0}\). If \(G_{0}\) is simply
connected, the infinitesimal representation integrates uniquely and,
therefore, there exists a unique super Harish--Chandra pair structure.
If \(G_{0}\) is connected but not simply connected, such an
integration may fail to exist; when it exists, it is unique.

The situation is richer when \(G_{0}\) is disconnected. In this case,
the identity component \((G_{0})_{e}\) may or may not admit a super
Harish--Chandra pair structure. If it admits one, represented by
\[
\sigma_{e}
\in
\widetilde{\mathrm{HC}}
\bigl((G_{0})_{e},\mathfrak{g}\bigr),
\]
then the possible structures on \(G_{0}\) arise from those extensions
of \(\sigma_{e}\) to the whole group that preserve the Lie
superalgebra structure and whose restriction to the even part
coincides with the adjoint representation of \(G_{0}\).

\Needspace{8\baselineskip}
\begin{Mthm}
Let \(G_{0}\) be a Lie group, and let $\mathfrak{g}
=
\mathfrak{g}_{0}\oplus\mathfrak{g}_{1}$ be a Lie superalgebra such that $\mathfrak{g}_{0}
=
\operatorname{Lie}(G_{0}).$ Then the following statements hold:
\begin{enumerate}
\item If \(G_{0}\) is simply connected, then $\mathrm{HC}(G_{0},\mathfrak{g})$     consists of a single point.

\item If \(G_{0}\) is connected but not simply connected, then $\mathrm{HC}(G_{0},\mathfrak{g})$ is either empty or consists of a single point.

\item Suppose that \(G_{0}\) is disconnected. If $\mathrm{HC}
    \bigl((G_{0})_{e},\mathfrak{g}\bigr)
    =
    \varnothing,$ then
    \[
    \mathrm{HC}(G_{0},\mathfrak{g})
    =
    \varnothing.
    \]
    Otherwise, fix $\sigma_{e}
    \in
    \widetilde{\mathrm{HC}}
    \bigl((G_{0})_{e},\mathfrak{g}\bigr).$ Then
    \[
    \widetilde{\mathrm{HC}}(G_{0},\mathfrak{g})
    =
    \left\{
    \widetilde{\sigma}
    \in
    \mathrm{E}(\sigma_{e},G_{0})
    \;\middle|\;
    \begin{array}{l}
    \widetilde{\sigma}(g)
    \in
    \operatorname{Aut}(\mathfrak{g}),\\
    \left.
    \widetilde{\sigma}(g)
    \right|_{\mathfrak{g}_{0}}
    =
    \operatorname{Ad}_{G_{0}}(g)
    \text{ for every }g\in G_{0}
    \end{array}
    \right\}.
    \]
    Consequently, $\mathrm{HC}(G_{0},\mathfrak{g})
    =
    \widetilde{\mathrm{HC}}(G_{0},\mathfrak{g})/\sim,$ and this quotient may have a nontrivial topology.
\end{enumerate}
\end{Mthm}

The third case is illustrated in greater detail by the examples in
Section~\ref{examples}. Several questions concerning the structure and
topology of this moduli space when \(G_{0}\) is disconnected remain to
be studied. For instance, under what conditions is
\[
\mathrm{HC}(G_{0},\mathfrak{g})
\]
infinite? Is it always contractible? We leave these questions for
future work. At this point, a second question arises, which determines
the direction of the remainder of this work: can distinct points of $\mathrm{HC}(G_{0},\mathfrak{g})$ give rise to different actions and supergeometric structures?

To answer this question, we focus on a framework that we also develop
in this work and call the \textit{superlinear geometry} of the
supermanifold \(\mathbb{R}^{k|k}\). Our construction is based on the
results of Adolfo Sánchez Valenzuela and Ramón Peniche concerning
superlinear and superbilinear morphisms; see \cite{PenOasv,OASV}.

Let
\[
\boldsymbol{X}
=
(x^{1},\ldots,x^{n})^{\top},
\qquad
\boldsymbol{\Theta}
=
(\theta^{1},\ldots,\theta^{n})^{\top}
\]
denote the canonical linear coordinates on
\(\mathbb{R}^{n|n}\), and let
\[
\boldsymbol{Y}
=
(y^{1},\ldots,y^{m})^{\top},
\qquad
\boldsymbol{\Xi}
=
(\xi^{1},\ldots,\xi^{m})^{\top}
\]
denote those on \(\mathbb{R}^{m|m}\). A morphism $L:
\mathbb{R}^{m|m}
\longrightarrow
\mathbb{R}^{n|n}$ is superlinear if there exists a matrix $A_{L}
\in
\operatorname{Mat}_{n\times m}(\mathbb{R})$ such that
\[
L^{*}(\boldsymbol{X})
=
A_{L}\boldsymbol{Y},
\qquad
L^{*}(\boldsymbol{\Theta})
=
A_{L}\boldsymbol{\Xi}.
\]
In this case, the reduced morphism $L_{\mathrm{red}}:
\mathbb{R}^{m}
\longrightarrow
\mathbb{R}^{n}$ is precisely the linear transformation represented by \(A_{L}\). Similarly, a morphism $B:
\mathbb{R}^{k|k}\times\mathbb{R}^{k|k}
\longrightarrow
\mathbb{R}^{1|1}$ is superbilinear if, in the canonical linear coordinates $\{
\boldsymbol{X},\boldsymbol{\Theta};
\boldsymbol{Y},\boldsymbol{\Xi}
\}$ on the product and \(\{x,\theta\}\) on \(\mathbb{R}^{1|1}\), there
exists a matrix $A_{B}
\in
\operatorname{Mat}_{k\times k}(\mathbb{R})$ such that\[
B^{*}(x)
=
\boldsymbol{X}^{\top}A_{B}\boldsymbol{Y}
+
\boldsymbol{\Theta}^{\top}A_{B}\boldsymbol{\Xi} \ \ \text{and} \ \ B^{*}(\theta)
=
\boldsymbol{X}^{\top}A_{B}\boldsymbol{\Xi}
+
\boldsymbol{\Theta}^{\top}A_{B}\boldsymbol{Y}.
\]
The reduced morphism $B_{\mathrm{red}}:
\mathbb{R}^{k}\times\mathbb{R}^{k}
\longrightarrow
\mathbb{R}$ is then the bilinear form represented by \(A_{B}\).

Based on these results, we introduce the notion of a
\textit{quadratic superform}. To every superbilinear morphism \(B\), we
associate the morphism
\[
\mathbf{Q}_{B}:
\mathbb{R}^{k|k}
\longrightarrow
\mathbb{R}^{1|1}
\]
obtained by composing \(B\) with the diagonal morphism. In coordinates,
it is given by \[
\mathbf{Q}_{B}^{*}(x)
=
\boldsymbol{X}^{\top}A_{B}\boldsymbol{X}
+
\boldsymbol{\Theta}^{\top}A_{B}\boldsymbol{\Theta}  \ \ \text{and} \ \
\mathbf{Q}_{B}^{*}(\theta)
=
\boldsymbol{X}^{\top}A_{B}\boldsymbol{\Theta}
+
\boldsymbol{\Theta}^{\top}A_{B}\boldsymbol{X}.
\]
When \(A_{B}\) is symmetric, the anticommutativity of the odd
coordinates implies that
\[
\boldsymbol{\Theta}^{\top}A_{B}\boldsymbol{\Theta}
=
0,
\qquad
\boldsymbol{\Theta}^{\top}A_{B}\boldsymbol{X}
=
\boldsymbol{X}^{\top}A_{B}\boldsymbol{\Theta}.
\]
Therefore,
\[
\mathbf{Q}_{B}^{*}(x)
=
\boldsymbol{X}^{\top}A_{B}\boldsymbol{X},
\qquad
\mathbf{Q}_{B}^{*}(\theta)
=
2\boldsymbol{X}^{\top}A_{B}\boldsymbol{\Theta}.
\]

When \(A_{B}\) is symmetric and nonsingular, one of the central
proposals of this work is to consider the geometric models
\[
(\mathbb{R}^{k|k},B)
\qquad\text{and}\qquad
(\mathbb{R}^{k|k},\mathbf{Q}_{B}),
\]
in which \(B\) and \(\mathbf{Q}_{B}\), respectively, play the role of
metric-type supergeometric structures. It is worth emphasizing that
this notion of a superbilinear morphism differs from the usual notion
of an even nondegenerate supersymmetric bilinear form on a supervector space. In the latter case, the restriction to the even
subspace is symmetric, the restriction to the odd subspace is
symplectic, and the mixed terms vanish; see, for example,
\cite[Section~7.3]{Varadarajan}. By contrast, the superbilinear
morphisms considered here take values in the supermanifold
\(\mathbb{R}^{1|1}\) and therefore possess both an even and an odd
component.

At first sight, these two models might appear to be equivalent, by
analogy with the classical setting, where a symmetric bilinear form
can be recovered from its associated quadratic form, and vice versa.
However, a substantial difference between them emerges when we study
the symmetries they admit.

A \(B\)-\emph{global isometry} of
\((\mathbb{R}^{k|k},B)\) is a superlinear diffeomorphism
\[
L:
\mathbb{R}^{k|k}
\longrightarrow
\mathbb{R}^{k|k}
\]
satisfying $B
=
B\circ(L\times L).$ Similarly, \(L\) is a
\(\mathbf{Q}_{B}\)-\emph{global isometry} of
\((\mathbb{R}^{k|k},\mathbf{Q}_{B})\) if
\[
\mathbf{Q}_{B}
=
\mathbf{Q}_{B}\circ L.
\]
In both cases, the superlinearity of \(L\) implies that there exists a
matrix
\[
M\in O(B_{\mathrm{red}})
\]
such that
\[
L^{*}(\boldsymbol{X})
=
M\boldsymbol{X},
\qquad
L^{*}(\boldsymbol{\Theta})
=
M\boldsymbol{\Theta}.
\]
Therefore, the two models have the same group of global superlinear
isometries, given by the ordinary Lie group $\bigl(
O(B_{\mathrm{red}}),
\mathcal{C}_{O(B_{\mathrm{red}})}^{\infty}
\bigr).$ The difference between the two models appears when their infinitesimal
linear isometries are considered. Let
\[
V
=
V_{0}+V_{1}
\in
\operatorname{Der}(\mathcal{R}^{k|k})
\]
be a linear vector superfield, and let \(\widehat{V}\) denote its natural extention to
\(\mathbb{R}^{k|k}\times\mathbb{R}^{k|k}\). We say that \(V\) is a
\(B\)-\emph{infinitesimal isometry} if
\[
\widehat{V}\bigl(B^{*}(x)\bigr)
=
0,
\qquad
\widehat{V}\bigl(B^{*}(\theta)\bigr)
=
0.
\]
Similarly, \(V\) is a
\(\mathbf{Q}_{B}\)-\emph{infinitesimal isometry} if
\[
V\bigl(\mathbf{Q}_{B}^{*}(x)\bigr)
=
0,
\qquad
V\bigl(\mathbf{Q}_{B}^{*}(\theta)\bigr)
=
0.
\]

Although their groups of global superlinear isometries coincide, their
infinitesimal isometries are different. Indeed, the model $(\mathbb{R}^{k|k},B)$ admits no nonzero odd infinitesimal linear isometries, whereas $(\mathbb{R}^{k|k},\mathbf{Q}_{B})$ does admit such isometries. This distinction shows that the two models
are not equivalent from the viewpoint of their infinitesimal
isometries. For this reason, throughout the remainder of this work we
adopt $(\mathbb{R}^{k|k},\mathbf{Q}_{B})$ as our principal geometric model: the presence of nontrivial odd
infinitesimal isometries is a genuinely supergeometric feature with no
counterpart in ordinary geometry.

The infinitesimal linear isometries of
\((\mathbb{R}^{k|k},\mathbf{Q}_{B})\) form a Lie superalgebra, which we
denote by
\[
\mathfrak{o}(\mathbf{Q}_{B}).
\]
For a symmetric and nonsingular matrix \(A_{B}\), this Lie
superalgebra has dimension
\[
\dim\mathfrak{o}(\mathbf{Q}_{B})
=
\frac{k(k-1)}{2}
\mathrel{\Big|}
\frac{k(k-1)}{2}.
\]
More precisely, its even part is identified with
\(\mathfrak{o}(B_{\mathrm{red}})\), while its odd part is identified,
as a vector space, with
\(\Pi\mathfrak{o}(B_{\mathrm{red}})\).

Thus, the ordinary group of global superlinear isometries captures
only the even global symmetries of the model, whereas
\(\mathfrak{o}(\mathbf{Q}_{B})\) also contains its odd infinitesimal
isometries. The super Harish--Chandra pair formalism provides the
natural framework for combining these two levels of symmetry. This
allows us to connect the superlinear geometry developed here with the
classification problem introduced in the first part of the article.

It is therefore natural to study the moduli space
\[
\mathrm{HC}\bigl(
O(B_{\mathrm{red}}),
\mathfrak{o}(\mathbf{Q}_{B})
\bigr).
\]
More precisely, we construct a representation $\sigma_{B}:
O(B_{\mathrm{red}})
\longrightarrow
\operatorname{Aut}\bigl(\mathfrak{o}(\mathbf{Q}_{B})\bigr)$ which, under the preceding identifications, is given by
\[
\sigma_{B}(M)
\bigl(
P_{0}+\Pi P_{1}
\bigr)
=
\operatorname{Ad}_{O(B_{\mathrm{red}})}(M)(P_{0})
+
\Pi\operatorname{Ad}_{O(B_{\mathrm{red}})}(M)(P_{1}),
\]
where $P_{0},P_{1}
\in
\mathfrak{o}(B_{\mathrm{red}}).$ We prove that
\[
\bigl(
O(B_{\mathrm{red}}),
\mathfrak{o}(\mathbf{Q}_{B}),
\sigma_{B}
\bigr)
\]
is a super Harish--Chandra pair. Consequently, $\mathrm{HC}\bigl(
O(B_{\mathrm{red}}),
\mathfrak{o}(\mathbf{Q}_{B})
\bigr)
\neq
\varnothing.$ 

At this point, we have shown that, within the framework of superlinear
geometry, every orthogonal group \(O(p,q)\), regardless of its
signature, admits a natural supersymmetrization. Some of these groups
play a fundamental role in both mathematics and physics. This raises
the general problem of studying the moduli space
\[
\mathrm{HC}\bigl(
O(B_{\mathrm{red}}),
\mathfrak{o}(\mathbf{Q}_{B})
\bigr).
\]
Although the classification of this space for a bilinear form of
arbitrary signature is an interesting problem in its own right, in
this work we focus on the Lorentz group \(O(1,3)\), owing to its
central role in relativity and quantum field theory.

We consider the superbilinear morphism $\eta:
\mathbb{R}^{4|4}\times\mathbb{R}^{4|4}
\longrightarrow
\mathbb{R}^{1|1}$ associated with the Lorentz matrix
\[
\mathbf{L}
=
\begin{pmatrix}
-1&0&0&0\\
0&1&0&0\\
0&0&1&0\\
0&0&0&1
\end{pmatrix}.
\]
In canonical linear coordinates, this morphism is given by
\[
\eta^{*}(x)
=
\boldsymbol{X}^{\top}\mathbf{L}\boldsymbol{Y}
+
\boldsymbol{\Theta}^{\top}\mathbf{L}\boldsymbol{\Xi}, \ 
\text{and} \ 
\eta^{*}(\theta)
=
\boldsymbol{X}^{\top}\mathbf{L}\boldsymbol{\Xi}
+
\boldsymbol{\Theta}^{\top}\mathbf{L}\boldsymbol{Y}.
\]
We call
\[
\mathbb{M}^{4|4}
:=
\bigl(
\mathbb{R}^{4|4},
\mathbf{Q}_{\eta}
\bigr)
\]
the Minkowski superspace model determined by the quadratic superform
associated with \(\eta\).

The corresponding reduced punctured null cone is
\[
N_{\mathbf{Q}_{\eta}}^{\times}
=
\left\{
p\in\mathbb{R}^{4}-\{0\}
\;\middle|\;
p^{\top}\mathbf{L}p=0
\right\}.
\]
The odd equation defining the null locus identifies its odd directions
with the tangent bundle of \(N_{\mathbf{Q}_{\eta}}^{\times}\).
Therefore, the \textit{punctured null supercone} is the split
subsupermanifold
\[
\mathcal{N}_{\mathbf{Q}_{\eta}}^{\times}
=
\left(
N_{\mathbf{Q}_{\eta}}^{\times},
\bigwedge
\mathcal{T}_{N_{\mathbf{Q}_{\eta}}^{\times}}^{*}
\right)
\subseteq
\mathbb{R}^{4|4},
\]
of dimension \(3|3\).

The Lorentz group \(O(1,3)\) is disconnected and decomposes into four
connected components:
\[
O(1,3)
=
SO^{+}(1,3)
\sqcup
\mathbf{P}SO^{+}(1,3)
\sqcup
\mathbf{T}SO^{+}(1,3)
\sqcup
\mathbf{P}\mathbf{T}SO^{+}(1,3),
\]
represented, respectively, by
\[
\mathbbm{1}_{4},
\qquad
\mathbf{P},
\qquad
\mathbf{T},
\qquad
\mathbf{P}\mathbf{T},
\]
where \(\mathbf{P}\) and \(\mathbf{T}\) denote parity and time
reversal.

This disconnectedness is precisely what makes the corresponding
moduli problem nontrivial. The infinitesimal representation determines
the super Harish--Chandra pair structure on the identity component
\(SO^{+}(1,3)\), but it does not determine how this structure extends
to the components represented by
\(\mathbf{P}\), \(\mathbf{T}\), and
\(\mathbf{P}\mathbf{T}\). We prove that the space of such extensions
is parametrized bijectively by
\[
\widetilde{\mathrm{HC}}\bigl(
O(1,3),
\mathfrak{o}(\mathbf{Q}_{\eta})
\bigr)
\longleftrightarrow
\mathbb{S}^{1}\times\{1,-1\}.
\]
After passing to isomorphism classes under the equivalence relation
induced by compatible automorphisms of \(O(1,3)\) and
\(\mathfrak{o}(\mathbf{Q}_{\eta})\), this family reduces to exactly two
classes:
\[
\mathrm{HC}\bigl(
O(1,3),
\mathfrak{o}(\mathbf{Q}_{\eta})
\bigr)
=
\left\{
[\sigma_{+}],
[\sigma_{-}]
\right\}.
\] These two classes determine two non-isomorphic super
Harish--Chandra pair structures on
\[
\bigl(
O(1,3),
\mathfrak{o}(\mathbf{Q}_{\eta})
\bigr),
\]
and hence, by the equivalence of categories, two non-isomorphic
supersymmetrizations of the Lorentz group.

It is worth emphasizing that this construction differs from the
supersymmetrization leading to the super Poincaré algebra of
Gol'fand--Likhtman and Volkov--Akulov, discussed, for example, in
\cite[Sections~3.2 and~7.4]{Varadarajan}. In the latter construction,
the even part is the Poincaré algebra, while the odd part is a spinor
module whose bracket takes values in the translation subspace. By
contrast, in our construction the even part is
\(\mathfrak{o}(1,3)\), the odd part is modeled on
\(\Pi\mathfrak{o}(1,3)\), and the bracket between odd elements
vanishes. Moreover, no spacetime translations are incorporated into
the Lie superalgebra.

Finally, we show that the two classes $[\sigma_{+}],
 \ 
[\sigma_{-}]$ give rise to different supergeometric behavior through their actions
on \(\mathbb{R}^{4|4}\). The natural structure \(\sigma_{+}\) acts on
\(\mathbb{M}^{4|4}\) by global and infinitesimal superlinear
isometries. By contrast, the exotic structure \(\sigma_{-}\) does not
admit a faithful action that is simultaneously given by global and
infinitesimal superlinear isometries. Nevertheless, we construct a
modified action for \(\sigma_{-}\) that preserves the punctured null
supercone and, consequently, the causal structure of
\(\mathbb{M}^{4|4}\).
\\

In summary, the main contributions of this work are the definition of
the moduli space
\(\mathrm{HC}(G_{0},\mathfrak{g})\) and its description, when
\(G_{0}\) is disconnected, in terms of extension problems for
representations from the identity component to the entire group. We
also introduce the superlinear geometric structures
\[
(\mathbb{R}^{k|k},\mathbf{Q}_{B})
\]
and construct the natural super Harish--Chandra pair associated with
their global and infinitesimal symmetries. In the Lorentzian case, we
define the Minkowski superspacetime model
\[
\mathbb{M}^{4|4}
=
\bigl(\mathbb{R}^{4|4},\mathbf{Q}_{\eta}\bigr)
\]
and its punctured null supercone
\[
\mathcal{N}_{\mathbf{Q}_{\eta}}^{\times}
=
\left(
N_{\mathbf{Q}_{\eta}}^{\times},
\bigwedge
\mathcal{T}_{N_{\mathbf{Q}_{\eta}}^{\times}}^{*}
\right),
\]
which encodes the causal structure of this model. Finally, we apply
the preceding framework to the Lorentz group \(O(1,3)\), compute the
moduli space
\[
\mathrm{HC}\bigl(
O(1,3),
\mathfrak{o}(\mathbf{Q}_{\eta})
\bigr),
\]
and provide a geometric interpretation of its two isomorphism classes,
represented by the natural and exotic structures, through their
respective actions on \(\mathbb{M}^{4|4}\) and their behavior with
respect to its null supercone.
\\

The paper is organized as follows. We begin with the preliminary
Section~\ref{sec:preliminaries}, which establishes the foundations used
throughout the work: real supermanifolds and their morphisms, vector
superfields, the theory of superlinear and superbilinear morphisms
developed by Adolfo Sánchez Valenzuela and Ramón Peniche, Lie
superalgebras, Lie supergroups, Lie supergroup actions, super
Harish--Chandra pairs, and their actions on supermanifolds.

The remainder of the paper is divided into three parts. In
Part~\ref{part:moduli}, we introduce the moduli space of isomorphism
classes of super Harish--Chandra pair structures, study its general
properties, and illustrate its behavior through some examples. In
Part~\ref{part:superlinear-geometry}, we develop the superlinear
geometric structures on \(\mathbb{R}^{k|k}\), analyze their global and
infinitesimal isometries, and construct a natural super
Harish--Chandra pair associated with these geometries. In
Part~\ref{part:lorentz}, we bring together the constructions of the
preceding two parts in the case of the Lorentz group \(O(1,3)\). We
introduce the Minkowski superspace $\mathbb{M}^{4|4}
=
\bigl(\mathbb{R}^{4|4},\mathbf{Q}_{\eta}\bigr),$ compute the moduli space
\[
\mathrm{HC}\bigl(
O(1,3),
\mathfrak{o}(\mathbf{Q}_{\eta})
\bigr),
\]
and study the actions on \(\mathbb{R}^{4|4}\) associated with its two
isomorphism classes. We conclude by comparing the natural and exotic
Lorentz supersymmetrizations and examining how their different global
structures are reflected in the supergeometry and causal structure of
\(\mathbb{M}^{4|4}\). Finally, the paper contains Appendix~\ref{autsuplor}, which provides a
detailed description of the automorphism group of the Lie superalgebra
\(\mathfrak{o}(\mathbf{Q}_{\eta})\).

\section*{Acknowledgments}

First, I would like to express my deepest gratitude to
Dr.~Sergio Andrés Holguín Cardona for welcoming me into the graduate
program and for his constant support, guidance, and assistance with
the institutional aspects of my academic journey.

I am especially grateful to Dr.~Óscar Adolfo Sánchez Valenzuela for
his invaluable guidance in this area of research, for his constant
words of encouragement and motivation, for opening the doors of the
supergeometric world to me, and, above all, for believing in me. I send
him an immense embrace, wherever in the cosmos he may be.

Finally, I would like to thank my family for their immense and
unconditional support. Without them, this work would not have been
possible.

\section{Preliminaries}\label{sec:preliminaries}

We begin by reviewing basic material on supermanifolds that will be used throughout. We work in the category of real supermanifolds in the sense of Berezin~\cite{Berezin,Berezin2}, Leites~\cite{Leites}, and Kostant~\cite{Kostant}.

\subsection{Euclidean Superspaces and Superdomains}

The Euclidean superspace of dimension $m|n$ is the locally ringed
superspace
\[
\mathbb{R}^{m|n}
=
\left(
\mathbb{R}^{m},
\mathcal{R}^{m|n}
\right),
\qquad
\mathcal{R}^{m|n}
=
\mathcal{C}^{\infty}_{\mathbb{R}^{m}}
\otimes
\bigwedge(\mathbb{R}^{n})^{*}.
\]
It constitutes the local model for smooth real supermanifolds. A \emph{superdomain} of dimension $m|n$ is a locally ringed
superspace of the form $\left(
U,
\mathcal{R}^{m|n}\big|_{U}
\right),$ where $U\subseteq\mathbb{R}^{m}$ is an open subset. Let $x^{1},\ldots,x^{m}
\in
\mathcal{C}^{\infty}_{\mathbb{R}^{m}}(U)$ be local coordinates on $U$, and let $\theta^{1},\ldots,\theta^{n}$ be the odd generators associated with a basis of
$(\mathbb{R}^{n})^{*}$. Then
\[
\{x^{1},\ldots,x^{m};\theta^{1},\ldots,\theta^{n}\}
\]
is called a \emph{coordinate system} on the superdomain $\left(
U,
\mathcal{R}^{m|n}\big|_{U}
\right).$

\subsection{Supermanifolds}

A \emph{real supermanifold} of dimension \(m|n\) is a locally ringed
superspace $\mathbf{M}=(M,\mathcal{A}_{M}),$ whose underlying topological space \(M\) is Hausdorff and
second-countable, and which is locally isomorphic to the Euclidean
superspace
\[
\mathbb{R}^{m|n}
=
\left(
\mathbb{R}^{m},
\mathcal{C}^{\infty}_{\mathbb{R}^{m}}
\otimes
\bigwedge(\mathbb{R}^{n})^{*}
\right).
\]
More precisely, for every \(p\in M\), there exist an open neighborhood
\(V\subseteq M\), an open subset \(V_{0}\subseteq\mathbb{R}^{m}\), and
an isomorphism of locally ringed superspaces
\[
\left(
V,
\mathcal{A}_{M}\big|_{V}
\right)
\cong
\left(
V_{0},
\mathcal{C}^{\infty}_{V_{0}}
\otimes
\bigwedge(\mathbb{R}^{n})^{*}
\right).
\] Let $\mathcal{J}_{M}\subseteq\mathcal{A}_{M}$ be the ideal subsheaf
generated by the odd elements. The quotient $\mathcal{A}_{M}/\mathcal{J}_{M}
\cong
\mathcal{C}^{\infty}_{M}$
is the structural sheaf of the underlying smooth manifold $M$ and is
called the \emph{reduction} of $\mathbf{M}$. The canonical projection
is denoted by
\[
\mathcal{A}_{M}\longrightarrow\mathcal{C}^{\infty}_{M},
\qquad
f\longmapsto f_{\mathrm{red}}.
\] A morphism $\phi:\mathbf{M}\longrightarrow\mathbf{N}$ between
\(\mathbf{M}=(M,\mathcal{A}_{M})\) and
\(\mathbf{N}=(N,\mathcal{A}_{N})\) is a morphism of locally ringed
superspaces. Thus, $\phi=(\phi_{\mathrm{red}},\phi^{*}),$ where
\(\phi_{\mathrm{red}}:M\to N\) is smooth and $\phi^{*}:
\mathcal{A}_{N}
\longrightarrow
(\phi_{\mathrm{red}})_{*}\mathcal{A}_{M}$ is a morphism of sheaves of superalgebras that induces local
homomorphisms $\phi_{p}^{*}:
\mathcal{A}_{N,\phi_{\mathrm{red}}(p)}
\longrightarrow
\mathcal{A}_{M,p}$ on the stalks. Equivalently, for every open subset \(U\subseteq N\),
it induces a homomorphism
\[
\phi_{U}^{*}:
\mathcal{A}_{N}(U)
\longrightarrow
\mathcal{A}_{M}\bigl(\phi_{\mathrm{red}}^{-1}(U)\bigr)
\]
compatible with restrictions. A morphism of smooth supermanifolds is completely determined by the
induced morphism of superalgebras on global sections $$\phi_{N}^{*}:
\mathcal{A}_{N}(N)
\longrightarrow
\mathcal{A}_{M}(M).$$ In particular, both the underlying smooth map
\(\phi_{\mathrm{red}}\) and the local pullback morphisms
\(\phi_{U}^{*}\) can be recovered from \(\phi_{N}^{*}\). A simple example that will be used later is the $0|0$-dimensional
supermanifold $(\{p_{0}\},\mathbb{R}).$
For every $p\in M$, the corresponding point morphism $\delta_{p}:
(\{p_{0}\},\mathbb{R})
\longrightarrow
\mathbf{M}$ is defined by $(\delta_{p})_{\mathrm{red}}(p_{0})=p$ and
\[
(\delta_{p})_{U}^{*}(f)
=
\begin{cases}
f_{\mathrm{red}}(p), & p\in U,\\
0, & p\notin U,
\end{cases}
\qquad
f\in\mathcal{A}_{M}(U),
\]
for every open subset $U\subseteq M$.

\subsection{Vector Superfields}

Throughout this work, whenever we refer to the global sections of a
sheaf $\mathcal{G}$ on $M$, we shall simply write $\mathcal{G}$ instead
of $\mathcal{G}(M)$, provided that no confusion can arise. 

Let $\mathbf{M}=(M,\mathcal{A}_{M})$ be a supermanifold. For each open subset
$U\subseteq M$, a homogeneous derivation of parity
$|X|\in\{0,1\}$ of the superalgebra $\mathcal{A}_{M}(U)$ is an
$\mathbb{R}$-linear map $X:
\mathcal{A}_{M}(U)
\longrightarrow
\mathcal{A}_{M}(U)$ satisfying the super Leibniz rule
\[
X(fg)
=
X(f)g
+
(-1)^{|X||f|}fX(g)
\]
for all homogeneous
$f,g\in\mathcal{A}_{M}(U)$. The $\mathcal{A}_{M}(U)$-supermodule of derivations
is denoted by $\mathrm{Der}\bigl(\mathcal{A}_{M}(U)\bigr)
=
\mathrm{Der}\bigl(\mathcal{A}_{M}(U)\bigr)_{0}
\oplus
\mathrm{Der}\bigl(\mathcal{A}_{M}(U)\bigr)_{1}.$ These modules define a sheaf of $\mathcal{A}_{M}$-supermodules, denoted
by $\mathrm{Der}(\mathcal{A}_{M})$. Equipped with the Lie superbracket
\[
\llbracket X,Y\rrbracket
=
X\circ Y
-
(-1)^{|X||Y|}Y\circ X,
\]
it is a sheaf of Lie superalgebras (see Subsection \ref{Liespalg}). According to the convention above,
we also denote by $\mathrm{Der}(\mathcal{A}_{M})$ the Lie superalgebra of its global sections, that is, the Lie
superalgebra of global vector superfields on $\mathbf{M}=(M,\mathcal{A}_{M})$. For each $p\in M$, let $\mathcal{A}_{M,p}$ denote the stalk of
$\mathcal{A}_{M}$ at $p$. The tangent superspace at $p$ is
\[
T_{p}\mathbf{M}=T_{p}(M,\mathcal{A}_{M})
=
\mathrm{Der}_{\mathbb{R}}
\bigl(\mathcal{A}_{M,p},\mathbb{R}\bigr),
\]
where $\mathbb{R}$ is regarded as an $\mathcal{A}_{M,p}$-module through
the evaluation morphism
\[
[f]_{p}
\longmapsto
f_{\mathrm{red}}(p).
\]
Thus, a homogeneous tangent vector $v_{p}$ of parity $|v_{p}|$
satisfies
\[
v_{p}(fg)
=
v_{p}(f)g_{\mathrm{red}}(p)
+
(-1)^{|v_{p}||f|}
f_{\mathrm{red}}(p)v_{p}(g)
\]
for all homogeneous germs
$f,g\in\mathcal{A}_{M,p}$. A vector superfield $X$ defined in a neighborhood of $p$ determines a
tangent vector $X_{p}
\in T_{p}\mathbf{M}$ by $X_{p}(f)
=
\bigl(X(f)\bigr)_{\mathrm{red}}(p).$ In particular, every global vector superfield determines an evaluation
morphism
\[
\mathrm{ev}_{p}:
\mathrm{Der}(\mathcal{A}_{M})
\longrightarrow
T_{p}\mathbf{M},
\qquad
\mathrm{ev}_{p}(X)=X_{p}.
\] In the Euclidean superspace $\mathbb{R}^{m|n}$ with canonical
coordinates $\{x^{1},\ldots,x^{m};\theta^{1},\ldots,\theta^{n}\},$ the sheaf of vector superfields is locally freely generated by $\left\{
\frac{\partial}{\partial x^{i}},
\frac{\partial}{\partial\theta^{\mu}}
\right\},$ where $\frac{\partial}{\partial x^{i}}$ is even and
$\frac{\partial}{\partial\theta^{\mu}}$ is odd. Write $\theta^{I}
=
\theta^{i_{1}}\cdots\theta^{i_{k}},
 \ 
I=(i_{1}<\cdots<i_{k}).$
For
$f_{I}\in\mathcal{C}^{\infty}(\mathbb{R}^{m})$, one has $\frac{\partial}{\partial x^{i}}
\bigl(f_{I}\theta^{I}\bigr)
=
\frac{\partial f_{I}}{\partial x^{i}}\theta^{I},$ and
$$\frac{\partial}{\partial\theta^{\mu}}
\bigl(\theta^{I}\bigr)
=
\begin{cases}
(-1)^{r-1}\theta^{I-\{\mu\}},
& \text{if }\mu=i_{r}\in I,\\[4pt]
0,
& \text{if }\mu\notin I.
\end{cases}$$ In particular, whenever $\mu\notin I$, $\frac{\partial}{\partial\theta^{\mu}}
\bigl(\theta^{\mu}\theta^{I}\bigr)
=
\theta^{I}.$ Consequently, every global vector superfield on
$\mathbb{R}^{m|n}$ can be written uniquely as
\[
X
=
\sum_{i=1}^{m}
f_{i}\frac{\partial}{\partial x^{i}}
+
\sum_{\mu=1}^{n}
\phi_{\mu}\frac{\partial}{\partial\theta^{\mu}},
\qquad
f_{i},\phi_{\mu}
\in
\mathcal{R}^{m|n}.
\]
If $X$ is homogeneous, then its coefficients satisfy $|f_{i}|=|X|,
 \ 
|\phi_{\mu}|=|X|+1
\pmod 2.$

\begin{Rem}\label{tansup}
Let $\mathbf{M}=\left(M,\bigwedge\mathcal{E}^{*}\right)$ be a split supermanifold, where $\mathcal{E}^{*}$ is the sheaf of
sections of the dual of a vector bundle $E\to M$. Then, for every
$p\in M$, its tangent superspace is a supervector space with  decomposition
\[
T_{p}\mathbf{M}=T_{p}\left(M,\bigwedge\mathcal{E}^{*}\right)
\cong
T_{p}M\oplus  \Pi E_{p}.
\] Here
$T_{p}\mathbf{M}_{0}=T_{p}\left(M,\bigwedge\mathcal{E}^{*}\right)_{0}
\cong T_{p}M,
  \ \ 
T_{p}\mathbf{M}_{1}=T_{p}\left(M,\bigwedge\mathcal{E}^{*}\right)_{1}
\cong E_{p}.$
Thus, the even tangent directions are the ordinary tangent directions
to $M$, whereas the odd tangent directions are determined by the fiber
of the Batchelor bundle at $p$. 

\end{Rem} Let $\phi:\mathbf{M}\longrightarrow\mathbf{N}$ be a morphism of supermanifolds, where
\(\mathbf{M}=(M,\mathcal{A}_{M})\). For every \(p\in M\), the
differential of \(\phi\) at \(p\) is the even linear map
\[
(d\phi)_{p}:
T_{p}\mathbf{M}
\longrightarrow
T_{\phi_{\mathrm{red}}(p)}\mathbf{N}.
\] defined by $\bigl((d\phi)_{p}(v_{p})\bigr)(f)
=
v_{p}\bigl(\phi_{p}^{*}(f)\bigr),$ where \(v_{p}\in T_{p}\mathbf{M}\) and
\(f\in\mathcal{A}_{N,\phi_{\mathrm{red}}(p)}\). 
\\

A \emph{subsupermanifold} of $\mathbf{M}=(M,\mathcal{A}_{M})$ is a supermanifold $\mathbf{N}=(N,\mathcal{A}_{N})$
together with a morphism $\varphi:
\mathbf{N}\longrightarrow\mathbf{M},
 \ \
\varphi=(\varphi_{\mathrm{red}},\varphi^{*}),$ such that
$\varphi_{\mathrm{red}}:
N\longrightarrow M$
is a homeomorphism onto its image
$\varphi_{\mathrm{red}}(N)\subseteq M$, endowed with the subspace
topology, and
\[
(d\varphi)_{p}:
T_{p}\mathbf{N}
\longrightarrow
T_{\varphi_{\mathrm{red}}(p)}\mathbf{M}
\]
is injective for every $p\in N$. In this case, we write $\mathbf{N}\subseteq\mathbf{M}.$

\subsection{The Local and Global Versions of Leites' Theorem}

Morphisms between superdomains are characterized by the following result of Leites.

\begin{Thm}[Leites~\cite{Leites}]\label{chthm}
	
	Let \((U,\mathcal{R}^{m|n}|_{U})\) and \((V,\mathcal{R}^{p|q}|_{V})\) be superdomains with coordinates \(\{y^{1},\dots,y^{p};\theta^{1},\dots,\theta^{q}\}\) on \((V,\mathcal{R}^{p|q}|_{V})\). There is a bijection between:
	\begin{enumerate}
		\item Morphisms of superdomains \(\phi=(\phi_{\mathrm{red}},\phi^{*}):(U,\mathcal{R}^{m|n}|_{U})\to(V,\mathcal{R}^{p|q}|_{V})\).
		\item Collections of sections $$y^{1*},\dots,y^{p*}\in(\mathcal{R}^{m|n}(U))_{0} \ \ \textrm{and} \ \ \theta^{1*},\dots,\theta^{q*}\in(\mathcal{R}^{m|n}(U))_{1}$$ such that \(((y^{1*})_{\mathrm{red}}(x_{0}),\dots,(y^{p*})_{\mathrm{red}}(x_{0}))\in V\) for all \(x_{0}\in U\).
	\end{enumerate}
\end{Thm} This admits the following global reformulation.

\begin{Thm}[Global Leites Theorem~\cite{Fioresi}]\label{global_chart}
	Let \((U,\mathcal{R}^{p|q}|_{U})\) be a superdomain and \(\mathbf{M}=(M,\mathcal{A}_{M})\) a supermanifold.
	There is a one-to-one correspondence between the morphisms
	\[
	\varphi=(\varphi_{\mathrm{red}},\varphi^{*}) : \mathbf{M} \to (U,\mathcal{R}^{p|q}|_{U})
	\]
	and the set of \(p+q\) tuples consisting of \(p\) even sections \(y^{i*}\) and \(q\) odd sections \(\theta^{j*}\) on \(M\) such that
	\[
	((y^{1*})_{\mathrm{red}}(x),\dots,(y^{p*})_{\mathrm{red}}(x)) \in U \quad \text{for all } x \in M.
	\]
\end{Thm}

\subsection{Batchelor Bundles and Split Supermanifolds}

Let $M$ be a smooth manifold and let $E\longrightarrow M$
be a vector bundle. We denote by $\mathcal{E}_{M}^{*}$ the sheaf of
sections of the dual bundle $E^{*}\to M$. The sheaf $\bigwedge\mathcal{E}_{M}^{*}$ is the sheaf of sections of the exterior bundle
$\bigwedge E^{*}\to M$. The locally ringed superspace $\left(M,\bigwedge\mathcal{E}_{M}^{*}\right)$ is a supermanifold, whose odd dimension is equal to the rank of $E$. A supermanifold $(M,\mathcal{A}_{M})$ is said to be \emph{split} if
there exists a vector bundle $E\to M$ and an isomorphism of sheaves of
superalgebras
\[
\mathcal{A}_{M}
\cong
\bigwedge\mathcal{E}_{M}^{*}.
\]
In this case, $E\to M$ is called a \emph{Batchelor bundle} of the
supermanifold. By Batchelor's theorem, every smooth real supermanifold is
noncanonically split (see \cite{Batchelor} for details). Thus, for every smooth real supermanifold
$(M,\mathcal{A}_{M})$, there exists a vector bundle $E\to M$ such that
\[
(M,\mathcal{A}_{M})
\cong
\left(M,\bigwedge\mathcal{E}_{M}^{*}\right).
\]
The analogous statement does not hold in general for complex
supermanifolds; see, for example, \cite{Green}.

\subsection{Products of supermanifolds}

Let \(\mathbf{M}=(M,\mathcal{A}_{M})\) and \(\mathbf{N}=(N,\mathcal{A}_{N})\) have dimensions \(m|n\) and \(p|q\), respectively. Their product is the supermanifold $$\mathbf{M}\times\mathbf{N}=(M\times N,\mathcal{A}_{M\times N})$$ of dimension \(m+p\,|\,n+q\).
For charts \((U,\mathcal{A}_{M}|_{U})\) and \((V,\mathcal{A}_{N}|_{V})\) modeled on superdomains, there is a canonical isomorphism
\[
\mathcal{A}_{M\times N}(U\times V)\;\cong\;\mathcal{A}_{M}(U)\,\widehat{\otimes}\,\mathcal{A}_{N}(V)
\;\cong\;\mathcal{C}_{\mathbb{R}^{m+p}}^{\infty}(U\times V)\otimes\bigwedge(\mathbb{R}^{\,n+q})^{*}.
\]
The sheaf \(\mathcal{A}_{M\times N}\) is obtained by gluing these local pieces along overlaps.
In general, \(\mathcal{A}_{M\times N}\neq \mathcal{A}_{M}\otimes \mathcal{A}_{N}\) as sheaves, but there is a natural isomorphism of sheaves of superalgebras
\[
\mathcal{A}_{M}\,\widehat{\otimes}\,\mathcal{A}_{N}\;\cong\;\mathcal{A}_{M\times N},
\]
where \(\widehat{\otimes}\) denotes the completed tensor product (see \cite[Chapter 3, Proposition 1.4]{BartocciBruzzoHernandez} and \cite[Section 4.5]{Fioresi} for details).

\subsubsection{Linear Vector Superfields on $\mathbb{R}^{k|k}$}
\begin{Def}
Let $\mathbb{R}^{k|k}
=
\left(
\mathbb{R}^{k},
\mathcal{R}^{k|k}
\right)$ have canonical linear coordinates
\[
\{x^{1},\ldots,x^{k};\theta^{1},\ldots,\theta^{k}\}.
\]
A vector superfield $V\in\mathrm{Der}(\mathcal{R}^{k|k})$ is called \emph{linear} if it preserves the vector superspace generated
by the canonical linear coordinates. Equivalently, there exist
matrices $P,C,D,R\in\mathrm{Mat}_{k\times k}(\mathbb{R})$ such that
\[
V(\boldsymbol{X})
=
P\boldsymbol{X}+C\boldsymbol{\Theta},
\qquad
V(\boldsymbol{\Theta})
=
D\boldsymbol{X}+R\boldsymbol{\Theta},
\]
where $\boldsymbol{X}^{\top}
=
\begin{pmatrix}
x^{1}&
\cdots&
x^{k}
\end{pmatrix},
\ \ 
\boldsymbol{\Theta}^{\top}
=
\begin{pmatrix}
\theta^{1}&
\cdots&
\theta^{k}
\end{pmatrix}.$ Thus, with respect to the ordered coordinates
$\{\boldsymbol{X};\boldsymbol{\Theta}\}$, the vector superfield $V$ is
represented by the block matrix
\[
V
=
\begin{pmatrix}
P&C\\
D&R
\end{pmatrix}.
\]

If $V$ is even, then $C=D=0$, and hence
\[
V_{0}
=
\begin{pmatrix}
P&0\\
0&R
\end{pmatrix}.
\]
If $V$ is odd, then $P=R=0$, and hence
\[
V_{1}
=
\begin{pmatrix}
0&C\\
D&0
\end{pmatrix}.
\]
\end{Def}

\begin{Rem}
In terms of the canonical coordinate derivations, an even linear vector
superfield has the form
\[
V_{0}
=
\sum_{i,j=1}^{k}
P_{ij}x^{j}\frac{\partial}{\partial x^{i}}
+
\sum_{\mu,\nu=1}^{k}
R_{\mu\nu}\theta^{\nu}
\frac{\partial}{\partial\theta^{\mu}},
\]
whereas an odd linear vector superfield has the form
\[
V_{1}
=
\sum_{i,\nu=1}^{k}
C_{i\nu}\theta^{\nu}\frac{\partial}{\partial x^{i}}
+
\sum_{\mu,j=1}^{k}
D_{\mu j}x^{j}\frac{\partial}{\partial\theta^{\mu}}.
\]
Thus, with respect to the ordered coordinates
$\{\boldsymbol{X};\boldsymbol{\Theta}\}$, their respective matrix
representations are
\[
V_{0}
=
\begin{pmatrix}
P&0\\
0&R
\end{pmatrix},
\qquad
V_{1}
=
\begin{pmatrix}
0&C\\
D&0
\end{pmatrix}.
\]
\end{Rem}

\begin{Rem}\label{lintanvec}
Let \(V\) be a linear vector superfield on \(\mathbb{R}^{k|k}\)
represented by a block matrix
\[
V=
\begin{pmatrix}
P & C\\
D & R
\end{pmatrix}.
\]
At a reduced point \(q\in\mathbb{R}^{k}\), the odd coordinates
vanish, and hence the evaluation of \(V\) at \(q\) is naturally
identified with $V_{q}
=
(Pq)^{\top}
\oplus
(Dq)^{\top}
\in
T_{q}\mathbb{R}^{k}\oplus \mathbb{R}^{k}.$ Here, \((Pq)^{\top}\) is the even tangent component, whereas
\((Dq)^{\top}\) is the odd component. Using the canonical
identification \(T_{q}\mathbb{R}^{k}\cong\mathbb{R}^{k}\), we may
regard $V_{q}\in\mathbb{R}^{k}\oplus\Pi\mathbb{R}^{k},$ with the first summand understood as even and the second as odd.
\end{Rem}

\subsection{Superlinear and Superbilinear Morphisms and Quadratic Superforms}
\label{suplinsubbil}

Throughout this work, the notions of superlinear and superbilinear
morphisms developed by O.~A.~Sánchez Valenzuela and
R.~Peniche~\cite{PenOasv,OASV} will play an important role. Their
construction is based on certain superring structures on the supermanifolds 
$\mathbb{R}^{1|1}$ and $\mathbb{C}^{1|1}$. They showed that there are
three such structures in the real case and two in the complex case. In
this work, we shall focus exclusively on one of the real superring
structures on $\mathbb{R}^{1|1}$, which we now describe. Consider the morphisms
\[
s:
\mathbb{R}^{1|1}\times\mathbb{R}^{1|1}
\longrightarrow
\mathbb{R}^{1|1},
\qquad
m:
\mathbb{R}^{1|1}\times\mathbb{R}^{1|1}
\longrightarrow
\mathbb{R}^{1|1},
\]
which generalize the addition and multiplication on $\mathbb{R}$,
respectively. Let $\{x;\theta\}$ be the canonical linear coordinates on
$\mathbb{R}^{1|1}$, and let $\{x^{1},x^{2};\theta^{1},\theta^{2}\}$ be the induced coordinates on
$\mathbb{R}^{1|1}\times\mathbb{R}^{1|1}$. The morphisms $s$ and $m$
are given by
\[
s^{*}(x)=x^{1}+x^{2},
\qquad
s^{*}(\theta)=\theta^{1}+\theta^{2},
\]
and
\[
m^{*}(x)
=
x^{1}x^{2}+\theta^{1}\theta^{2},
\qquad
m^{*}(\theta)
=
x^{2}\theta^{1}+x^{1}\theta^{2}.
\]
Further details about this superring structure can be found in
\cite{PenOasv,OASV}. These constructions extend to $\mathbb{R}^{k|k}$ by endowing it with
the structure of an $\mathbb{R}^{1|1}$-supermodule. This makes it
possible to define and characterize superlinear and superbilinear
morphisms. To state these characterizations, we fix the following notation. For
$k\geq1$, let $\{x^{1},\ldots,x^{k};\theta^{1},\ldots,\theta^{k}\}$ be the canonical linear coordinates on $\mathbb{R}^{k|k}$, where
\[
|x^{i}|=0,
\qquad
|\theta^{i}|=1.
\]
These coordinates are induced by the canonical projections
\[
p_{i}:
\mathbb{R}^{k|k}
=
\underbrace{
\mathbb{R}^{1|1}\times\cdots\times\mathbb{R}^{1|1}
}_{k\ \mathrm{factors}}
\longrightarrow
\mathbb{R}^{1|1},
\]
through $x^{i}=p_{i}^{*}(x),
 \ 
\theta^{i}=p_{i}^{*}(\theta).$

\begin{Thm}[Sánchez--Valenzuela and Peniche~\cite{PenOasv}]
\label{suplin-EN}
Let $L:
\mathbb{R}^{k|k}
\longrightarrow
\mathbb{R}^{m|m}$ be a morphism of supermanifolds. Consider the canonical linear
coordinates
\[
\{x^{1},\ldots,x^{k};\theta^{1},\ldots,\theta^{k}\}
\]
on $\mathbb{R}^{k|k}$ and $\{y^{1},\ldots,y^{m};\xi^{1},\ldots,\xi^{m}\}$ on $\mathbb{R}^{m|m}$. Then $L$ is superlinear if and only if there
exists a matrix $A_{L}=(a_{ij})
\in
\mathrm{Mat}_{m\times k}(\mathbb{R})$ such that
\[
L^{*}
\begin{pmatrix}
y^{1}\\
\vdots\\
y^{m}
\end{pmatrix}
=
A_{L}
\begin{pmatrix}
x^{1}\\
\vdots\\
x^{k}
\end{pmatrix},
\qquad
L^{*}
\begin{pmatrix}
\xi^{1}\\
\vdots\\
\xi^{m}
\end{pmatrix}
=
A_{L}
\begin{pmatrix}
\theta^{1}\\
\vdots\\
\theta^{k}
\end{pmatrix}.
\]
In particular, the reduced morphism $L_{\mathrm{red}}:
\mathbb{R}^{k}
\longrightarrow
\mathbb{R}^{m}$ is the linear map represented by $A_{L}$ in the canonical bases.
\end{Thm}

\begin{Thm}[Sánchez--Valenzuela and Peniche~\cite{PenOasv}]
\label{supbilin-EN}
$B:
\mathbb{R}^{k|k}\times\mathbb{R}^{k|k}
\longrightarrow
\mathbb{R}^{1|1}$ be a morphism of supermanifolds. Consider the canonical linear
coordinates
\[
\{x^{1},\ldots,x^{k};\theta^{1},\ldots,\theta^{k}\}
\]
on the first factor, $\{y^{1},\ldots,y^{k};\xi^{1},\ldots,\xi^{k}\}$ on the second factor, and $\{x;\theta\}$ on $\mathbb{R}^{1|1}$.
Then $B$ is superbilinear if and only if there exists a matrix $A_{B}=(a_{ij})
\in
\mathrm{Mat}_{k\times k}(\mathbb{R})$ such that
\[
\begin{aligned}
B^{*}(x)
&=
\begin{pmatrix}
x^{1}&\cdots&x^{k}
\end{pmatrix}
A_{B}
\begin{pmatrix}
y^{1}\\
\vdots\\
y^{k}
\end{pmatrix}
+
\begin{pmatrix}
\theta^{1}&\cdots&\theta^{k}
\end{pmatrix}
A_{B}
\begin{pmatrix}
\xi^{1}\\
\vdots\\
\xi^{k}
\end{pmatrix},
\\[6pt]
B^{*}(\theta)
&=
\begin{pmatrix}
x^{1}&\cdots&x^{k}
\end{pmatrix}
A_{B}
\begin{pmatrix}
\xi^{1}\\
\vdots\\
\xi^{k}
\end{pmatrix}
+
\begin{pmatrix}
\theta^{1}&\cdots&\theta^{k}
\end{pmatrix}
A_{B}
\begin{pmatrix}
y^{1}\\
\vdots\\
y^{k}
\end{pmatrix}.
\end{aligned}
\]
In particular, the reduced morphism $B_{\mathrm{red}}:
\mathbb{R}^{k}\times\mathbb{R}^{k}
\longrightarrow
\mathbb{R}$ is the bilinear map represented by $A_{B}$ in the canonical basis.
\end{Thm}

Finally, let $B:
\mathbb{R}^{k|k}\times\mathbb{R}^{k|k}
\longrightarrow
\mathbb{R}^{1|1}$ be a superbilinear morphism represented by the matrix
$A_{B}\in\mathrm{Mat}_{k\times k}(\mathbb{R})$. We define the associated
\emph{quadratic superform} as the morphism $\mathbf{Q}_{B}:
\mathbb{R}^{k|k}
\longrightarrow
\mathbb{R}^{1|1}$ expressed in canonical linear coordinates, these morphisms are given by
\[
\{x^{1},\ldots,x^{k};\theta^{1},\ldots,\theta^{k}\}
\]
on $\mathbb{R}^{k|k}$ and $\{x;\theta\}$ on
$\mathbb{R}^{1|1}$, it is given by
\[
\begin{aligned}
\mathbf{Q}_{B}^{*}(x)
&=
\begin{pmatrix}
x^{1}&\cdots&x^{k}
\end{pmatrix}
A_{B}
\begin{pmatrix}
x^{1}\\
\vdots\\
x^{k}
\end{pmatrix}
+
\begin{pmatrix}
\theta^{1}&\cdots&\theta^{k}
\end{pmatrix}
A_{B}
\begin{pmatrix}
\theta^{1}\\
\vdots\\
\theta^{k}
\end{pmatrix},
\\[6pt]
\mathbf{Q}_{B}^{*}(\theta)
&=
\begin{pmatrix}
x^{1}&\cdots&x^{k}
\end{pmatrix}
A_{B}
\begin{pmatrix}
\theta^{1}\\
\vdots\\
\theta^{k}
\end{pmatrix}
+
\begin{pmatrix}
\theta^{1}&\cdots&\theta^{k}
\end{pmatrix}
A_{B}
\begin{pmatrix}
x^{1}\\
\vdots\\
x^{k}
\end{pmatrix}.
\end{aligned}
\]
The reduced morphism $(\mathbf{Q}_{B})_{\mathrm{red}}:
\mathbb{R}^{k}
\longrightarrow
\mathbb{R}$ is the quadratic form associated with $B_{\mathrm{red}}$ and satisfies $(\mathbf{Q}_{B})_{\mathrm{red}}(v)
=
B_{\mathrm{red}}(v,v)
$ for every $v\in\mathbb{R}^{k}$.

\subsection{Lie Superalgebras}\label{Liespalg}

A \emph{Lie superalgebra} $\mathfrak{g}=\mathfrak{g}_{0}\oplus\mathfrak{g}_{1}$ is a supervector space endowed with a bilinear map $\llbracket \cdot,\cdot \rrbracket:\mathfrak{g}\times\mathfrak{g}\to\mathfrak{g}$, called the Lie superbracket, satisfying $$\llbracket \mathfrak{g}_{\mu},\mathfrak{g}_{\nu}\rrbracket\subset\mathfrak{g}_{\mu+\nu}$$ and, for homogeneous elements, the following conditions:
\begin{enumerate}
	\item $\llbracket x,y \rrbracket=-(-1)^{|x||y|}\llbracket y,x \rrbracket$.
	\item $(-1)^{|x||z|}\llbracket x,\llbracket y,z \rrbracket \rrbracket+(-1)^{|z||y|}\llbracket z,\llbracket x,y \rrbracket \rrbracket+(-1)^{|y||x|}\llbracket y,\llbracket z,x \rrbracket \rrbracket=0$.
\end{enumerate}

\begin{Rem}
	Restricted to $\mathfrak{g}_{0}$, the superbracket $\llbracket\cdot,\cdot\rrbracket$ becomes an ordinary Lie bracket, so $(\mathfrak{g}_{0},\llbracket\cdot,\cdot\rrbracket|_{\mathfrak{g}_{0}})$ is a (classical) Lie algebra. Moreover, $\mathfrak{g}_{1}$ is naturally a $\mathfrak{g}_{0}$-module. A distinctive feature is that for $x,y\in\mathfrak{g}_{1}$ we have $\llbracket x,y\rrbracket=\llbracket y,x\rrbracket$, and $\llbracket x,x\rrbracket\in\mathfrak{g}_{0}$ is not necessarily zero.
\end{Rem}

\begin{Rem}
Let $\mathfrak{g}
=
\mathfrak{g}_{0}\oplus\mathfrak{g}_{1}$ be a Lie superalgebra. A homogeneous linear map
$D:\mathfrak{g}\longrightarrow\mathfrak{g}$
of degree $|D|\in\{0,1\}$ is called a \emph{derivation} of
$\mathfrak{g}$ if
\[
D\bigl(\llbracket x,y\rrbracket\bigr)
=
\llbracket D(x),y\rrbracket
+
(-1)^{|D||x|}
\llbracket x,D(y)\rrbracket
\]
for all homogeneous elements $x,y\in\mathfrak{g}$. We denote by $\mathrm{Der}(\mathfrak{g})
=
\mathrm{Der}(\mathfrak{g})_{0}
\oplus
\mathrm{Der}(\mathfrak{g})_{1}$ the superspace of all derivations of $\mathfrak{g}$, where
$\mathrm{Der}(\mathfrak{g})_{i}$ consists of the derivations of degree
$i\in\{0,1\}$. The superspace $\mathrm{Der}(\mathfrak{g})$ is a Lie superalgebra with
respect to the supercommutator
\[
\llbracket D_{1},D_{2}\rrbracket
=
D_{1}\circ D_{2}
-
(-1)^{|D_{1}||D_{2}|}
D_{2}\circ D_{1}.
\]
The adjoint representation of $\mathfrak{g}$ is given by $\mathrm{ad}:
\mathfrak{g}
\longrightarrow
\mathrm{Der}(\mathfrak{g}),
 \ 
\mathrm{ad}(x)(y)=\llbracket x,y\rrbracket.$ When restricted to the even part, we obtain $\mathrm{ad}\big|_{\mathfrak{g}_{0}}:
\mathfrak{g}_{0}
\longrightarrow
\mathrm{Der}(\mathfrak{g})_{0}.$ Furthermore, restricting its action to $\mathfrak{g}_{0}$ itself gives $\left.\mathrm{ad}(x)\right|_{\mathfrak{g}_{0}}(y)
=
\llbracket x,y\rrbracket
=
[x,y],
 \ 
x,y\in\mathfrak{g}_{0}.$ Thus, the restriction of the adjoint representation of
$\mathfrak{g}$ to its even part, acting on $\mathfrak{g}_{0}$,
coincides with the usual adjoint representation of the Lie algebra
$\mathfrak{g}_{0}$.
\end{Rem}

\begin{Def}
	If $\mathfrak{g}$ and $\mathfrak{h}$ are Lie superalgebras, a homomorphism of Lie superalgebras is a even linear map $f:\mathfrak{g}\to\mathfrak{h}$ such that $f(\llbracket x,y\rrbracket)=\llbracket f(x),f(y)\rrbracket  \ \text{for all vectors}$  $x,y\in\mathfrak{g}.$
\end{Def}

\begin{Rem}\label{aut}

Notice that an automorphism $\phi=\phi_{0}\oplus\phi_{1}\in\mathrm{Aut}(\mathfrak{g})$ satisfies
\[
\phi_{0}\in\mathrm{Aut}(\mathfrak{g}_{0}),
 \ 
\phi_{1}\in\mathrm{GL}(\mathfrak{g}_{1}),
\ 
\text{where} \
\phi_{0}\bigl(\llbracket x_{1},y_{1}\rrbracket\bigr)
=
\llbracket\phi_{1}(x_{1}),\phi_{1}(y_{1})\rrbracket
\]
and $\phi_{1}\bigl(\llbracket x_{0},y_{1}\rrbracket\bigr)
=
\llbracket\phi_{0}(x_{0}),\phi_{1}(y_{1})\rrbracket$ for all $x_{1},y_{1}\in\mathfrak{g}_{1}$ and
$x_{0}\in\mathfrak{g}_{0}$. Consequently, we have two group
homomorphisms:
\begin{equation}\label{authom}
\mathrm{res}(\mathfrak{g})_{0}:
\mathrm{Aut}(\mathfrak{g})
\longrightarrow
\mathrm{Aut}(\mathfrak{g}_{0}),
\qquad
\mathrm{res}(\mathfrak{g})_{0}(\phi_{0}\oplus\phi_{1})=\phi_{0},
\end{equation}
and
\begin{equation}\label{authom1}
\mathrm{res}(\mathfrak{g})_{1}:
\mathrm{Aut}(\mathfrak{g})
\longrightarrow
\mathrm{GL}(\mathfrak{g}_{1}),
\qquad
\mathrm{res}(\mathfrak{g})_{1}(\phi_{0}\oplus\phi_{1})=\phi_{1}.
\end{equation}
In general, neither of these homomorphisms is surjective (see Section  \ref{emptyHC}); their images
may be proper subgroups of $\mathrm{Aut}(\mathfrak{g}_{0})$ and
$\mathrm{GL}(\mathfrak{g}_{1})$, respectively.

\end{Rem}

\subsubsection{Characterization of Lie Superalgebras}\label{OASVliesup} Lie superalgebras admit a characterization that can be found in \cite{PenicheSalgadoSanchez}. Given a Lie superalgebra $\mathfrak{g}=\mathfrak{g}_{0}\oplus\mathfrak{g}_{1}$, we obtain a representation, $\rho:\mathfrak{g}_{0}\to\mathfrak{gl}(\mathfrak{g}_{1}),  \  \rho(x)=\llbracket x,\cdot\rrbracket:\mathfrak{g}_{1}\to\mathfrak{g}_{1}.$ Furthermore, we have a symmetric bilinear map $\Gamma:\mathfrak{g}_{1}\times\mathfrak{g}_{1}\to\mathfrak{g}_{0}, \  \Gamma(x,y)=\llbracket x,y\rrbracket.$ From the definition of a Lie superalgebra, the maps $\rho$ and $\Gamma$ satisfy, for $x\in\mathfrak{g}_{0}$ and $u,v\in\mathfrak{g}_{1}$,
\begin{equation}\label{J1}
	\llbracket x,\Gamma(u,v) \rrbracket=\Gamma(\rho(x)(u),v)+\Gamma(u,\rho(x)(v)).
\end{equation}
For $u,v,w\in\mathfrak{g}_{1}$, we have
\begin{equation}\label{J2}
	\rho(\Gamma(u,v))(w)+\rho(\Gamma(w,u))(v)+\rho(\Gamma(v,w))(u)=0.
\end{equation}

Conversely, if $\mathfrak{g}_{0}$ is a Lie algebra with bracket $[\cdot,\cdot]:\mathfrak{g}_{0}\times\mathfrak{g}_{0}\to\mathfrak{g}_{0}$, and we are given a representation $\rho:\mathfrak{g}_{0}\to\mathfrak{gl}(\mathfrak{g}_{1})$ together with a symmetric bilinear map $\Gamma:\mathfrak{g}_{1}\times\mathfrak{g}_{1}\to\mathfrak{g}_{0}$ such that \eqref{J1} and \eqref{J2} hold, then $\mathfrak{g}=\mathfrak{g}_{0}\oplus\mathfrak{g}_{1}$ is a Lie superalgebra with bracket
\begin{equation}\label{supbracket}
    \llbracket x+u,y+v\rrbracket=[x,y]+\rho(x)(v)-\rho(y)(u)+\Gamma(u,v).
\end{equation}
In this sense, a Lie superalgebra is determined by a triple
$(\mathfrak{g}_{0},\rho,\Gamma)$ satisfying conditions~\eqref{J1}
and~\eqref{J2}.
\\

It is shown in \cite[Proposition 2.1]{SalgadoSanchezValenzuela} that, when $\mathfrak{g}_{1}=\Pi\mathfrak{g}_{0}
 \ \text{and} \ 
\rho=\operatorname{ad},$ condition~\eqref{J1} implies condition~\eqref{J2}. Lie superalgebras
of the form $(\mathfrak{g}_{0},\operatorname{ad},\Gamma)$ have underlying superspace $\mathfrak{g}
=
\mathfrak{g}_{0}\oplus\Pi\mathfrak{g}_{0},$ and their Lie superbracket is given by~\eqref{supbracket}.

\subsection{Lie Supergroups}

The material on Lie supergroups reviewed below is a brief panoramic overview; readers interested in further details may consult \cite{Boyer-SanchezValenzuela,Fioresi,Vishnyakova}.

\begin{Def}
	A Lie supergroup is a group object in the category of supermanifolds; that is, a supermanifold $\mathbf{G}=(G,\mathcal{A}_{G})$ together with three morphisms: the multiplication $\mu:\mathbf{G}\times\mathbf{G}\to \mathbf{G},$ the inversion $\iota:\mathbf{G}\to\mathbf{G},$ and the identity $\varepsilon:(\{p_{0}\},\mathbb{R})\to\mathbf{G}.$ These morphisms satisfy:
	\begin{enumerate}
		\item $\mu\circ(\mu\times id)=\mu\circ(id\times\mu)$,
		\item $\mu\circ(\varepsilon\times id)=id$, \quad $\mu\circ(id\times\varepsilon)=id$,
		\item $\mu\circ(id\times\iota)\circ diag=\varepsilon$, \quad $\mu\circ(\iota\times id)\circ diag=\varepsilon$,
	\end{enumerate}
	where $\mathrm{diag}:\mathbf{G}\to\mathbf{G}\times\mathbf{G}$ is the diagonal morphism.
\end{Def}

The underlying manifold $G$ of a Lie supergroup $\mathbf{G}=(G,\mathcal{A}_{G})$ is an ordinary Lie group; the element $e=\varepsilon_{\mathrm{red}}(p_{0})$ is the identity of $G$.

\begin{Def}
	If $\mathbf{G}=(G,\mathcal{A}_{G})$ and $\mathbf{H}=(H,\mathcal{A}_{H})$ are Lie supergroups with product morphisms $\mu_{\mathbf{G}}$ and $\mu_{\mathbf{H}}$, a morphism of supermanifolds
	\[
	\Psi:\mathbf{G}\longrightarrow\mathbf{H}
	\]
	is a homomorphism of Lie supergroups if $\Psi\circ\mu_{\mathbf{G}}=\mu_{\mathbf{H}}\circ(\Psi\times\Psi)$. In particular, the underlying map $\Psi_{\mathrm{red}}:G\to H$ is a homomorphism of Lie groups.
\end{Def}

\begin{Def}
	A vector superfield $X\in \mathrm{Der}(\mathcal{A}_{G})$ is left-invariant if
	\[
	\mu^{*}\circ X=(id\otimes X)\circ\mu^{*}.
	\] It is right-invariant if $\mu^{*}\circ X=(X\otimes id)\circ\mu^{*}.$	
\end{Def}

As in the classical setting, every left-invariant (resp.\ right-invariant) vector superfield is uniquely determined by its value at the identity; explicitly,
\[
X=(id \otimes X_{e})\circ \mu^{*}
\quad\text{or}\quad
X=(X_{e}\otimes id)\circ\mu^{*},
\]
with $X_{e}\in T_{e}\mathbf{G}$.
\\

Consequently, evaluation at $e$ yields a linear isomorphism between the space of left-invariant vector superfields and the tangent superspace $T_{e}\mathbf{G}$; this superspace is the Lie superalgebra of $\mathbf{G}=(G,\mathcal{A}_{G})$, denoted $\mathfrak{g}=\mathfrak{g}_{0}\oplus\mathfrak{g}_{1}$.
\\

The supermanifold underlying a Lie supergroup $\mathbf{G}=(G,\mathcal{A}_{G})$ is always split. More precisely, if $\mathfrak{g}
=
\mathfrak{g}_{0}\oplus\mathfrak{g}_{1}$ is the Lie superalgebra of $\mathbf{G}$, then it is proved in
\cite[Corollary 2.10]{Boyer-SanchezValenzuela} that $\mathcal{A}_{G}
\cong
\mathcal{C}^{\infty}_{G}
\otimes
\bigwedge\mathfrak{g}_{1}^{*}.$ Alternatively, this decomposition can be obtained from the
Poincaré--Birkhoff--Witt theorem, which yields the corresponding
isomorphism of sheaves of superalgebras; see \cite[Proposition 7.4.9]{Fioresi}. Therefore, a Batchelor bundle for $\mathbf{G}$ is the trivial vector
bundle $G\times\mathfrak{g}_{1}
\longrightarrow
G.$

\begin{Def}
We say that a Lie supergroup $\mathbf{G}=(G,\mathcal{A}_{G})$ acts on a supermanifold $\mathbf{M}=(M,\mathcal{A}_{M})$ from the left if there exists a morphism
\[
\psi:
\mathbf{G}\times\mathbf{M}
\longrightarrow
\mathbf{M}
\]
such that
\begin{enumerate}
\item $\psi\circ
    \bigl(\mathrm{id}_{\mathbf{G}}\times\psi\bigr)
    =
    \psi\circ
    \bigl(\mu\times\mathrm{id}_{\mathbf{M}}\bigr),$ where
$\mu:\mathbf{G}\times\mathbf{G}\longrightarrow\mathbf{G}$ is the multiplication morphism of $\mathbf{G}$.

    \item $\psi\circ
    \bigl(\varepsilon\times\mathrm{id}_{\mathbf{M}}\bigr)
    =
    \mathrm{id}_{\mathbf{M}},$ where $\varepsilon:(\{p_{0}\},\mathbb{R})\longrightarrow\mathbf{G}$ is the identity morphism of $\mathbf{G}$.
\end{enumerate}
\end{Def} Given an action $\psi=(\psi_{\mathrm{red}},\psi^{*}):
\mathbf{G}\times\mathbf{M}
\longrightarrow
\mathbf{M},$ its reduced morphism
\[
\psi_{\mathrm{red}}:
G\times M
\longrightarrow
M
\]
defines an ordinary left action of the Lie group $G$ on the manifold
$M$. For every $p\in M$ and $g\in G$, let $\delta_{p}:(\{p_{0}\},\mathbb{R})\longrightarrow\mathbf{M},
 \ 
\delta_{g}:(\{p_{0}\},\mathbb{R})\longrightarrow\mathbf{G}$ denote the corresponding point morphisms. We define the orbit morphism
through $p$ by
\[
\psi_{p}:
\mathbf{G}
\longrightarrow
\mathbf{M},
\qquad
\psi_{p}
=
\psi\circ
\bigl(
\mathrm{id}_{\mathbf{G}}\times\delta_{p}
\bigr),
\]
and the morphism associated with $g$ by $\psi_{g}:
\mathbf{M}
\longrightarrow
\mathbf{M},
 \ 
\psi_{g}
=
\psi\circ
\bigl(
\delta_{g}\times\mathrm{id}_{\mathbf{M}}
\bigr).$ The action $\psi$ induces an antimorphism of Lie superalgebras $\overline{\psi}:
\mathfrak{g}
\longrightarrow
\mathrm{Der}(\mathcal{A}_{M}),$ defined by $$\overline{\psi}(X)
=
\bigl(X\otimes\mathrm{id}_{\mathcal{A}_{M}}\bigr)
\circ
\psi^{*},
 \ 
X\in\mathfrak{g}.$$ Thus, $\overline{\psi}
\bigl(\llbracket X,Y\rrbracket\bigr)
=
-
\llbracket
\overline{\psi}(X),
\overline{\psi}(Y)
\rrbracket$ for all homogeneous $X,Y\in\mathfrak{g}$.
\\

For each $g\in G$, let $\delta_{g}:(\{p_{0}\},\mathbb{R})\longrightarrow\mathbf{G}$ 
be the corresponding point morphism. We define the left and right
translations by $L_{g}:
\mathbf{G}\longrightarrow\mathbf{G},
 \ 
L_{g}
=
\mu\circ
\bigl(
\delta_{g}\times\mathrm{id}_{\mathbf{G}}
\bigr),$ and 
$R_{g}:
\mathbf{G}\longrightarrow\mathbf{G},
 \
R_{g}
=
\mu\circ
\bigl(
\mathrm{id}_{\mathbf{G}}\times\delta_{g}
\bigr).$ The inner automorphism associated with $g$ is the morphism $w_{g}
=
L_{g}\circ R_{g^{-1}}:
\mathbf{G}\longrightarrow\mathbf{G}.$ Its differential at the identity defines an even automorphism of the
Lie superalgebra $\mathfrak{g}=\mathrm{Lie}(\mathbf{G})$. In this way,
we obtain the group homomorphism $\mathrm{Ad}_{\mathbf{G}}:
G\longrightarrow
\mathrm{Aut}(\mathfrak{g}),
 \ 
\mathrm{Ad}_{\mathbf{G}}(g)
=
(dw_{g})_{e},$ called the \emph{adjoint representation of the Lie supergroup}
$\mathbf{G}$. It is important to distinguish $\mathrm{Ad}_{\mathbf{G}}$ from the
ordinary adjoint representation
$\mathrm{Ad}_{G}:
G\longrightarrow
\mathrm{Aut}(\mathfrak{g}_{0})$ of the underlying Lie group $G$. The representation
$\mathrm{Ad}_{\mathbf{G}}$ acts on the entire Lie superalgebra $\mathfrak{g}
=
\mathfrak{g}_{0}\oplus\mathfrak{g}_{1},$ whereas $\mathrm{Ad}_{G}$ acts only on its even part
$\mathfrak{g}_{0}=\mathrm{Lie}(G)$. These representations satisfy $\left.
\mathrm{Ad}_{\mathbf{G}}(g)
\right|_{\mathfrak{g}_{0}}
=
\mathrm{Ad}_{G}(g)
 \ 
\text{for every }g\in G.$ Thus, $\mathrm{Ad}_{\mathbf{G}}$ is an extension of the ordinary
adjoint representation $\mathrm{Ad}_{G}$ from $\mathfrak{g}_{0}$ to
the full Lie superalgebra $\mathfrak{g}$.
\\

\subsection{Super Harish--Chandra Pairs}\label{defSHCP}

A pair $(G_{0},\mathfrak{g})$, where $G_{0}$ is a Lie group and $\mathfrak{g}
=
\mathfrak{g}_{0}\oplus\mathfrak{g}_{1}$ is a Lie superalgebra whose even part $\mathfrak{g}_{0}$ is the Lie algebra of $G_{0}$, is called a \emph{super Harish--Chandra pair} if there exists a representation
\[
\sigma:G_{0}\longrightarrow\mathrm{Aut}(\mathfrak{g})
\]
such that $\left.\sigma(g)\right|_{\mathfrak{g}_{0}}
=
\mathrm{Ad}_{G_{0}}(g)$ 
for every $g\in G_{0}$, and $(d\sigma)_{e}
=
\mathrm{ad}.$ When it is necessary to specify the representation explicitly, we denote the super Harish--Chandra pair by
$(G_{0},\mathfrak{g},\sigma).$ From this point onward, we shall abbreviate \emph{super
Harish--Chandra pair} as \emph{SHCP}, and its plural as \emph{SHCPs}.
\\

To give a more explicit description of $\sigma$, recall that, by the characterization in \ref{OASVliesup}, the Lie superalgebra $\mathfrak{g}$ is determined by a triple $\mathfrak{g}
=
(\mathfrak{g}_{0},\rho,\Gamma),$ where $\rho:
\mathfrak{g}_{0}
\longrightarrow
\mathfrak{gl}(\mathfrak{g}_{1})$
is a representation and $\Gamma:
\mathfrak{g}_{1}\times\mathfrak{g}_{1}
\longrightarrow
\mathfrak{g}_{0}$ is a symmetric bilinear map satisfying conditions \eqref{J1} and
\eqref{J2}. Let $\{e_{i};\varepsilon_{\mu}\}$ be a homogeneous basis of
$\mathfrak{g}=\mathfrak{g}_{0}\oplus\mathfrak{g}_{1}$. Since every
$\sigma(g)$ is an even automorphism, its matrix with respect to this
basis has the block-diagonal form
\[
\sigma(g)
=
\begin{pmatrix}
\mathrm{Ad}_{G_{0}}(g) & 0\\
0 & \sigma_{1}(g)
\end{pmatrix},
\]
where $\sigma_{1}:G_{0}\longrightarrow\mathrm{GL}(\mathfrak{g}_{1})$ satisfies the following conditions:

\begin{enumerate}
    \item $\sigma_{1}$ is a representation of $G_{0}$ on
    $\mathfrak{g}_{1}$.

    \item Its differential at the identity is $(d\sigma_{1})_{e}=\rho.$

    \item For every $g\in G_{0}$, the even linear map $\mathrm{Ad}_{G_{0}}(g)\oplus\sigma_{1}(g)$
    is an automorphism of $\mathfrak{g}$.
\end{enumerate}

\begin{Def}
	If $(G_{0},\mathfrak{g})$ and $(H_{0},\mathfrak{h})$ are two SHCPs, a morphism $$(G_{0},\mathfrak{g})\to(H_{0},\mathfrak{h})$$ is a pair of morphisms $\Phi:G_{0}\to H_{0}$, $\phi:\mathfrak{g}\to\mathfrak{h}$ such that: \begin{enumerate} \item $(d\Phi)_{e}=\phi|_{\mathfrak{g}_{0}}$, \item $\phi\circ\sigma_{G_{0}}(g)=\sigma_{H_{0}}(\Phi(g))\circ\phi$ for all $g\in G$. \end{enumerate}
	
	In particular, if both $\Phi$ and $\phi$ are isomorphisms, we say that the SHCPs 
	$(G_{0},\mathfrak{g},\sigma_{G_{0}})$ and $(H_{0},\mathfrak{h},\sigma_{H_{0}})$ are \emph{isomorphic}.
\end{Def}

Given a Lie supergroup $\mathbf{G}=(G,\mathcal{A}_{G}),$
one naturally associates with it the SHCP $(G,\mathfrak{g},\mathrm{Ad}_{\mathbf{G}}),$
where $\mathfrak{g}$ is the Lie superalgebra of $\mathbf{G}$ and $\mathrm{Ad}_{\mathbf{G}}:
G\longrightarrow\mathrm{Aut}(\mathfrak{g})$ is its adjoint representation of the Lie supergroup $\mathbf{G}$. Moreover, let $\mathbf{H}=(H,\mathcal{A}_{H})$
be another Lie supergroup. If $\Psi:\mathbf{G}\longrightarrow\mathbf{H}$ is a homomorphism of Lie supergroups, then the pair $\bigl(\widetilde{\Psi},(d\Psi)_{e}\bigr)$ defines a morphism of super Harish--Chandra pairs
\[
(G,\mathfrak{g},\mathrm{Ad}_{\mathbf{G}})
\longrightarrow
(H,\mathfrak{h},\mathrm{Ad}_{\mathbf{H}}),
\]
where $\widetilde{\Psi}:G\to H$ is the underlying Lie group homomorphism and $(d\Psi)_{e}:\mathfrak{g}\longrightarrow\mathfrak{h}$ is the induced homomorphism of Lie superalgebras. This construction defines a functor from the category of Lie supergroups to the category of super SHCPs. Kostant proved in \cite{Kostant} that this functor is an equivalence of categories in the real smooth setting, while Vishnyakova established the corresponding equivalence for complex analytic Lie supergroups in \cite{Vishnyakova}.

\subsection{Actions of SHCPs and Lie Supergroups}

By the equivalence of categories between SHCPs pairs
and Lie supergroups, the notion of an action of a Lie supergroup on a
supermanifold admits an equivalent formulation in terms of SHCPs.

\begin{Def}\label{SHCPact}
Let $(G_{0},\mathfrak{g},\sigma)$ be a SHCP and let $\mathbf{M}=(M,\mathcal{A}_{M})$ be a supermanifold. We say that
$(G_{0},\mathfrak{g},\sigma)$ acts on $\mathbf{M}$ if there
exists a pair $(\psi,\rho)$ satisfying the following conditions:
\begin{enumerate}
    \item The morphism $\psi:
    (G_{0},\mathcal{C}_{G_{0}}^{\infty})
    \times\mathbf{M}
    \longrightarrow
    \mathbf{M}$ is an action of the ordinary Lie group $G_{0}$, regarded as a purely
    even Lie supergroup.

    \item The map $\rho:
    \mathfrak{g}
    \longrightarrow
    \mathrm{Der}(\mathcal{A}_{M})$ is a Lie superalgebra antimorphism, that is,
    \[
    \rho\bigl(\llbracket x,y\rrbracket\bigr)
    =
    -\llbracket\rho(x),\rho(y)\rrbracket
    \]
    for all homogeneous $x,y\in\mathfrak{g}$, and it satisfies the
    compatibility conditions $$\rho(x)
    =
    \bigl(x\otimes\mathrm{id}_{\mathcal{A}_{M}}\bigr)
    \circ\psi^{*},
     \ x\in\mathfrak{g}_{0},$$ and $\rho\bigl(\sigma(g)(y)\bigr)
    =
    \psi_{g^{-1}}^{*}
    \circ\rho(y)
    \circ\psi_{g}^{*},
\ g\in G_{0}, \  y\in\mathfrak{g}.$
\end{enumerate}
\end{Def}

Under the equivalence between SHCPs and Lie supergroups, an action
$(\psi,\rho)$ of $(G_{0},\mathfrak{g},\sigma)$ on
$\mathbf{M}$ determines, and is determined by, an action of the
corresponding Lie supergroup on $\mathbf{M}$. We shall not describe
this correspondence explicitly here; a detailed treatment can be
found in the book by Carmeli, Caston, and Fioresi~\cite[Section 8.3]{Fioresi}.

\subsection{Extensions of Lie Group Representations}\label{ext}

Before presenting the original results of this article, we recall a
few facts concerning extensions of representations of Lie groups,
which will be used later in the development of our results.

Let $G$ be a disconnected Lie group and let $G_{e}$ be its identity connected component. We know that $G_{e}$ is a normal subgroup of $G$; hence, for every $g\in G$ we have $gG_{e}g^{-1}=G_{e}$. Given a representation $\pi_{e}:G_{e}\to \mathrm{GL}(V)$, we say that $\pi:G\to\mathrm{GL}(V)$ is an extension of $\pi_{e}$ to $G$ if $\pi$ is a Lie group morphism and $\pi(h)=\pi_{e}(h)$ for all $h\in G_{e}$. We denote by
\[
\mathrm{E}(\pi_{e},G):=\Bigg\{\pi\in \mathrm{Hom}(G,\mathrm{GL}(V))\bigg| \ \pi|_{G_{e}}=\pi_{e}\Bigg\}
\]
the set of extensions of $\pi_{e}$ to $G$.

Now consider $G/G_{e}$, the group of connected components of $G$. We have the exact sequence
\begin{equation}\label{exact}
e \longrightarrow G_e \xrightarrow{\;i\;} G \xrightarrow{\;p\;} G/G_e \longrightarrow e,
\end{equation}
where $i:G_{e}\to G$ is the inclusion and $p:G\to G/G_{e}$ is the projection onto connected components. If the sequence \eqref{exact} splits, we say that $G$ is a trivial extension; otherwise, we say that $G$ is a non‑trivial extension.
\\

If the sequence \eqref{exact} splits, then there exists a homomorphism $s:G/G_{e}\longrightarrow G$ such that $p\circ s=\mathrm{id}_{G/G_{e}}.$ In this case, \(G\) is isomorphic to the semidirect product of
\(G_{e}\) by \(G/G_{e}\), and the set
\(\mathrm{E}(\pi_{e},G)\) admits the following direct description.

\begin{Lema}\label{ext1}
If the exact sequence \eqref{exact} splits, then there is a bijective correspondence between $\mathrm{E}(\pi_{e},G)$ and the elements $\alpha\in\mathrm{Hom}(G/G_{e},\mathrm{GL}(V))$ satisfying \begin{equation}\label{A1}
    \alpha(gG_{e})\,\pi_{e}(h)=\pi_{e}(\tilde{h})\,\alpha(gG_{e})
\end{equation} for all $g\in G$ and all $h,\tilde{h}\in G_{e}$ such that $s(gG_{e})h=\tilde{h}s(gG_{e})$.
\end{Lema} In this case, given $\alpha\in
\operatorname{Hom}\bigl(G/G_{e},\mathrm{GL}(V)\bigr)$ satisfying the compatibility condition \eqref{A1}, the corresponding
extension
\(\pi_{\alpha}\in\mathrm{E}(\pi_{e},G)\) is defined by
\begin{equation}\label{extA1}
\pi_{\alpha}(g)
=
\pi_{\alpha}\bigl(\widetilde{h}s(gG_{e})\bigr)
=
\pi_{e}(\widetilde{h})\alpha(gG_{e}),
\end{equation}
where \(g=\widetilde{h}s(gG_{e})\) is the unique decomposition of
\(g\), with \(\widetilde{h}\in G_{e}\).
\\

Now suppose that the exact sequence \eqref{exact} does not split. Choose
a section
\[
s:G/G_{e}\longrightarrow G
\]
of the quotient map $p:G\to G/G_{e}$ such that $p\circ s=\operatorname{id}_{G/G_{e}}
 \ \text{and} \ s(G_{e})=e.$ Since the exact sequence does not split, no such section can be a group
homomorphism. With this in mind, we obtain the following lemma.

\begin{Lema}\label{ext2}
If the exact sequence \eqref{exact} does not split, then for any representation $\pi_{e}:G_{e}\to\mathrm{GL}(V)$ the set of extensions $\mathrm{E}(\pi_{e},G)$ is in bijective correspondence with the functions $\alpha:G/G_{e}\to\mathrm{GL}(V)$ satisfying the following conditions:
\[
\alpha(g_i g_j G_e)
=
\alpha(g_i G_e)\alpha(g_j G_e)\pi_e(C_{ij}^{-1}),
\qquad
\text{for all } g_i,g_j\in s(G/G_e),
\]
where $C_{ij}\in G_e$ is determined by $g_i g_j = g_k C_{ij},$ and
\[
\alpha(g_i G_e)\pi_e(h)
=
\pi_e(\widetilde{h})\alpha(g_i G_e),
\qquad
\text{whenever } g_i h = \widetilde{h} g_i.
\]
We also assume that $\alpha(e G_e)=\mathrm{id}_{V}.$ 
\end{Lema}

In this case, given a function $\alpha:G/G_{e}\longrightarrow\mathrm{GL}(V)$ satisfying the conditions of the preceding lemma, the corresponding
extension
\(\pi_{\alpha}\in\mathrm{E}(\pi_{e},G)\) is defined by
\begin{equation}\label{extA2}
\pi_{\alpha}(g)
=
\pi_{\alpha}\bigl(\widetilde h\,s(gG_{e})\bigr)
=
\pi_{e}(\widetilde h)\alpha(gG_{e}),
\end{equation}
where \(g=\widetilde h\,s(gG_{e})\) is the unique decomposition of
\(g\), with \(\widetilde h\in G_{e}\). Unlike the split case,
\(\alpha\) is not necessarily a group homomorphism. Its failure to be
multiplicative is controlled by the factor set \(C_{ij}\in G_{e}\),
which measures the failure of the set-theoretic section \(s\) to
preserve multiplication.

 \part{Moduli Spaces of Super Harish--Chandra Pairs}\label{part:moduli}

\section{Moduli Space of Isomorphism Classes of Super Harish-Chandra Pairs}
\label{msic}

In this first part, we introduce the moduli space of isomorphism
classes of SHCPs structures associated with a Lie
group $G_{0}$ and a Lie superalgebra $\mathfrak{g}
=
\mathfrak{g}_{0}\oplus\mathfrak{g}_{1},$ where $\mathfrak{g}_{0}$ is the Lie algebra of $G_{0}$. By the
equivalence of categories between Lie supergroups and SHCPs, this moduli space also parametrizes, up to
isomorphism, the Lie supergroup structures $\mathbf{G}
=
(G_{0},\mathcal{A}_{G})\cong(G_{0},\mathcal{C}_{G_{0}}^{\infty}\otimes\bigwedge(\mathfrak{g}_{1})^{*})$ whose underlying Lie group is $G_{0}$ and whose Lie superalgebra is
$\mathfrak{g}$. The motivation is to study the possible
supersymmetrizations of a given Lie group $G_{0}$ and the different
geometric structures that they may induce through their actions on a
supermanifold $\mathbf{M}.$ 

\subsection{Definition of the Moduli Space
$\mathrm{HC}(G_{0},\mathfrak{g})$} Let \(G_{0}\) be a Lie group and \(\mathfrak{g}=\mathfrak{g}_{0}\oplus\mathfrak{g}_{1}\) a Lie superalgebra, where \(\mathfrak{g}_{0}\) is the Lie algebra of \(G_{0}\).
We ask: how many SHCPs of the form \((G_{0},\mathfrak{g},\sigma)\) are there, up to isomorphism?
\\[4pt]
Suppose that $(\Phi,\phi):
(G_{0},\mathfrak{g},\sigma_{2})
\longrightarrow
(G_{0},\mathfrak{g},\sigma_{1})$ 
is an isomorphism of SHCPs. Then
\[
\Phi\in\mathrm{Aut}(G_{0}),
\qquad
\phi=\phi_{0}\oplus\phi_{1}\in\mathrm{Aut}(\mathfrak{g}),
\]
and these automorphisms satisfy $(d\Phi)_{e}
=
\phi\big|_{\mathfrak{g}_{0}}
=
\phi_{0},$ together with
\[
\phi\circ\sigma_{2}(g)
=
\sigma_{1}\bigl(\Phi(g)\bigr)\circ\phi
\qquad
\text{for every }g\in G_{0}.
\]
Equivalently, $\sigma_{2}(g)
=
\phi^{-1}
\circ
\sigma_{1}\bigl(\Phi(g)\bigr)
\circ
\phi
 \ \
\text{for every }g\in G_{0}.$ Consequently, the SHCP structures isomorphic to
$(G_{0},\mathfrak{g},\sigma)$ are precisely those belonging to the set

\begin{equation}\label{HCclass}
\big[(G_{0},\mathfrak{g},\sigma)\big]=\left\{
\left(
G_{0},
\mathfrak{g},
\phi^{-1}\circ\sigma\bigl(\Phi(\,\cdot\,)\bigr)\circ\phi
\right)
\;\middle|\;
\begin{array}{l}
\Phi\in\mathrm{Aut}(G_{0}),\\
\phi=\phi_{0}\oplus\phi_{1}\in\mathrm{Aut}(\mathfrak{g}),\\
(d\Phi)_{e}=\phi_{0}
\end{array}
\right\}.
\end{equation} In particular, if a representation $\sigma'$ cannot be written in the form
\[
\sigma'
=
\phi^{-1}\circ\sigma\bigl(\Phi(\,\cdot\,)\bigr)\circ\phi,
\]
where $\Phi\in\mathrm{Aut}(G_{0})$ and
$\phi=\phi_{0}\oplus\phi_{1}\in\mathrm{Aut}(\mathfrak{g})$ satisfy $(d\Phi)_{e}=\phi_{0},$ as indicated in \eqref{HCclass}, then $(G_{0},\mathfrak{g},\sigma')$ is not isomorphic to $(G_{0},\mathfrak{g},\sigma).$
\\[6pt] We denote the set of all SHCP structures of the form \((G_{0},\mathfrak{g},\sigma)\) by
\[
\widetilde{\mathrm{HC}}(G_{0},\mathfrak{g})
=\biggl\{\,\sigma:G_{0}\to \mathrm{Aut}(\mathfrak{g})\ \Big|\ \sigma(\cdot)\big|_{\mathfrak{g}_{0}}=\mathrm{Ad}_{G_{0}}(\cdot),\ (d\sigma)_{e}=\mathrm{ad}\,\biggr\}.
\]
On \(\widetilde{\mathrm{HC}}(G_{0},\mathfrak{g})\) we define an equivalence relation as follows:
\(\sigma\sim\sigma'\) if there exist \(\Phi\in \mathrm{Aut}(G_{0})\) and \(\phi=\phi_{0}\oplus\phi_{1}\in \mathrm{Aut}(\mathfrak{g})\) such that
\((d\Phi)_{e}=\phi_{0}\) and
\[
\sigma'(\cdot)=\phi^{-1}\circ \sigma\bigl(\Phi(\cdot)\bigr)\circ \phi.
\]
The space of isomorphism classes is then the quotient $\mathrm{HC}(G_{0},\mathfrak{g})=\widetilde{\mathrm{HC}}(G_{0},\mathfrak{g})/\sim.$ We call \(\mathrm{HC}(G_{0},\mathfrak{g})\) the \emph{moduli space of SHCP structures of the form \((G_{0},\mathfrak{g},\sigma)\).}
In general, no description of this space is known. Given the equivalence of categories between Lie supergroups and SHCPs,
the space $\mathrm{HC}(G_{0},\mathfrak{g})$ parametrizes all isomorphism classes of Lie supergroups \((G_{0},\mathcal{A}_{G_{0}})\)
whose Lie superalgebra is \(\mathfrak{g}\). 

\subsection{Initial Obstructions}

Let $G_{0}$ be a Lie group and $\mathfrak{g}=\mathfrak{g}_{0}\oplus\mathfrak{g}_{1}$ a Lie superalgebra with $\mathfrak{g}_{0}$ the Lie algebra of $G_{0}$. Then $\sigma\in\widetilde{\mathrm{HC}}(G_{0},\mathfrak{g})$ is a representation $\sigma:G_{0}\to \mathrm{Aut}(\mathfrak{g}),$ which, in matrix form with respect to a homogeneous basis $\{e_{i};\varepsilon_{\mu}\}$ of $\mathfrak{g}=\mathfrak{g}_{0}\oplus\mathfrak{g}_{1}$, is given by
\[
\sigma(g)=\begin{pmatrix}
    \mathrm{Ad}_{G_{0}}(g) & 0 \\[3pt]
    0 & \sigma_{1}(g)
\end{pmatrix}.
\]
By Remark \ref{aut}, the homomorphism $\mathrm{res}(\mathfrak{g})_{0}$ is not surjective in general. Therefore, there may exist an element $g\in G_{0}$ such that $\mathrm{Ad}_{G_{0}}(g)\in\mathrm{Aut}(\mathfrak{g}_{0})$ cannot be extended to an automorphism $\mathrm{Ad}_{G_{0}}(g)+\phi_{1}\in\mathrm{Aut}(\mathfrak{g}).$ Thus, a first necessary condition for the existence of an SHCP
structure $(G_{0},\mathfrak{g},\sigma)$ is
\[
\mathrm{Ad}_{G_{0}}(G_{0})
\subseteq
\mathrm{res}(\mathfrak{g})_{0}\bigl(\mathrm{Aut}(\mathfrak{g})\bigr),
\]
that is, the image of the homomorphism \eqref{authom} must contain every
automorphism of the form $\mathrm{Ad}_{G_{0}}(g)$, with $g\in G_{0}$. The failure of this condition results from the combination of two
factors: the Lie group $G_{0}$ is disconnected, and there exists an
element $g\in G_{0}$ outside the identity component such that $\mathrm{Ad}_{G_{0}}(g)
\notin
\mathrm{res}(\mathfrak{g})_{0}\bigl(\mathrm{Aut}(\mathfrak{g})\bigr).$ In other words, the adjoint action of some disconnected component of
$G_{0}$ cannot be extended to an automorphism of the full Lie
superalgebra $\mathfrak{g}$, as will be illustrated in
Section~\ref{emptyHC}. Consequently, we have the following
proposition.

\begin{Prop}
Let $G_{0}$ be a connected Lie group and let $\mathfrak{g}
=
\mathfrak{g}_{0}\oplus\mathfrak{g}_{1}$ be a Lie superalgebra whose even part $\mathfrak{g}_{0}$ is the Lie
algebra of $G_{0}$. Then
\[
\mathrm{Ad}_{G_{0}}(G_{0})
\subseteq
\mathrm{res}(\mathfrak{g})_{0}
\bigl(\mathrm{Aut}(\mathfrak{g})\bigr).
\]
\end{Prop}

\begin{proof}
Let $\pi:\widetilde{G}_{0}\longrightarrow G_{0}$ be the universal covering homomorphism. Since $G_{0}$ is connected, we
have $\mathrm{Ad}_{\widetilde{G}_{0}}(\widetilde g)
=
\mathrm{Ad}_{G_{0}}\bigl(\pi(\widetilde g)\bigr)$ for every $\widetilde g\in\widetilde{G}_{0}$. In particular,
\[
\mathrm{Ad}_{\widetilde{G}_{0}}(\widetilde{G}_{0})
=
\mathrm{Ad}_{G_{0}}(G_{0})
\]
as subgroups of $\mathrm{Aut}(\mathfrak{g}_{0})$. Now consider the adjoint representation of $\mathfrak{g}$ restricted
to its even part $\left.\mathrm{ad}\right|_{\mathfrak{g}_{0}}:
\mathfrak{g}_{0}
\longrightarrow
\mathrm{Der}(\mathfrak{g})_{0}.$ By Lie's second theorem (see \cite[Theorem~3.27]{Warner}), this representation integrates uniquely to a $\widetilde{A}:
\widetilde{G}_{0}
\longrightarrow
\mathrm{Aut}(\mathfrak{g}).$ Its restriction to $\mathfrak{g}_{0}$ satisfies $\left.\widetilde{A}(\widetilde g)\right|_{\mathfrak{g}_{0}}
=
\mathrm{Ad}_{\widetilde{G}_{0}}(\widetilde g)
=
\mathrm{Ad}_{G_{0}}(g)$ for every $\widetilde g\in\pi^{-1}(g)$. Therefore, $\mathrm{Ad}_{G_{0}}(g)
=
\mathrm{res}(\mathfrak{g})_{0}
\bigl(\widetilde{A}(\widetilde g)\bigr),$ and hence
\[
\mathrm{Ad}_{G_{0}}(G_{0})
=
\mathrm{res}(\mathfrak{g})_{0}
\bigl(\widetilde{A}(\widetilde{G}_{0})\bigr)
\subseteq
\mathrm{res}(\mathfrak{g})_{0}
\bigl(\mathrm{Aut}(\mathfrak{g})\bigr).
\]
\end{proof}

Consequently, we have the following corollary.

\begin{Coro}
Let $G_{0}$ be a disconnected Lie group, and let $\mathfrak{g}
=
\mathfrak{g}_{0}\oplus\mathfrak{g}_{1}$ be a Lie superalgebra whose even part $\mathfrak{g}_{0}$ is the Lie
algebra of $G_{0}$. If
\[
\mathrm{Ad}_{G_{0}}(G_{0})
\not\subseteq
\mathrm{res}(\mathfrak{g})_{0}
\bigl(\mathrm{Aut}(\mathfrak{g})\bigr),
\]
then $\mathrm{HC}(G_{0},\mathfrak{g})=\varnothing.$ 
\end{Coro}

\begin{Rem}
A Lie superalgebra $\mathfrak{g}
=
\mathfrak{g}_{0}\oplus\mathfrak{g}_{1}$ may be regarded as a kind of extension of its even Lie algebra
$\mathfrak{g}_{0}$. However, this interpretation must be treated with
some care, since the restriction homomorphism $\mathrm{res}(\mathfrak{g})_{0}:
\mathrm{Aut}(\mathfrak{g})
\longrightarrow
\mathrm{Aut}(\mathfrak{g}_{0})$ is not surjective in general. In particular, when $G_{0}$ is
disconnected, the inclusion $$\mathrm{Ad}_{G_{0}}(G_{0})
\subseteq
\mathrm{res}(\mathfrak{g})_{0}
\bigl(\mathrm{Aut}(\mathfrak{g})\bigr)$$ may fail. In such a case, the geometry determined by $G_{0}$ and
$\mathfrak{g}_{0}$ cannot be supersymmetrized by means of the Lie
superalgebra $\mathfrak{g}
=
\mathfrak{g}_{0}\oplus\mathfrak{g}_{1}.$ Thus, for a disconnected Lie group, the emptiness of the moduli space
$\mathrm{HC}(G_{0},\mathfrak{g})$ may detect an obstruction to such a
supersymmetrization.
\end{Rem}

Recall that, by the characterization given in
\ref{OASVliesup}, the Lie superalgebra $\mathfrak{g}$ is determined by
a triple $(\mathfrak{g}_{0},\rho,\Gamma)$. As shown in Section
\ref{defSHCP}, every
$\sigma\in\widetilde{\mathrm{HC}}(G_{0},\mathfrak{g})$ has the form $\sigma(g)
=
\operatorname{Ad}_{G_{0}}(g)\oplus\sigma_{1}(g),
 \ g\in G_{0},$ where the even component is given. Therefore,
$\widetilde{\mathrm{HC}}(G_{0},\mathfrak{g})$ can be identified with
the set
\begin{equation}\label{remHC}
\left\{
\sigma_{1}:G_{0}\longrightarrow\mathrm{GL}(\mathfrak{g}_{1})
\;\middle|\;
\begin{array}{l}
\sigma_{1}\text{ is a representation},\\
(d\sigma_{1})_{e}=\rho,\\
\operatorname{Ad}_{G_{0}}(g)\oplus\sigma_{1}(g)
\in\operatorname{Aut}(\mathfrak{g})
\text{ for every }g\in G_{0}
\end{array}
\right\}.
\end{equation}

\begin{Rem}\label{HCchido}
For $\sigma,\sigma'
\in
\widetilde{\mathrm{HC}}(G_{0},\mathfrak{g}),$ we have $\sigma\sim\sigma'$ if and only if there exist
\[
\Phi\in\mathrm{Aut}(G_{0})
\qquad\text{and}\qquad
\phi=\phi_{0}\oplus\phi_{1}\in\mathrm{Aut}(\mathfrak{g})
\]
such that $(d\Phi)_{e}=\phi_{0}$ and $\sigma'(g)(y)
=
\bigl(
\phi_{1}^{-1}
\circ
\sigma(\Phi(g))
\circ
\phi_{1}
\bigr)(y)$ for every $g\in G_{0}$ and $y\in\mathfrak{g}_{1}$. Therefore, $\mathrm{HC}(G_{0},\mathfrak{g})
=
\widetilde{\mathrm{HC}}(G_{0},\mathfrak{g})/\sim.$ Given an isomorphism class $[\sigma_{1}]
\in
\mathrm{HC}(G_{0},\mathfrak{g}),$ each representative $\sigma_{1}$ determines the SHCP
$$\left(
G_{0},
\mathfrak{g},
\mathrm{Ad}_{G_{0}}\oplus\sigma_{1}
\right).$$ 
\end{Rem}

Thus, $\widetilde{\mathrm{HC}}(G_{0},\mathfrak{g})$ describes the
different ways in which the infinitesimal representation $\rho:\mathfrak{g}_{0}\longrightarrow
\mathfrak{gl}(\mathfrak{g}_{1})$ can be integrated to a representation of $G_{0}$ compatible with the
Lie superalgebra structure of $\mathfrak{g}$. By Lie's second theorem, if $G_{0}$ is simply connected, then there
exists a unique representation $\sigma_{1}:G_{0}\longrightarrow\mathrm{GL}(\mathfrak{g}_{1})$ such that $(d\sigma_{1})_{e}=\rho.$ This suggests that, in this case, the moduli space
$\mathrm{HC}(G_{0},\mathfrak{g})$ consists of a single point.

\subsection{Simply Connected Case}

\begin{Lema}
Let $G_{0}$ be a simply connected Lie group, and let $\mathfrak{g}
=
\mathfrak{g}_{0}\oplus\mathfrak{g}_{1}$ be a Lie superalgebra whose even part $\mathfrak{g}_{0}$ is the Lie
algebra of $G_{0}$. Suppose that $\mathfrak{g}$ is characterized by the
triple $(\mathfrak{g}_{0},\rho,\Gamma).$ Then the moduli space $\mathrm{HC}(G_{0},\mathfrak{g})$ consists of exactly one point.
\end{Lema}

\begin{proof}
Consider the adjoint representation of $\mathfrak{g}$ restricted to
its even part:
$$\left.\mathrm{ad}\right|_{\mathfrak{g}_{0}}:
\mathfrak{g}_{0}
\longrightarrow
\mathrm{Der}(\mathfrak{g})_{0}.$$ 
Since $G_{0}$ is simply connected, Lie's second theorem yields a unique
representation $A:G_{0}\longrightarrow\mathrm{Aut}(\mathfrak{g})$ such that $(dA)_{e}
=
\left.\mathrm{ad}\right|_{\mathfrak{g}_{0}}.$ Likewise, there exists a unique representation $\sigma_{1}:G_{0}\longrightarrow\mathrm{GL}(\mathfrak{g}_{1})$ such that $(d\sigma_{1})_{e}=\rho.$ Now consider the representation
\[
\mathrm{Ad}_{G_{0}}\oplus\sigma_{1}:
G_{0}
\longrightarrow
\mathrm{Aut}(\mathfrak{g}_{0})
\times
\mathrm{GL}(\mathfrak{g}_{1})
\subseteq
\mathrm{GL}(\mathfrak{g}),
\]
defined by $(\mathrm{Ad}_{G_{0}}\oplus\sigma_{1})(g)
=
\mathrm{Ad}_{G_{0}}(g)\oplus\sigma_{1}(g).$ For every $x_{0}\in\mathfrak{g}_{0}$, its differential satisfies
\[
d(\mathrm{Ad}_{G_{0}}\oplus\sigma_{1})_{e}(x_{0})
=
(d\mathrm{Ad}_{G_{0}})_{e}(x_{0})
\oplus
(d\sigma_{1})_{e}(x_{0})
=
\left.\mathrm{ad}(x_{0})\right|_{\mathfrak{g}_{0}}
\oplus
\left.\mathrm{ad}(x_{0})\right|_{\mathfrak{g}_{1}}
=
\mathrm{ad}(x_{0}).
\]
By uniqueness, $A=\mathrm{Ad}_{G_{0}}\oplus\sigma_{1}.$ Consequently, $\mathrm{Ad}_{G_{0}}(g)\oplus\sigma_{1}(g)
\in\mathrm{Aut}(\mathfrak{g})$ for every $g\in G_{0}$. Therefore, $\sigma_{1}\in\widetilde{\mathrm{HC}}(G_{0},\mathfrak{g}).$ The uniqueness of $\sigma_{1}$ implies that
$\widetilde{\mathrm{HC}}(G_{0},\mathfrak{g})$ contains exactly one
element, and hence $\mathrm{HC}(G_{0},\mathfrak{g})$ consists of exactly
one point.
\end{proof}

\subsection{Connected Case}

When the group $G_{0}$ is connected but not simply connected, we have
the following lemma.

\begin{Lema}
Let $G_{0}$ be a connected but not simply connected Lie group, and let $\mathfrak{g}
=
\mathfrak{g}_{0}\oplus\mathfrak{g}_{1}$ be a Lie superalgebra whose even part $\mathfrak{g}_{0}$ is the Lie
algebra of $G_{0}$. Suppose that $\mathfrak{g}$ is characterized by the
triple $(\mathfrak{g}_{0},\rho,\Gamma).$ Then there are only two possibilities for the moduli space $\mathrm{HC}(G_{0},\mathfrak{g}):$ 
it either consists of exactly one point or is empty.
\end{Lema}

\begin{proof}
Suppose that $G_{0}$ is connected but not simply connected, and let
\[
\pi:\widetilde{G}_{0}\longrightarrow G_{0}
\]
be its universal covering homomorphism. Since $\widetilde{G}_{0}$ is
simply connected, there exists a unique representation $\widetilde{\sigma}_{1}:
\widetilde{G}_{0}
\longrightarrow
\mathrm{GL}(\mathfrak{g}_{1})$ such that $(d\widetilde{\sigma}_{1})_{e}=\rho.$ A representation $\sigma_{1}:
G_{0}
\longrightarrow
\mathrm{GL}(\mathfrak{g}_{1})$ integrating $\rho$ exists if and only if $\ker(\pi)
\subseteq
\ker(\widetilde{\sigma}_{1}).$ If this condition holds, then $\widetilde{\sigma}_{1}$ descends to the
unique representation
$\sigma_{1}:
G_{0}
\longrightarrow
\mathrm{GL}(\mathfrak{g}_{1})$ given by $\sigma_{1}(g)
=
\widetilde{\sigma}_{1}(\widetilde g),
 \   
\widetilde g\in\pi^{-1}(g).$ It remains to verify that $$\mathrm{Ad}_{G_{0}}(g)\oplus\sigma_{1}(g)
\in
\mathrm{Aut}(\mathfrak{g})$$ for every $g\in G_{0}$. Define $A:G_{0}\longrightarrow\mathrm{GL}(\mathfrak{g}),
 \
A(g)
=
\mathrm{Ad}_{G_{0}}(g)\oplus\sigma_{1}(g).$ For every $x\in\mathfrak{g}_{0}$, its differential at the identity is
\[
(dA)_{e}(x)
=
\left.\mathrm{ad}(x)\right|_{\mathfrak{g}_{0}}
\oplus
\left.\mathrm{ad}(x)\right|_{\mathfrak{g}_{1}}
=
\mathrm{ad}(x)
\in
\mathrm{Der}(\mathfrak{g})_{0}.
\]
where $\mathrm{Der}(\mathfrak{g})_{0}$ is the Lie algebra of
$\mathrm{Aut}(\mathfrak{g})$. If $g=\exp(x)$, then
\[
A(g)
=
A(\exp(x))
=
\exp\bigl((dA)_{e}(x)\bigr)
=
\exp\bigl(\mathrm{ad}(x)\bigr)
\in
\mathrm{Aut}(\mathfrak{g}).
\]
Since $G_{0}$ is connected, it is generated by any neighborhood of the
identity. Therefore, $A(g)\in\mathrm{Aut}(\mathfrak{g})$ for every $g\in G_{0}$. Hence $\sigma_{1}\in
\widetilde{\mathrm{HC}}(G_{0},\mathfrak{g}),$ and the uniqueness of $\sigma_{1}$ implies that
$\mathrm{HC}(G_{0},\mathfrak{g})$ consists of a single point.
\\

Conversely, if $\ker(\pi)
\not\subseteq
\ker(\widetilde{\sigma}_{1}),$ then $\widetilde{\sigma}_{1}$ does not descend to a representation of
$G_{0}$. Consequently, $\mathrm{HC}(G_{0},\mathfrak{g})=\varnothing.$
\end{proof}

\subsection{Disconnected Case and Topology of $\mathrm{HC}(G_{0},\mathfrak{g})$}

So far, we have considered only cases in which the moduli space
$\mathrm{HC}(G_{0},\mathfrak{g})$ either consists of a single point or
is empty. As we shall see later, the situation may be different when
the Lie group $G_{0}$ is disconnected. To place the study of $\mathrm{HC}(G_{0},\mathfrak{g})$ within the
usual framework of moduli spaces, it is necessary to
endow it with a natural topology that allows us to study the structures
it parametrizes. To this end, we use the notation and results concerning extensions of
representations developed in Subsection~\ref{ext}.
\\

Let $G_{0}$ be a disconnected Lie group, and let $\mathfrak{g}
=
\mathfrak{g}_{0}\oplus\mathfrak{g}_{1}$ be a Lie superalgebra whose even part $\mathfrak{g}_{0}$ is the Lie
algebra of $G_{0}$. Recall that, by the characterization given in
\ref{OASVliesup}, the Lie superalgebra $\mathfrak{g}$ is determined by
the triple $(\mathfrak{g}_{0},\rho,\Gamma).$ Suppose that the identity component $(G_{0})_{e}$ admits an SHCP
structure and that
\[
\widetilde{\mathrm{HC}}
\bigl((G_{0})_{e},\mathfrak{g}\bigr)
=
\{\sigma_{1}\}
\]
contains a unique element. To determine
$\widetilde{\mathrm{HC}}(G_{0},\mathfrak{g})$, we must determine which
extensions of $\sigma_{1}:
(G_{0})_{e}
\longrightarrow
\mathrm{GL}(\mathfrak{g}_{1})$ to the whole group $G_{0}$ satisfy
\[
\mathrm{Ad}_{G_{0}}(g)\oplus\sigma'(g)
\in
\mathrm{Aut}(\mathfrak{g})
\]
for every $g\in G_{0}$. Thus,
\[
\widetilde{\mathrm{HC}}(G_{0},\mathfrak{g})
=
\bigg\{
\sigma'\in\mathrm{E}(\sigma_{1},G_{0}) \ 
\Big| \ 
\mathrm{Ad}_{G_{0}}(g)\oplus\sigma'(g)
\in\mathrm{Aut}(\mathfrak{g})
\text{ for every }g\in G_{0}
\bigg\},
\]
where $\mathrm{E}(\sigma_{1},G_{0})$ denotes the set of extensions of
$\sigma_{1}$ to $G_{0}$. According to Lemmas~\ref{ext1} and~\ref{ext2}, the set
\(\mathrm{E}(\sigma_{1},G_{0})\) can be identified with a subset of
the space of normalized functions $\operatorname{Map}_{*}
\bigl(
G_{0}/(G_{0})_{e},
\mathrm{GL}(\mathfrak{g}_{1})
\bigr),$ where
\[
\operatorname{Map}_{*}
\bigl(
G_{0}/(G_{0})_{e},
\mathrm{GL}(\mathfrak{g}_{1})
\bigr)
=
\left\{
\alpha:
G_{0}/(G_{0})_{e}
\longrightarrow
\mathrm{GL}(\mathfrak{g}_{1})
\;\middle|\;
\alpha\bigl((G_{0})_{e}\bigr)
=
\mathrm{id}_{\mathfrak{g}_{1}}
\right\}.
\]
The functions corresponding to extensions are those satisfying the
compatibility and multiplication conditions appearing in
Lemmas~\ref{ext1} and~\ref{ext2}. If the exact sequence \eqref{exact} splits, the multiplication condition reduces to the
requirement that \(\alpha\) be a group homomorphism. In this case,
\(\mathrm{E}(\sigma_{1},G_{0})\) is identified with a subset of $\mathrm{Hom}
\bigl(
G_{0}/(G_{0})_{e},
\mathrm{GL}(\mathfrak{g}_{1})
\bigr).$ If the sequence does not split, the corresponding functions need not
be group homomorphisms; instead, their failure to preserve
multiplication is governed by the elements of \((G_{0})_{e}\)
determined by the chosen representatives of the connected components. Set $\Lambda:=G_{0}/(G_{0})_{e}.$ The space of all functions $\alpha:
\Lambda
\longrightarrow
\mathrm{GL}(\mathfrak{g}_{1})$ is naturally identified with $$\mathrm{GL}(\mathfrak{g}_{1})^{\Lambda}
=
\prod_{\lambda\in\Lambda}
\mathrm{GL}(\mathfrak{g}_{1})$$ through the correspondence $\alpha
\longmapsto
\bigl(\alpha(\lambda)\bigr)_{\lambda\in\Lambda}.$ We endow
\(\mathrm{GL}(\mathfrak{g}_{1})^{\Lambda}\) with the product topology
and \(\mathrm{E}(\sigma_{1},G_{0})\) with the subspace topology
induced by the preceding identification. When the sequence splits,
the space $\mathrm{Hom}
\bigl(
\Lambda,
\mathrm{GL}(\mathfrak{g}_{1})
\bigr)$ is identified with the subset
\[
\left\{
(A_{\lambda})_{\lambda\in\Lambda}
\in
\mathrm{GL}(\mathfrak{g}_{1})^{\Lambda}
\;\middle|\;
A_{e_{\Lambda}}
=
\mathrm{id}_{\mathfrak{g}_{1}},
\quad
A_{\lambda_{i}}A_{\lambda_{j}}
=
A_{\lambda_{i}\lambda_{j}}
\text{ for all }
\lambda_{i},\lambda_{j}\in\Lambda
\right\}.
\]Consequently,
$\widetilde{\mathrm{HC}}(G_{0},\mathfrak{g})$ inherits the corresponding
subspace topology. Since $$\mathrm{HC}(G_{0},\mathfrak{g})
=
\widetilde{\mathrm{HC}}(G_{0},\mathfrak{g})/\sim,$$ we endow the moduli space $\mathrm{HC}(G_{0},\mathfrak{g})$ with the
quotient topology. We thus obtain the following lemma.

\begin{Lema}
Let $G_{0}$ be a disconnected Lie group, and let $\mathfrak{g}
=
\mathfrak{g}_{0}\oplus\mathfrak{g}_{1}$ be a Lie superalgebra whose even part $\mathfrak{g}_{0}$ is the Lie
algebra of $G_{0}$. Suppose that
\[
\operatorname{Ad}_{G_{0}}(G_{0})
\subseteq
\operatorname{res}(\mathfrak{g})_{0}
\bigl(\operatorname{Aut}(\mathfrak{g})\bigr).
\] If the identity component $(G_{0})_{e}$ admits an SHCP structure, let $\sigma_{1}
\in
\widetilde{\mathrm{HC}}
\bigl((G_{0})_{e},\mathfrak{g}\bigr)$ be the corresponding representation on $\mathfrak{g}_{1}$. Then
\[
\widetilde{\mathrm{HC}}(G_{0},\mathfrak{g})
=
\left\{
\sigma'
\in
\mathrm{E}(\sigma_{1},G_{0})
\;\middle|\;
\operatorname{Ad}_{G_{0}}(g)\oplus\sigma'(g)
\in
\operatorname{Aut}(\mathfrak{g})
\text{ for every }g\in G_{0}
\right\},
\]
and $\mathrm{HC}(G_{0},\mathfrak{g})
=
\widetilde{\mathrm{HC}}(G_{0},\mathfrak{g})/\sim.$ If $(G_{0})_{e}$ does not admit an SHCP structure compatible with
$\mathfrak{g}$, then $\widetilde{\mathrm{HC}}(G_{0},\mathfrak{g})
=
\mathrm{HC}(G_{0},\mathfrak{g})
=
\varnothing.$ 
\end{Lema}

\subsection{Procedure for Describing a Moduli Space
$\mathrm{HC}(G_{0},\mathfrak{g})$}

We now summarize the procedure for describing the moduli space
$\mathrm{HC}(G_{0},\mathfrak{g})$ associated with a Lie group $G_{0}$
and a Lie superalgebra $\mathfrak{g}
=
\mathfrak{g}_{0}\oplus\mathfrak{g}_{1},$ where $\mathfrak{g}_{0}$ is the Lie algebra of $G_{0}$. The procedure
depends on the connectedness properties of $G_{0}$.

\begin{enumerate}
    \item If $G_{0}$ is simply connected, then the infinitesimal
    representation
    \[
    \rho:
    \mathfrak{g}_{0}
    \longrightarrow
    \mathfrak{gl}(\mathfrak{g}_{1})
    \]
    integrates uniquely to a representation of $G_{0}$. Consequently,
    $\mathrm{HC}(G_{0},\mathfrak{g})$ consists of exactly one point.

    \item If $G_{0}$ is connected but not simply connected, let $\pi:\widetilde{G}_{0}\longrightarrow G_{0}$ be its universal covering homomorphism, and let $\widetilde{\sigma}_{1}:
    \widetilde{G}_{0}
    \longrightarrow
    \mathrm{GL}(\mathfrak{g}_{1})$ be the unique representation integrating $\rho$. If $\ker(\pi)
    \subseteq
    \ker(\widetilde{\sigma}_{1}),$ then $\widetilde{\sigma}_{1}$ descends to $G_{0}$ and
    $\mathrm{HC}(G_{0},\mathfrak{g})$ consists of exactly one point.
    Otherwise, $$\mathrm{HC}(G_{0},\mathfrak{g})=\varnothing.$$

    \item If $G_{0}$ is disconnected, we first describe
    $\mathrm{Aut}(\mathfrak{g})$ and verify the necessary condition $\mathrm{Ad}_{G_{0}}(G_{0})
    \subseteq
    \mathrm{res}(\mathfrak{g})_{0}
    \bigl(\mathrm{Aut}(\mathfrak{g})\bigr).$ If this inclusion fails, then
    \[
    \mathrm{HC}(G_{0},\mathfrak{g})=\varnothing.
    \]
    If it holds, we determine the SHCP structure on the identity
    component $(G_{0})_{e}$ and study its compatible extensions to
    $G_{0}$. The resulting moduli space is $\mathrm{HC}(G_{0},\mathfrak{g})
    =
    \widetilde{\mathrm{HC}}(G_{0},\mathfrak{g})/\sim,$ where $\sim$ denotes isomorphism of SHCP structures.
\end{enumerate}

\section{Examples}\label{examples}

\subsection{Accessible Examples}\label{trivex} 

It is well known that there are exactly three isomorphism classes of real Lie superalgebras of dimension $1|1$, which we denote by
$\mathfrak{a}$, $\mathfrak{s}$, and $\mathfrak{q}$. Let
$\{e_{1};\varepsilon_{1}\}$ be a homogeneous basis, where $e_{1}$ is even and $\varepsilon_{1}$ is odd. Their nonzero Lie superbrackets are described as follows:

\begin{enumerate}
    \item The abelian Lie superalgebra $\mathfrak{a}$: $ \llbracket e_{1},\varepsilon_{1}\rrbracket=0,
     \ 
    \llbracket\varepsilon_{1},\varepsilon_{1}\rrbracket=0.$

    \item The semidirect Lie superalgebra $\mathfrak{s}$: $\llbracket e_{1},\varepsilon_{1}\rrbracket=\varepsilon_{1},
     \
    \llbracket\varepsilon_{1},\varepsilon_{1}\rrbracket=0.$ 
    \item The quadratic Lie superalgebra $\mathfrak{q}$: $\llbracket e_{1},\varepsilon_{1}\rrbracket=0,
     \ 
    \llbracket\varepsilon_{1},\varepsilon_{1}\rrbracket=e_{1}.$ \end{enumerate}

 As shown in the characterization \ref{OASVliesup}, these Lie superalgebras are determined by the triples $(\mathfrak{a}_{0},\rho_{\mathfrak{a}},\Gamma_{\mathfrak{a}})$, $(\mathfrak{s}_{0},\rho_{\mathfrak{s}},\Gamma_{\mathfrak{s}})$, and $(\mathfrak{q}_{0},\rho_{\mathfrak{q}},\Gamma_{\mathfrak{q}})$. In each case, the corresponding representations are the following:

\begin{enumerate}
    \item $\rho_{\mathfrak{a}}\equiv0$.
    \item $\rho_{\mathfrak{s}}(\lambda e_{1})(\varepsilon_{1})=\lambda\varepsilon_{1}$.
    \item $\rho_{\mathfrak{q}}\equiv0$.
\end{enumerate}

The corresponding automorphism groups are as follows:

\begin{enumerate}

\item Since $\mathfrak{a}$ is abelian, we have
\[
\mathrm{Aut}(\mathfrak{a})
=
\mathrm{GL}(\mathfrak{a}_{0})\times\mathrm{GL}(\mathfrak{a}_{1})
\cong
\mathrm{GL}(1,\mathbb{R})\times\mathrm{GL}(1,\mathbb{R}).
\]

\item Given $\phi\in\mathrm{Aut}(\mathfrak{s})$, we have
\[
\lambda_{1}\varepsilon_{1}
=
\phi(\varepsilon_{1})
=
\phi\bigl(\llbracket e_{1},\varepsilon_{1}\rrbracket\bigr)
=
\llbracket\phi(e_{1}),\phi(\varepsilon_{1})\rrbracket
=
\llbracket\lambda_{0}e_{1},\lambda_{1}\varepsilon_{1}\rrbracket
=
\lambda_{0}\lambda_{1}\varepsilon_{1}.
\]
Therefore, $\lambda_{0}=1$, and hence $\mathrm{Aut}(\mathfrak{s})
=
\{\mathrm{id}_{\mathfrak{s}_{0}}\}\times
\mathrm{GL}(\mathfrak{s}_{1}).$

\item If $\phi\in\mathrm{Aut}(\mathfrak{q})$, then
\[
\lambda_{0}e_{1}
=
\phi(e_{1})
=
\phi\bigl(\llbracket\varepsilon_{1},\varepsilon_{1}\rrbracket\bigr)
=
\llbracket\phi(\varepsilon_{1}),\phi(\varepsilon_{1})\rrbracket
=
\llbracket\lambda_{1}\varepsilon_{1},
\lambda_{1}\varepsilon_{1}\rrbracket
=
\lambda_{1}^{2}e_{1}.
\]
Therefore, $\lambda_{0}=\lambda_{1}^{2}$, and hence $$\mathrm{Aut}(\mathfrak{q})
=
\{(\lambda^{2}\mathrm{id}_{\mathfrak{q}_{0}})
\oplus
(\lambda\mathrm{id}_{\mathfrak{q}_{1}})
:\lambda\in\mathbb{R}^{\times}\}
\cong
\mathrm{GL}(1,\mathbb{R}).$$

\end{enumerate}

Now consider the additive group $\mathbb{R}$. Since $\mathbb{R}$ is simply connected, each of the three spaces
$\mathrm{HC}(\mathbb{R},\mathfrak{a})$,
$\mathrm{HC}(\mathbb{R},\mathfrak{s})$, and
$\mathrm{HC}(\mathbb{R},\mathfrak{q})$
consists of a single point. Therefore, the supermanifold
$\mathbb{R}^{1|1}$ admits three Lie supergroup structures extending the additive group structure of $\mathbb{R}$, as was already known.
\\

For the unit circle $\mathbb{S}^{1}\subset\mathbb{C}$ equipped with the multiplicative group structure inherited from $\mathbb{C}$, the group is also abelian. This group is connected but not simply connected. To determine the moduli spaces $\mathrm{HC}(\mathbb{S}^{1},\mathfrak{a})$, $\mathrm{HC}(\mathbb{S}^{1},\mathfrak{s})$, and $\mathrm{HC}(\mathbb{S}^{1},\mathfrak{q})$, we must analyze when the representations $\rho_{\mathfrak{a}}$, $\rho_{\mathfrak{s}}$, and $\rho_{\mathfrak{q}}$ descend to representations of $\mathbb{S}^{1}$. For $\mathfrak{a}$, we have $\rho_{\mathfrak{a}}\equiv0$. Since $\mathbb{R}$ is the universal covering group of $\mathbb{S}^{1}$, with covering map $\pi:\mathbb{R}\to\mathbb{S}^{1}, \ \pi(x)=e^{ix},$ the representation satisfying
$(d\widetilde{\sigma}_{\mathfrak{a}})_{0}=\rho_{\mathfrak{a}}$
is $\widetilde{\sigma}_{\mathfrak{a}}:\mathbb{R}\to\mathrm{GL}(\mathfrak{a}_{1}), \ 
\widetilde{\sigma}_{\mathfrak{a}}(x)=\mathbbm{1}_{1}.$ Since $\ker(\pi)=\{2\pi k:k\in\mathbb{Z}\}
\subset
\ker(\widetilde{\sigma}_{\mathfrak{a}}),$ the representation $\widetilde{\sigma}_{\mathfrak{a}}$ descends to the representation
\[
\sigma_{\mathfrak{a}}:\mathbb{S}^{1}\to\mathrm{GL}(\mathfrak{a}_{1}),\qquad
\sigma_{\mathfrak{a}}(e^{i\theta})=\mathbbm{1}_{1}.
\]
Therefore, $\mathrm{HC}(\mathbb{S}^{1},\mathfrak{a})$ consists of a single element.
\\

For $\mathfrak{s}$, we have $\rho_{\mathfrak{s}}:\mathfrak{s}_{0}\to\mathfrak{gl}(\mathfrak{s}_{1}), \ 
\rho_{\mathfrak{s}}(\lambda e_{1})=\lambda\mathbbm{1}_{1}.$ This representation integrates to $\widetilde{\sigma}_{\mathfrak{s}}:\mathbb{R}\to\mathrm{GL}(\mathfrak{s}_{1}), \ 
\widetilde{\sigma}_{\mathfrak{s}}(x)=e^{x}\mathbbm{1}_{1}.$ 
However, $\ker(\widetilde{\sigma}_{\mathfrak{s}})=\{0\},$ and therefore
\[
\ker(\pi)\not\subset\ker(\widetilde{\sigma}_{\mathfrak{s}}).
\]
Thus, $\widetilde{\sigma}_{\mathfrak{s}}$ does not descend to a representation of $\mathbb{S}^{1}$. Consequently, $\mathrm{HC}(\mathbb{S}^{1},\mathfrak{s})=\varnothing.$
\\

Finally, for $\mathfrak{q}$, we have $\rho_{\mathfrak{q}}\equiv0$. The analysis is the same as in the case of $\mathfrak{a}$, and therefore $\mathrm{HC}(\mathbb{S}^{1},\mathfrak{q})$ consists of a single point. Consequently, the supermanifold
\[
\mathbb{S}^{1|1}
=
(\mathbb{S}^{1},\mathcal{C}^{\infty}_{\mathbb{S}}\otimes\bigwedge(\mathbb{R})^{*})
\]
admits two Lie supergroup structures extending the multiplicative group structure, with Lie superalgebras $\mathfrak{a}$ and $\mathfrak{q}$.

\subsection{Non-Supersymmetrizable Examples}\label{emptyHC}

Let $G_{0}=O(1,1)$ the toy Lorentz group. This is a
one-dimensional Lie group with four connected components, represented
by $\mathbbm{1}_{2}$, $\mathbf{P}$, $\mathbf{T}$, and $\mathbf{PT}$. Its Lie algebra is
$\mathfrak{o}(1,1)\cong\mathbb{R}$, and its adjoint representation
satisfies
\[
\operatorname{Ad}_{O(1,1)}(O(1,1))
=
\left\{
\operatorname{id}_{\mathfrak{o}(1,1)},
-\operatorname{id}_{\mathfrak{o}(1,1)}
\right\}.
\]
More precisely, the adjoint action is
$-\operatorname{id}_{\mathfrak{o}(1,1)}$ on the components represented
by $\mathbf{P}$ and $\mathbf{T}$. First, consider the semidirect Lie superalgebra
\[
\mathfrak{s}
=
\operatorname{Span}_{\mathbb{R}}\{e_{1}\}
\oplus
\operatorname{Span}_{\mathbb{R}}\{\varepsilon_{1}\},
\qquad
\llbracket e_{1},\varepsilon_{1}\rrbracket
=
\varepsilon_{1},
\]
whose even part is identified with $\mathfrak{o}(1,1)$. Its
automorphism group is
\[
\operatorname{Aut}(\mathfrak{s})
=
\left\{
\operatorname{id}_{\mathfrak{s}_{0}}
\oplus
\lambda\operatorname{id}_{\mathfrak{s}_{1}}
\;\middle|\;
\lambda\in\mathbb{R}^{\times}
\right\}.
\]
Hence, $\operatorname{res}(\mathfrak{s})_{0}
\bigl(\operatorname{Aut}(\mathfrak{s})\bigr)
=
\left\{\operatorname{id}_{\mathfrak{s}_{0}}\right\},$ and therefore $\operatorname{Ad}_{O(1,1)}(O(1,1))
\not\subseteq
\operatorname{res}(\mathfrak{s})_{0}
\bigl(\operatorname{Aut}(\mathfrak{s})\bigr).$ Consequently, $\mathrm{HC}\bigl(O(1,1),\mathfrak{s}\bigr)
=
\varnothing.$

Similarly, consider the quadratic Lie superalgebra $$\mathfrak{q}
=
\operatorname{Span}_{\mathbb{R}}\{e_{1}\}
\oplus
\operatorname{Span}_{\mathbb{R}}\{\varepsilon_{1}\},
 \ 
\llbracket\varepsilon_{1},\varepsilon_{1}\rrbracket
=
e_{1}.$$ Every automorphism of $\mathfrak q$ has the form $\lambda^{2}\operatorname{id}_{\mathfrak{q}_{0}}
\oplus
\lambda\operatorname{id}_{\mathfrak{q}_{1}},
 \ 
\lambda\in\mathbb{R}^{\times}.$ Thus, $$\operatorname{res}(\mathfrak{q})_{0}
\bigl(\operatorname{Aut}(\mathfrak{q})\bigr)
=
\left\{
a\operatorname{id}_{\mathfrak{q}_{0}}
\;\middle|\;
a>0
\right\},$$ which does not contain
$-\operatorname{id}_{\mathfrak{q}_{0}}$. It follows that $\operatorname{Ad}_{O(1,1)}(O(1,1))
\not\subseteq
\operatorname{res}(\mathfrak{q})_{0}
\bigl(\operatorname{Aut}(\mathfrak{q})\bigr),$ and hence $\mathrm{HC}\bigl(O(1,1),\mathfrak{q}\bigr)
=
\varnothing.$

\subsection{A Nontrivial Example}

Consider the Lie group
\[
G_{0}
=
\left\{
\begin{pmatrix}
e^{x} & 0\\
0 & 2^{n}
\end{pmatrix}
\bigg| \ 
x\in\mathbb{R},\ n\in\mathbb{Z}
\right\}
\subseteq
\mathrm{GL}(2,\mathbb{R}).
\]
This is a closed, abelian, one-dimensional Lie subgroup isomorphic to
$\mathbb{R}\times\mathbb{Z}$. It has countably infinitely many connected
components, indexed by the elements of $\mathbb{Z}$. Its identity
component is
\[
(G_{0})_{e}
=
\left\{
\begin{pmatrix}
e^{x} & 0\\
0 & 1
\end{pmatrix}
\bigg| \ 
x\in\mathbb{R}
\right\}
\cong
\mathbb{R}\times\{0\},
\]
and therefore $G_{0}/(G_{0})_{e}\cong\mathbb{Z}.$ Now consider the abelian Lie superalgebra $\mathfrak{a}
=
\mathfrak{a}_{0}\oplus\mathfrak{a}_{1}$ 
of dimension $1|1$. It is characterized by the triple $\mathfrak{a}
=
(\mathfrak{a}_{0},\rho_{\mathfrak{a}},\Gamma_{\mathfrak{a}}),$ where
\[
\rho_{\mathfrak{a}}\equiv 0,
\qquad
\Gamma_{\mathfrak{a}}\equiv 0.
\]
Moreover, $\mathrm{Aut}(\mathfrak{a})
=
\mathrm{GL}(\mathfrak{a}_{0})
\times
\mathrm{GL}(\mathfrak{a}_{1}).$ Since $G_{0}$ is abelian,
\[
\mathrm{Ad}_{G_{0}}(G_{0})
=
\{\mathrm{id}_{\mathfrak{a}_{0}}\}
\subseteq
\mathrm{res}(\mathfrak{a})_{0}
\bigl(\mathrm{Aut}(\mathfrak{a})\bigr).
\] The representation $\rho_{\mathfrak{a}}\equiv 0$ integrates on
$(G_{0})_{e}$ to the trivial representation $$\sigma:
(G_{0})_{e}
\longrightarrow
\mathrm{GL}(\mathfrak{a}_{1}), \ \mathrm{given \ by} \ \sigma
\left(
\begin{pmatrix}
e^{x} & 0\\
0 & 1
\end{pmatrix}
\right)
=
\mathrm{id}_{\mathfrak{a}_{1}}.$$
This representation satisfies $(d\sigma)_{e}\equiv 0\equiv\rho_{\mathfrak{a}}.$ Since the exact sequence
\[
\{0\}
\longrightarrow
\mathbb{R}\times\{0\}
\longrightarrow
\mathbb{R}\times\mathbb{Z}
\longrightarrow
\mathbb{Z}
\longrightarrow
\{0\}
\]
splits, the set
$\mathrm{E}(\sigma,\mathbb{R}\times\mathbb{Z})$ is in bijective
correspondence with $\mathrm{Hom}
\bigl(\mathbb{Z},\mathrm{GL}(\mathfrak{a}_{1})\bigr)
\cong
\mathbb{R}^{\times}.$ Indeed, if $\alpha\in
\mathrm{Hom}
\bigl(\mathbb{Z},\mathrm{GL}(\mathfrak{a}_{1})\bigr),$ then $\alpha$ is determined by $\alpha(1)=\lambda,
 \ 
\alpha(n)=\lambda^{n},$
for some $\lambda\in\mathbb{R}^{\times}$. Therefore, for every $\lambda\in\mathbb{R}^{\times}$, there is an
extension

$$
\sigma_{\lambda}:
G_{0}
\longrightarrow
\mathrm{GL}(\mathfrak{a}_{1}) \ \ \mathrm{given \ by} \ \ \sigma_{\lambda}
\left(
\begin{pmatrix}
e^{x} & 0\\
0 & 2^{n}
\end{pmatrix}
\right)
=
\lambda^{n}\mathrm{id}_{\mathfrak{a}_{1}}.$$
Moreover,
\[
\mathrm{Ad}_{G_{0}}
\left(
\begin{pmatrix}
e^{x} & 0\\
0 & 2^{n}
\end{pmatrix}
\right)
\oplus
\sigma_{\lambda}
\left(
\begin{pmatrix}
e^{x} & 0\\
0 & 2^{n}
\end{pmatrix}
\right)
=
\mathrm{id}_{\mathfrak{a}_{0}}
\oplus
\lambda^{n}\mathrm{id}_{\mathfrak{a}_{1}}
\in
\mathrm{Aut}(\mathfrak{a}).
\]
Consequently, $\widetilde{\mathrm{HC}}(G_{0},\mathfrak{a})
\cong
\mathbb{R}^{\times}.$ Finally, we must determine how an automorphism
$\Phi\in\mathrm{Aut}(G_{0})$ acts on the connected components of
$G_{0}$. For
\[
\begin{pmatrix}
e^{x}&0\\
0&2^{n}
\end{pmatrix}
\in G_{0},
\]
the connected component containing this element is represented by
$n\in\mathbb{Z}$. If
\[
\Phi
\left(
\begin{pmatrix}
e^{x}&0\\
0&2^{n}
\end{pmatrix}
\right)
=
\begin{pmatrix}
e^{y}&0\\
0&2^{k}
\end{pmatrix},
\]
then the assignment $n\mapsto k$ defines an automorphism of
$\mathbb{Z}$. Therefore, there are only two possibilities: $k=n
 \ \text{or} \ 
k=-n.$ Now let $\sigma_{\lambda}
\in
\widetilde{\mathrm{HC}}(G_{0},\mathfrak{a}),
 \ 
\Phi\in\mathrm{Aut}(G_{0})$, and $\phi=\phi_{0}\oplus\phi_{1}\in\mathrm{Aut}(\mathfrak{a})$ with $d\Phi_{e}=\phi_{0}$. Since $\mathfrak{a}_{1}$ is one-dimensional, $\phi_{1}$ is a scalar
transformation and therefore commutes with
$\sigma_{\lambda}(g)$. Consequently,

$$\phi_{1}\circ
\sigma_{\lambda}
\left(
\Phi
\left(
\begin{pmatrix}
e^{x}&0\\
0&2^{n}
\end{pmatrix}
\right)
\right)
\circ\phi_{1}^{-1}=\begin{cases}
\lambda^{n}\mathrm{id}_{\mathfrak{a}_{1}},
& \\[1mm]
\lambda^{-n}\mathrm{id}_{\mathfrak{a}_{1}}.
& 
\end{cases}$$ Thus, $\sigma_{\lambda}\sim\sigma_{\lambda^{-1}}.$ It follows that $\mathrm{HC}(G_{0},\mathfrak{a})
\cong
\mathbb{R}^{\times}/(\lambda\sim\lambda^{-1}).$ Choosing in each equivalence class the representative satisfying
$|\lambda|\geq 1$, we obtain
\[
\mathrm{HC}(G_{0},\mathfrak{a})
\cong
(-\infty,-1]\cup[1,\infty).
\]
Therefore, the moduli space has two connected components and
continuum many points.
\\

We conclude here our study of the moduli spaces
$\mathrm{HC}(G_{0},\mathfrak{g})$. Several questions remain open. For
instance, under what conditions is
$\mathrm{HC}(G_{0},\mathfrak{g})$ discrete? When it is not discrete,
how complicated can its topology be?

Rather than pursuing these questions further, we now explore how
different points of $\mathrm{HC}(G_{0},\mathfrak{g})$ may give rise to
different supergeometric structures. Our main application will concern
the Lorentz group $O(1,3)$. To develop this application, we must first
introduce the theory of superlinear geometric structures.

\part{Superlinear Geometric Structures on
\texorpdfstring{$\mathbb{R}^{k|k}$}{R(k|k)}}
\label{part:superlinear-geometry}

In this second part, we develop the theory of superlinear geometric
structures on the supermanifold \(\mathbb{R}^{k|k}\). Starting from a
superbilinear morphism
\[
B:
\mathbb{R}^{k|k}\times\mathbb{R}^{k|k}
\longrightarrow
\mathbb{R}^{1|1}
\]
determined by a nonsingular symmetric matrix \(A_{B}\), we consider
the associated quadratic superform $\mathbf{Q}_{B}:
\mathbb{R}^{k|k}
\longrightarrow
\mathbb{R}^{1|1}.$ Although \(B\) and \(\mathbf{Q}_{B}\) have the same global
superlinear isometries, we show that \(\mathbf{Q}_{B}\) gives rise to
a richer infinitesimal geometry through the appearance of nontrivial
odd infinitesimal isometries. This leads naturally to the super
Harish--Chandra pair
\[
\bigl(
O(B_{\mathrm{red}}),
\mathfrak{o}(\mathbf{Q}_{B})
\bigr),
\]
which encodes the global and infinitesimal symmetries of this
superlinear geometry and connects the constructions of this part with
the moduli problem developed in the preceding one.

\section{Superlinear Geometric Structures on $\mathbb{R}^{k|k}$}

We begin with the results of O.~A.~Sánchez Valenzuela and
R.~Peniche~\cite{PenOasv,OASV} on superlinear and superbilinear
morphisms, reviewed in Section~\ref{suplinsubbil}. Within this
framework, the notion of a metric on $\mathbb{R}^{k}$ can be extended
naturally to the supermanifold $\mathbb{R}^{k|k}$.

Let $A_{B}$ be a non-degenerate symmetric $k\times k$ matrix. In canonical
linear coordinates on
$\mathbb{R}^{k|k}\times\mathbb{R}^{k|k}$, introduce the notation
\[
\mathbf{X}^{\top}
=
\begin{pmatrix}
x^{1}&
\cdots&
x^{k}
\end{pmatrix},
\qquad
\boldsymbol{\Theta}^{\top}
=
\begin{pmatrix}
\theta^{1}&
\cdots&
\theta^{k}
\end{pmatrix}
\]
for the coordinates on the first factor, and
\[
\mathbf{Y}^{\top}
=
\begin{pmatrix}
x^{k+1}&
\cdots&
x^{2k}
\end{pmatrix},
\qquad
\boldsymbol{\Xi}^{\top}
=
\begin{pmatrix}
\theta^{k+1}&
\cdots&
\theta^{2k}
\end{pmatrix}
\]
for the coordinates on the second factor. Let $\{x;\theta\}$ denote the
canonical coordinates on $\mathbb{R}^{1|1}$. We define the superbilinear morphism $B:
\mathbb{R}^{k|k}\times\mathbb{R}^{k|k}
\longrightarrow
\mathbb{R}^{1|1}$ by
\[
B^{*}(x)
=
\mathbf{X}^{\top}A_{B}\mathbf{Y}
+
\boldsymbol{\Theta}^{\top}A_{B}\boldsymbol{\Xi},
\ \
\text{and}
\ \
B^{*}(\theta)
=
\mathbf{X}^{\top}A_{B}\boldsymbol{\Xi}
+
\boldsymbol{\Theta}^{\top}A_{B}\mathbf{Y}.
\] The reduced morphism $B_{\mathrm{red}}:
\mathbb{R}^{k}\times\mathbb{R}^{k}
\longrightarrow
\mathbb{R}$ is the non-degenerate symmetric bilinear form determined by $A_{B}$.
\\

The corresponding quadratic superform $\mathbf{Q}_{B}:
\mathbb{R}^{k|k}
\longrightarrow
\mathbb{R}^{1|1}$ is given by
\[
\mathbf{Q}_{B}^{*}(x)
=
\mathbf{X}^{\top}A_{B}\mathbf{X}
+
\boldsymbol{\Theta}^{\top}A_{B}\boldsymbol{\Theta},
\ \
\text{and}
\ \
\mathbf{Q}_{B}^{*}(\theta)
=
\mathbf{X}^{\top}A_{B}\boldsymbol{\Theta}
+
\boldsymbol{\Theta}^{\top}A_{B}\mathbf{X}.
\] Its reduced morphism $(\mathbf{Q}_{B})_{\mathrm{red}}:
\mathbb{R}^{k}
\longrightarrow
\mathbb{R}$ coincides with the quadratic form associated with $B_{\mathrm{red}}$. Since the condition of preserving the quadratic superform
\(\mathbf{Q}_{B}\) is less restrictive than that of preserving the
superbilinear morphism \(B\), the model
\((\mathbb{R}^{k|k},\mathbf{Q}_{B})\) admits more infinitesimal
isometries. We now describe these additional symmetries explicitly.

\begin{Lema}
Let $A_{B}$ be a symmetric $k\times k$ matrix. Then the quadratic
superform $\mathbf{Q}_{B}:
\mathbb{R}^{k|k}
\longrightarrow
\mathbb{R}^{1|1}$ satisfies
\[
\mathbf{Q}_{B}^{*}(x)
=
\mathbf{X}^{\top}A_{B}\mathbf{X},
\qquad
\mathbf{Q}_{B}^{*}(\theta)
=
2\mathbf{X}^{\top}A_{B}\boldsymbol{\Theta}.
\]
\end{Lema}

\begin{proof}
Write $A_{B}=(a_{ij})$. Since $A_{B}$ is symmetric and the odd coordinates
$\theta^{1},\ldots,\theta^{k}$ anticommute, we have
\[
\boldsymbol{\Theta}^{\top}A_{B}\boldsymbol{\Theta}
=
\sum_{i,j=1}^{k}a_{ij}\theta^{i}\theta^{j}
=
\sum_{i=1}^{k}a_{ii}(\theta^{i})^{2}
+
\sum_{1\leq i<j\leq k}
\left(
a_{ij}\theta^{i}\theta^{j}
+
a_{ji}\theta^{j}\theta^{i}
\right).
\]
Since $(\theta^{i})^{2}=0,
 \ 
a_{ij}=a_{ji},
 \ 
\theta^{j}\theta^{i}=-\theta^{i}\theta^{j},$ every term in this expression vanishes. Therefore, $\boldsymbol{\Theta}^{\top}A_{B}\boldsymbol{\Theta}=0,$ and hence $\mathbf{Q}_{B}^{*}(x)
=
\mathbf{X}^{\top}A_{B}\mathbf{X}.$ On the other hand, since the even coordinates commute with the odd
coordinates and $A_{B}$ is symmetric, we obtain
\[
\boldsymbol{\Theta}^{\top}A_{B}\mathbf{X}
=
\sum_{i,j=1}^{k}a_{ij}\theta^{i}x^{j}
=
\sum_{i,j=1}^{k}a_{ji}x^{i}\theta^{j}
=
\mathbf{X}^{\top}A_{B}\boldsymbol{\Theta},
\]
Consequently, $\mathbf{Q}_{B}^{*}(\theta)
=
\mathbf{X}^{\top}A_{B}\boldsymbol{\Theta}
+
\boldsymbol{\Theta}^{\top}A_{B}\mathbf{X}
=
2\mathbf{X}^{\top}A_{B}\boldsymbol{\Theta}.$ 
\end{proof} Now, let $A_{B}$ be a symmetric $k\times k$ matrix, and let $B:
\mathbb{R}^{k|k}\times\mathbb{R}^{k|k}
\longrightarrow
\mathbb{R}^{1|1}$ and $\mathbf{Q}_{B}:
\mathbb{R}^{k|k}
\longrightarrow
\mathbb{R}^{1|1}$ be the corresponding superbilinear morphism and quadratic superform,
respectively. We thus obtain two geometric models:
\[
\bigl(\mathbb{R}^{k|k},B\bigr)
\qquad\text{and}\qquad
\bigl(\mathbb{R}^{k|k},\mathbf{Q}_{B}\bigr).
\]
Although these models may initially appear to be equivalent, we shall
see that this is not true in general. The distinction between them
becomes apparent through the isometries admitted by each model.

\subsection{Global Isometries}\label{Giso}

A superlinear diffeomorphism $f:\mathbb{R}^{k|k}\longrightarrow\mathbb{R}^{k|k}$ is called a $B$-\emph{isometry} if $B=B\circ(f\times f),$ and a $\mathbf{Q}_{B}$-\emph{isometry} if $\mathbf{Q}_{B}=\mathbf{Q}_{B}\circ f.$ Since $f$ is a superlinear diffeomorphism, there exists a matrix
$M\in\mathrm{GL}(k,\mathbb{R})$ such that
\[
f^{*}(\mathbf{X})=M\mathbf{X},
\qquad
f^{*}(\boldsymbol{\Theta})=M\boldsymbol{\Theta}.
\]
For both $B$ and $\mathbf{Q}_{B}$, the isometry condition is equivalent
to $M^{t}A_{B}M=A_{B}.$ Therefore, $M\in O(B_{\mathrm{red}})
=
\left\{
M\in\mathrm{GL}(k,\mathbb{R})
\;\middle|\;
M^{t}A_{B}M=A_{B}
\right\}.$ Consequently, the reduced morphism $f_{\mathrm{red}}:
\mathbb{R}^{k}\longrightarrow\mathbb{R}^{k}$
is the orthogonal transformation $f_{\mathrm{red}}(p)=Mp.$ Thus, at the level of global superlinear isometries, the geometric
models determined by $B$ and $\mathbf{Q}_{B}$ are indistinguishable.
In both cases, the group of global isometries is the ordinary Lie group
\[
\left(
O(B_{\mathrm{red}}),
\mathcal{C}^{\infty}_{O(B_{\mathrm{red}})}
\right).
\]

\subsection{Infinitesimal Isometries}\label{Iiso}

Let $V=V_{0}+V_{1}\in\mathrm{Der}(\mathcal{R}^{k|k})$ be a linear vector superfield, and denote by
\(\widehat{V}=\widehat{V_{0}+V_{1}}\) its natural lift to
\(\mathbb{R}^{k|k}\times\mathbb{R}^{k|k}\). We say that
$V=V_{0}+V_{1}$ is an infinitesimal $B$-\emph{isometry} if
\[
\widehat{V_{0}+V_{1}}\bigl(B^{*}(x)\bigr)=0
\qquad\text{and}\qquad
\widehat{V_{0}+V_{1}}\bigl(B^{*}(\theta)\bigr)=0.
\]
Similarly, it is an infinitesimal
$\mathbf{Q}_{B}$-\emph{isometry} if
\[
(V_{0}+V_{1})\bigl(\mathbf{Q}_{B}^{*}(x)\bigr)=0
\qquad\text{and}\qquad
(V_{0}+V_{1})\bigl(\mathbf{Q}_{B}^{*}(\theta)\bigr)=0.
\]

It is at the infinitesimal level that a substantial difference between
the geometric models
\[
(\mathbb{R}^{k|k},B)
\qquad\text{and}\qquad
(\mathbb{R}^{k|k},\mathbf{Q}_{B})
\]
emerges.

\begin{Rem}
The definition of infinitesimal isometry introduced above is motivated
by classical differential geometry. In the classical setting, a vector
field is an infinitesimal isometry of a metric if the metric is
invariant along the flow generated by the vector field. The conditions
\[
\widehat{V}\bigl(B^{*}(x)\bigr)=0,
\qquad
\widehat{V}\bigl(B^{*}(\theta)\bigr)=0,
\ \
\text{and} \
\
V\bigl(\mathbf{Q}_{B}^{*}(x)\bigr)=0,
\qquad
V\bigl(\mathbf{Q}_{B}^{*}(\theta)\bigr)=0
\]
are intended to reproduce this notion in the supergeometric setting.
\end{Rem}

As we shall see, the model $(\mathbb{R}^{k|k},B)$ admits no
nonzero odd infinitesimal isometries.

\begin{Lema}
Let $A_{B}\in\mathrm{Mat}_{k\times k}(\mathbb{R})$ a symmetric and nonsingular matrix, and let $V_{1}\in\mathrm{Der}(\mathcal{R}^{k|k})_{1}$ be an odd linear vector superfield satisfying $$\widehat{V}_{1}\bigl(B^{*}(x)\bigr)=0
 \qquad \text{and} \qquad 
\widehat{V}_{1}\bigl(B^{*}(\theta)\bigr)=0.$$ Then $V_{1}=0.$
\end{Lema}

\begin{proof}
Every odd linear vector superfield on $\mathbb{R}^{k|k}$ can be written
as
\[
V_{1}
=
\sum_{i,j=1}^{k}
C_{ij}\theta^{j}\frac{\partial}{\partial x^{i}}
+
\sum_{i,j=1}^{k}
D_{ij}x^{j}\frac{\partial}{\partial\theta^{i}},
\]
for some matrices $C,D\in\mathrm{Mat}_{k\times k}(\mathbb{R}).$ In matrix notation, $V_{1}$ is represented by
\[
V_{1}
=
\begin{pmatrix}
0&C\\
D&0
\end{pmatrix}.
\]
Using column notation, we have $$V_{1}(\boldsymbol{X})=C\boldsymbol{\Theta}, 
\qquad
V_{1}(\boldsymbol{\Theta})=D\boldsymbol{X}.$$ Then $B^{*}(x)
=
\boldsymbol{X}^{\top}A_{B}\boldsymbol{Y}
+
\boldsymbol{\Theta}^{\top}A_{B}\boldsymbol{\Xi}.$ The natural lift $\widehat{V}_{1}$ acts on both factors. By the sign rule,
\[
\begin{aligned}
\widehat{V}_{1}\bigl(B^{*}(x)\bigr)
&=
(C\boldsymbol{\Theta})^{\top}A_{B}\boldsymbol{Y}
+
\boldsymbol{X}^{\top}A_{B}(C\boldsymbol{\Xi})
+
(D\boldsymbol{X})^{\top}A_{B}\boldsymbol{\Xi}
-
\boldsymbol{\Theta}^{\top}A_{B}(D\boldsymbol{Y})\\
&=
\boldsymbol{\Theta}^{\top}
\bigl(C^{\top}A_{B}-A_{B}D\bigr)\boldsymbol{Y}
+
\boldsymbol{X}^{\top}
\bigl(A_{B}C+D^{\top}A_{B}\bigr)\boldsymbol{\Xi}.
\end{aligned}
\]
Hence, $C^{\top}A_{B}-A_{B}D=0,
 \ \ 
A_{B}C+D^{\top}A_{B}=0.$

The first equation gives $C^{\top}A_{B}=A_{B}D.$ Taking transposes and using $A_{B}^{\top}=A_{B}$, we obtain $D^{\top}A_{B}=A_{B}C.$ Substituting this identity into the second equation yields $2A_{B}C=0.$ 

Since $A_{B}$ is nonsingular, it follows that $C=0.$ The identity $C^{\top}A_{B}=A_{B}D$ then implies $D=0.$ Therefore, $V_{1}(\boldsymbol{X})=0,
 \ 
V_{1}(\boldsymbol{\Theta})=0,$ and consequently $V_{1}=0.$
\end{proof}

This means that the model $(\mathbb{R}^{k|k},B)$ admits only even
linear infinitesimal isometries. This limits its study as a
supergeometric model, since the distinguishing feature of a
supergeometry, in contrast with an ordinary geometry, is the presence
of odd infinitesimal symmetries. Consequently, its supergroup of
superlinear isometries is $\bigl(O(B_{\mathrm{red}}),
\mathcal{C}^{\infty}_{O(B_{\mathrm{red}})}\bigr),$ which is an ordinary Lie group regarded as a Lie supergroup of odd
dimension zero. By contrast, the model $(\mathbb{R}^{k|k},\mathbf{Q}_{B})$ does admit odd linear infinitesimal isometries, as we shall see next.

\begin{Lema}
Let $A_{B}$ be a symmetric nonsingular $k\times k$ matrix, and let
\[
\mathbf{Q}_{B}:
\mathbb{R}^{k|k}\longrightarrow\mathbb{R}^{1|1}
\]
be the quadratic superform associated with the superbilinear morphism
$B$. Then $(\mathbb{R}^{k|k},\mathbf{Q}_{B})$ admits a nonzero odd
linear infinitesimal isometry if and only if $k\geq2$. Moreover, the
space of odd linear infinitesimal isometries has dimension $\frac{k(k-1)}{2}.$ More precisely, every such infinitesimal isometry is of the form
\[
V
=
\sum_{i,j=1}^{k}
(A_{B}^{-1}J)_{ij}x^{j}
\frac{\partial}{\partial\theta^{i}},
\]
where $J$ is an antisymmetric $k\times k$ matrix. With respect to the
ordered coordinates $\{\boldsymbol{X};\boldsymbol{\Theta}\}$, its matrix
representation is
\[
V
=
\begin{pmatrix}
0&0\\
A_{B}^{-1}J&0
\end{pmatrix}.
\]
\end{Lema}

\begin{proof}
Let $V_{1}$ be an odd linear vector superfield on
$\mathbb{R}^{k|k}$. Then there exist matrices
$C,D\in\mathrm{Mat}_{k\times k}(\mathbb{R})$ such that $V_{1}(\boldsymbol{X})=C\boldsymbol{\Theta},
\ 
V_{1}(\boldsymbol{\Theta})=D\boldsymbol{X}.$ Since 
$$\
\mathbf{Q}_{B}^{*}(x)
=
\boldsymbol{X}^{\top}A_{B}\boldsymbol{X},
\ 
\mathbf{Q}_{B}^{*}(\theta)
=
2\boldsymbol{X}^{\top}A_{B}\boldsymbol{\Theta},$$ the condition $V_{1}\bigl(\mathbf{Q}_{B}^{*}(x)\bigr)=0$ gives $2\boldsymbol{X}^{\top}A_{B}C\boldsymbol{\Theta}=0.$ Because $A_{B}$ is nonsingular, this implies $C=0.$ Consequently, $V_{1}(\boldsymbol{X})=0,
 \ 
V_{1}(\boldsymbol{\Theta})=D\boldsymbol{X}.$ The second infinitesimal isometry condition becomes
\[
0
=
V_{1}\bigl(\mathbf{Q}_{B}^{*}(\theta)\bigr)
=
2V_{1}\bigl(\boldsymbol{X}^{\top}A_{B}\boldsymbol{\Theta}\bigr)
=
2\boldsymbol{X}^{\top}A_{B}D\boldsymbol{X}.
\]
This expression vanishes if and only if $A_{B}D$ is antisymmetric. Thus,
there exists an antisymmetric matrix $J$ such that $A_{B}D=J,
 \ \text{and hence} \ 
D=A_{B}^{-1}J.$
Therefore,
\[
V_{1}=
\sum_{i,j=1}^{k}
(A_{B}^{-1}J)_{ij}x^{j}
\frac{\partial}{\partial\theta^{i}},
\qquad
J^{\top}=-J.
\] The space of antisymmetric $k\times k$ matrices has dimension $\frac{k(k-1)}{2}.$ It is nonzero precisely when $k\geq2$. Hence
$(\mathbb{R}^{k|k},\mathbf{Q}_{B})$ admits a nonzero odd linear
infinitesimal isometry if and only if $k\geq2$.
\end{proof} 

Since $(\mathbb{R}^{k|k},\mathbf{Q}_{B})$ is the geometric model that admits odd infinitesimal symmetries, we shall work exclusively with this model from this point onward. We now show that the infinitesimal isometries of $(\mathbb{R}^{k|k},\mathbf{Q}_{B})$ form a Lie superalgebra, which we denote by $\mathfrak{o}(\mathbf{Q}_{B}).$

\begin{Prop}
Let
\[
\mathfrak{o}(\mathbf{Q}_{B})
=
\left\{
V\in\mathrm{Der}(\mathcal{R}^{k|k})
\;\middle|\;
\begin{array}{l}
V\bigl(\mathbf{Q}_{B}^{*}(x)\bigr)=0,\\
V\bigl(\mathbf{Q}_{B}^{*}(\theta)\bigr)=0,\\
V\text{ is linear}
\end{array}
\right\}.
\]
Then $\mathfrak{o}(\mathbf{Q}_{B})$ is a Lie subsuperalgebra of
$\mathrm{Der}(\mathcal{R}^{k|k})$. Moreover, if $A_{B}$ is nonsingular,
its even and odd parts are
\[
\mathfrak{o}(\mathbf{Q}_{B})_{0}
=
\left\{
V_{P_{0}}
=
\begin{pmatrix}
P_{0}&0\\
0&P_{0}
\end{pmatrix}
\;\middle|\;
P_{0}^{\top}A_{B}+A_{B}P_{0}=0
\right\}
\]
and
\[
\mathfrak{o}(\mathbf{Q}_{B})_{1}
=
\left\{
V_{P_{1}}
=
\begin{pmatrix}
0&0\\
P_{1}&0
\end{pmatrix}
\;\middle|\;
P_{1}^{\top}A_{B}+A_{B}P_{1}=0
\right\},
\]
respectively. Therefore, $\dim\bigl(\mathfrak{o}(\mathbf{Q}_{B})_{0}\bigr)
=
\dim\bigl(\mathfrak{o}(\mathbf{Q}_{B})_{1}\bigr)
=
\frac{k(k-1)}{2},$ and hence
\[
\dim\bigl(\mathfrak{o}(\mathbf{Q}_{B})\bigr)
=
\frac{k(k-1)}{2}
\;\Bigg|\;
\frac{k(k-1)}{2}.
\]
\end{Prop}

\begin{proof}
First, $\mathfrak{o}(\mathbf{Q}_{B})$ is a graded vector subspace of
$\mathrm{Der}(\mathcal{R}^{k|k})$. Indeed, suppose that
$V=V_{0}+V_{1}$ satisfies
\[
V\bigl(\mathbf{Q}_{B}^{*}(x)\bigr)=0,
\qquad
V\bigl(\mathbf{Q}_{B}^{*}(\theta)\bigr)=0.
\]
Since the terms obtained by applying $V_{0}$ and $V_{1}$ have different
parities, they must vanish separately. Thus, $V_{0},V_{1}\in\mathfrak{o}(\mathbf{Q}_{B}).$ Now let $V,W\in\mathfrak{o}(\mathbf{Q}_{B})$ be homogeneous. For every
$u\in\{x,\theta\}$, we have
\[
\begin{aligned}
\llbracket V,W\rrbracket
\bigl(\mathbf{Q}_{B}^{*}(u)\bigr)
&=
V\left(
W\bigl(\mathbf{Q}_{B}^{*}(u)\bigr)
\right)
-
(-1)^{|V||W|}
W\left(
V\bigl(\mathbf{Q}_{B}^{*}(u)\bigr)
\right)\\
&=0.
\end{aligned}
\]
Therefore, $\llbracket V,W\rrbracket
\in
\mathfrak{o}(\mathbf{Q}_{B}).$ Since the supercommutator of two linear vector superfields is again
linear, $\mathfrak{o}(\mathbf{Q}_{B})$ is a Lie subsuperalgebra of
$\mathrm{Der}(\mathcal{R}^{k|k})$.

It remains to describe its homogeneous components. Let $V_{0}$ be an
even linear vector superfield. Then there exist matrices
$P,R\in\mathrm{Mat}_{k\times k}(\mathbb{R})$ such that
\[
V_{0}(\boldsymbol{X})=P\boldsymbol{X},
\qquad
V_{0}(\boldsymbol{\Theta})=R\boldsymbol{\Theta}.
\]
Since $\mathbf{Q}_{B}^{*}(x)
=
\boldsymbol{X}^{\top}A_{B}\boldsymbol{X},$ the condition $V_{0}\bigl(\mathbf{Q}_{B}^{*}(x)\bigr)=0$ is equivalent to
\[
P^{\top}A_{B}+A_{B}P=0.
\]
Similarly, since $\mathbf{Q}_{B}^{*}(\theta)
=
2\boldsymbol{X}^{\top}A\boldsymbol{\Theta},$
the condition $V_{0}\bigl(\mathbf{Q}_{B}^{*}(\theta)\bigr)=0$ is equivalent to
\[
P^{\top}A_{B}+A_{B}R=0.
\]
Because $P^{\top}A_{B}=-A_{B}P$ and $A_{B}$ is nonsingular, it follows that $R=P.$ Therefore,
\[
V_{0}
=
V_{P_{0}}
=
\begin{pmatrix}
P_{0}&0\\
0&P_{0}
\end{pmatrix},
\qquad
P_{0}^{\top}A_{B}+A_{B}P_{0}=0.
\] Now let $V_{1}$ be an odd linear vector superfield. Then there exist $C,D\in\mathrm{Mat}_{k\times k}(\mathbb{R})$ such that $V_{1}(\boldsymbol{X})=C\boldsymbol{\Theta},
 \ 
V_{1}(\boldsymbol{\Theta})=D\boldsymbol{X}.$ The condition $V_{1}\bigl(\mathbf{Q}_{B}^{*}(x)\bigr)=0$ implies $C=0,$ whereas $V_{1}\bigl(\mathbf{Q}_{B}^{*}(\theta)\bigr)=0$ is equivalent to requiring that $A_{B}D$ be antisymmetric. Hence, there
exists an antisymmetric matrix $J$ such that $A_{B}D=J,
 \  
D=A_{B}^{-1}J.$ Therefore,
\[
V_{1}
=
\begin{pmatrix}
0&0\\
A_{B}^{-1}J&0
\end{pmatrix}.
\]
Set $P_{1}=A_{B}^{-1}J.$ Since $A_{B}^{\top}=A_{B}$, we obtain
\[
P_{1}^{\top}A_{B}+A_{B}P_{1}
=
(A_{B}^{-1}J)^{\top}A_{B}+A_{B}(A_{B}^{-1}J)
=
J^{\top}+J
=
0.
\] Conversely, if $P_{1}^{\top}A_{B}+A_{B}P_{1}=0,$ then $A_{B}P_{1}$ is antisymmetric. Consequently,
\[
\mathfrak{o}(\mathbf{Q}_{B})_{1}
=
\left\{
V_{P_{1}}
=
\begin{pmatrix}
0&0\\
P_{1}&0
\end{pmatrix}
\;\middle|\;
P_{1}^{\top}A_{B}+A_{B}P_{1}=0
\right\}.
\] Finally, the condition $P_{i}^{\top}A_{B}+A_{B}P_{i}=0$ holds if and only if $A_{B}P_{i}$ is antisymmetric, for $i\in\{0,1\}$.
Since $A_{B}$ is nonsingular, the assignments $P_{i}\longmapsto A_{B}P_{i},
 \  i\in\{0,1\},$ are linear isomorphisms onto the vector space of antisymmetric
$k\times k$ matrices. Since this space has dimension $\frac{k(k-1)}{2},$ we conclude that
\[
\dim\bigl(\mathfrak{o}(\mathbf{Q}_{B})_{0}\bigr)
=
\dim\bigl(\mathfrak{o}(\mathbf{Q}_{B})_{1}\bigr)
=
\frac{k(k-1)}{2}.
\]
Therefore, $\dim\bigl(\mathfrak{o}(\mathbf{Q}_{B})\bigr)
=
\frac{k(k-1)}{2}
\;\Bigg|\;
\frac{k(k-1)}{2}.$ \end{proof}

\begin{Rem}
Notice that, for $V_{P_{0}},V_{Q_{0}}
\in
\mathfrak{o}(\mathbf{Q}_{B})_{0},$ the Lie superbracket acts on the coordinates
$\{\boldsymbol{X};\boldsymbol{\Theta}\}$ of $\mathbb{R}^{k|k}$ as
follows:\[
\begin{aligned}
\llbracket V_{P_{0}},V_{Q_{0}}\rrbracket
\begin{pmatrix}
\boldsymbol{X}\\
\boldsymbol{\Theta}
\end{pmatrix}
&=
\left(
V_{P_{0}}V_{Q_{0}}-V_{Q_{0}}V_{P_{0}}
\right)
\begin{pmatrix}
\boldsymbol{X}\\
\boldsymbol{\Theta}
\end{pmatrix}
\\[6pt]
&=
V_{P_{0}}\left(
V_{Q_{0}}
\begin{pmatrix}
\boldsymbol{X}\\
\boldsymbol{\Theta}
\end{pmatrix}
\right)
-
V_{Q_{0}}\left(
V_{P_{0}}
\begin{pmatrix}
\boldsymbol{X}\\
\boldsymbol{\Theta}
\end{pmatrix}
\right)\\[6pt]
&=
V_{P_{0}}
\begin{pmatrix}
Q_{0}\boldsymbol{X}\\
Q_{0}\boldsymbol{\Theta}
\end{pmatrix}
-
V_{Q_{0}}
\begin{pmatrix}
P_{0}\boldsymbol{X}\\
P_{0}\boldsymbol{\Theta}
\end{pmatrix}
\\[6pt]
&=
\begin{pmatrix}
Q_{0}P_{0}\boldsymbol{X}\\
Q_{0}P_{0}\boldsymbol{\Theta}
\end{pmatrix}
-
\begin{pmatrix}
P_{0}Q_{0}\boldsymbol{X}\\
P_{0}Q_{0}\boldsymbol{\Theta}
\end{pmatrix}
=
V_{-[P_{0},Q_{0}]}
\begin{pmatrix}
\boldsymbol{X}\\
\boldsymbol{\Theta}
\end{pmatrix}.
\end{aligned}
\]
Therefore, $\llbracket V_{P_{0}},V_{Q_{0}}\rrbracket
=
V_{-[P_{0},Q_{0}]}.$ Consequently,
\begin{equation}\label{suplieort}
\mathfrak{o}(B_{\mathrm{red}})
\ni
P_{0}
\longmapsto V_{-P_{0}}=
\begin{pmatrix}
-P_{0}&0\\
0&-P_{0}
\end{pmatrix}
\in
\mathfrak{o}(\mathbf{Q}_{B})_{0}
\end{equation}
is an isomorphism of Lie algebras $\mathfrak{o}(B_{\mathrm{red}})
\cong
\mathfrak{o}(\mathbf{Q}_{B})_{0}.$ \end{Rem}

We now examine how the even and odd parts of
$\mathfrak{o}(\mathbf{Q}_{B})$ interact through the Lie superbracket.
\begin{Rem}
Let $V_{P_{1}},V_{Q_{1}}
\in
\mathfrak{o}(\mathbf{Q}_{B})_{1},$ where
\[
V_{P_{1}}
=
\begin{pmatrix}
0&0\\
P_{1}&0
\end{pmatrix},
\qquad
V_{Q_{1}}
=
\begin{pmatrix}
0&0\\
Q_{1}&0
\end{pmatrix},
\]
with $P_{1}^{\top}A_{B}+A_{B}P_{1}=0,
 \ 
Q_{1}^{\top}A_{B}+A_{B}Q_{1}=0.$ Their superbracket acts on the coordinates
$\{\boldsymbol{X};\boldsymbol{\Theta}\}$ of $\mathbb{R}^{k|k}$ as
\[
\begin{aligned}
\llbracket V_{P_{1}},V_{Q_{1}}\rrbracket
\begin{pmatrix}
\boldsymbol{X}\\
\boldsymbol{\Theta}
\end{pmatrix}
&=
\left(
V_{P_{1}}V_{Q_{1}}
+
V_{Q_{1}}V_{P_{1}}
\right)
\begin{pmatrix}
\boldsymbol{X}\\
\boldsymbol{\Theta}
\end{pmatrix}\\
&=
\left[
\begin{pmatrix}
0&0\\
Q_{1}&0
\end{pmatrix}
\begin{pmatrix}
0&0\\
P_{1}&0
\end{pmatrix}
+
\begin{pmatrix}
0&0\\
P_{1}&0
\end{pmatrix}
\begin{pmatrix}
0&0\\
Q_{1}&0
\end{pmatrix}
\right]
\begin{pmatrix}
\boldsymbol{X}\\
\boldsymbol{\Theta}
\end{pmatrix}=0.\\
\end{aligned}
\]
Therefore, the superbracket vanishes on the odd part $\llbracket
\mathfrak{o}(\mathbf{Q}_{B})_{1},
\mathfrak{o}(\mathbf{Q}_{B})_{1}
\rrbracket
=0.$ Now let
\[
V_{P_{0}}
=
\begin{pmatrix}
P_{0}&0\\
0&P_{0}
\end{pmatrix}
\in
\mathfrak{o}(\mathbf{Q}_{B})_{0},
\qquad
V_{P_{1}}
=
\begin{pmatrix}
0&0\\
P_{1}&0
\end{pmatrix}
\in
\mathfrak{o}(\mathbf{Q}_{B})_{1}.
\]
Then
\[
\begin{aligned}
\llbracket V_{P_{1}},V_{P_{0}}\rrbracket
\begin{pmatrix}
\boldsymbol{X}\\
\boldsymbol{\Theta}
\end{pmatrix}
&=
V_{P_{1}}
\left(
V_{P_{0}}
\begin{pmatrix}
\boldsymbol{X}\\
\boldsymbol{\Theta}
\end{pmatrix}
\right)
-
V_{P_{0}}
\left(
V_{P_{1}}
\begin{pmatrix}
\boldsymbol{X}\\
\boldsymbol{\Theta}
\end{pmatrix}
\right)\\
&=
V_{P_{1}}
\begin{pmatrix}
P_{0}\boldsymbol{X}\\
P_{0}\boldsymbol{\Theta}
\end{pmatrix}
-
V_{P_{0}}
\begin{pmatrix}
0\\
P_{1}\boldsymbol{X}
\end{pmatrix}\\
&=
\begin{pmatrix}
0\\
\bigl(P_{0}P_{1}-P_{1}P_{0}\bigr)\boldsymbol{X}
\end{pmatrix}\\
&=
V_{[P_{0},P_{1}]}
\begin{pmatrix}
\boldsymbol{X}\\
\boldsymbol{\Theta}
\end{pmatrix}.
\end{aligned}
\]
Since both $P_{0}$ and $P_{1}$ belong to
$\mathfrak{o}(B_{\mathrm{red}})$, their commutator also satisfies
\[
[P_{0},P_{1}]^{\top}A_{B}+A_{B}[P_{0},P_{1}]=0.
\]
Therefore, $V_{[P_{0},P_{1}]}
\in
\mathfrak{o}(\mathbf{Q}_{B})_{1},$ and hence $\llbracket
\mathfrak{o}(\mathbf{Q}_{B})_{1},
\mathfrak{o}(\mathbf{Q}_{B})_{0}
\rrbracket
\subseteq
\mathfrak{o}(\mathbf{Q}_{B})_{1}.$ Equivalently, by graded skew-symmetry, $\llbracket V_{P_{0}},V_{P_{1}}\rrbracket
=
-V_{[P_{0},P_{1}]}.$
\end{Rem}

\begin{Rem}
In summary, the Lie superalgebra
$\mathfrak{o}(\mathbf{Q}_{B})$ satisfies the following properties:

\begin{enumerate}
   \item The even part $\mathfrak{o}(\mathbf{Q}_{B})_{0}$ is
isomorphic, as a Lie algebra, to
$\mathfrak{o}(B_{\mathrm{red}})$. More precisely, the map
\[
\iota_{0}:
\mathfrak{o}(B_{\mathrm{red}})
\longrightarrow
\mathfrak{o}(\mathbf{Q}_{B})_{0},
\qquad
\iota_{0}(P_{0})=
V_{-P_{0}}
=
\begin{pmatrix}
-P_{0}&0\\
0&-P_{0}
\end{pmatrix},
\]
is a Lie algebra isomorphism.
   \item The odd part $\mathfrak{o}(\mathbf{Q}_{B})_{1}$ is
isomorphic to $\Pi\mathfrak{o}(B_{\mathrm{red}})$ as an odd vector
space through the map
\[
\Pi\mathfrak{o}(B_{\mathrm{red}})
\longrightarrow
\mathfrak{o}(\mathbf{Q}_{B})_{1},
\qquad
\Pi P_{1}
\longmapsto
V_{P_{1}}
=
\begin{pmatrix}
0&0\\
P_{1}&0
\end{pmatrix}.
\]
In particular, after forgetting the parity, it is isomorphic to
$\mathfrak{o}(B_{\mathrm{red}})$ as an ordinary vector space.
  \item According to the characterization given in
\ref{OASVliesup} and the preceding identifications, the Lie
superalgebra $\mathfrak{o}(\mathbf{Q}_{B})$ is determined by the
triple
\[
\left(
\mathfrak{o}(B_{\mathrm{red}}),
\rho,
\Gamma
\right).
\]
The symmetric map $\Gamma:
\Pi\mathfrak{o}(B_{\mathrm{red}})
\times
\Pi\mathfrak{o}(B_{\mathrm{red}})
\longrightarrow
\mathfrak{o}(B_{\mathrm{red}})$ is identically zero, whereas the representation $\rho:
\mathfrak{o}(B_{\mathrm{red}})
\longrightarrow
\mathfrak{gl}
\bigl(\Pi\mathfrak{o}(B_{\mathrm{red}})\bigr)$ is the representation induced by the adjoint representation on the
parity-shifted space. More precisely,
\[
\rho(P_{0})(\Pi P_{1})
=
\Pi[P_{0},P_{1}],
\qquad
P_{0},P_{1}\in\mathfrak{o}(B_{\mathrm{red}}).
\]
We denote this representation by $\operatorname{ad}^{\Pi}:
\mathfrak{o}(B_{\mathrm{red}})
\longrightarrow
\mathfrak{gl}
\bigl(\Pi\mathfrak{o}(B_{\mathrm{red}})\bigr).$ Thus,
\[
\mathfrak{o}(\mathbf{Q}_{B})
\cong
\left(
\mathfrak{o}(B_{\mathrm{red}}),
\operatorname{ad}^{\Pi},
0
\right).
\]

In particular, its underlying superspace is $\mathfrak{o}(B_{\mathrm{red}})
\oplus
\Pi\mathfrak{o}(B_{\mathrm{red}}),$ and its Lie superbracket is given by
\[
\llbracket
P_{0}+\Pi P_{1},
Q_{0}+\Pi Q_{1}
\rrbracket
=
[P_{0},Q_{0}]
+
\Pi\bigl(
[P_{0},Q_{1}]
-
[Q_{0},P_{1}]
\bigr),
\]
for $P_{0},Q_{0}\in\mathfrak{o}(B_{\mathrm{red}}),
 \ 
\Pi P_{1},\Pi Q_{1}
\in
\Pi\mathfrak{o}(B_{\mathrm{red}}).$
This description is understood through the identifications $P_{0}\longmapsto V_{-P_{0}},
 \ 
\Pi P_{1}\longmapsto V_{P_{1}}.$
\end{enumerate}

In particular, if $B_{\mathrm{red}}$ has Lorentzian signature $(1,3)$,
then
\[
\mathfrak{o}(\mathbf{Q}_{B})
\cong
\left(
\mathfrak{o}(1,3),
\mathrm{ad}^{\Pi},
0
\right).
\] From now on, we identify $\mathfrak{o}(\mathbf{Q}_{B})
=
\mathfrak{o}(B_{\mathrm{red}})
\oplus
\Pi\mathfrak{o}(B_{\mathrm{red}})$ through the preceding isomorphisms. Thus, by
$\mathfrak{o}(\mathbf{Q}_{B})$ we shall mean the Lie superalgebra
determined by the triple $\left(
\mathfrak{o}(B_{\mathrm{red}}),
\operatorname{ad},
0
\right).$
\end{Rem}

\subsection{SHCP of Superlinear Isometries}

At this point, we have the Lie group $O(B_{\mathrm{red}})$ and the Lie
superalgebra $\mathfrak{o}(\mathbf{Q}_{B})$, whose even part satisfies
\[
\mathfrak{o}(\mathbf{Q}_{B})_{0}
=
\mathfrak{o}(B_{\mathrm{red}}).
\]
It is therefore natural to
consider the moduli space $\mathrm{HC}\bigl(
O(B_{\mathrm{red}}),
\mathfrak{o}(\mathbf{Q}_{B})
\bigr).$ We will not describe this moduli space in full generality. Nevertheless,
we will prove that it is always nonempty by constructing a natural
SHCP structure on the pair
\[
\bigl(
O(B_{\mathrm{red}}),
\mathfrak{o}(\mathbf{Q}_{B})
\bigr).
\] We define a representation $\sigma:
O(B_{\mathrm{red}})
\longrightarrow
\operatorname{Aut}\bigl(\mathfrak{o}(\mathbf{Q}_{B})\bigr)$ by
\[
\sigma(M)(P_{0}+\Pi P_{1})
=
\operatorname{Ad}_{O(B_{\mathrm{red}})}(M)(P_{0})
+
\Pi\operatorname{Ad}_{O(B_{\mathrm{red}})}(M)(P_{1}),
\]
for every $M\in O(B_{\mathrm{red}})$ and
$P_{0},P_{1}\in\mathfrak{o}(B_{\mathrm{red}})$. In particular, the
restriction of $\sigma(M)$ to the even part is $\left.\sigma(M)\right|_{\mathfrak{o}(\mathbf{Q}_{B})_{0}}
=
\operatorname{Ad}_{O(B_{\mathrm{red}})}(M).$ We now verify the condition $(d\sigma)_{e}
=
\operatorname{ad}|_{\mathfrak{o}(B_{\mathrm{red}})}.$ Let $Q_{0}\in\mathfrak{o}(B_{\mathrm{red}})$ and
$P_{0}+\Pi P_{1}\in\mathfrak{o}(\mathbf{Q}_{B})$. Then
\[
\begin{aligned}
(d\sigma)_{e}(Q_{0})(P_{0}+\Pi P_{1})
&=
\left.
\frac{d}{dt}
\right|_{t=0}
\sigma\bigl(\exp(tQ_{0})\bigr)(P_{0}+\Pi P_{1})\\
&=
\left.
\frac{d}{dt}
\right|_{t=0}
\left(
\operatorname{Ad}\bigl(\exp(tQ_{0})\bigr)(P_{0})
+
\Pi\operatorname{Ad}\bigl(\exp(tQ_{0})\bigr)(P_{1})
\right)\\
&=
[Q_{0},P_{0}]
+
\Pi[Q_{0},P_{1}]=\mathrm{ad}(Q_{0})(P_{0}+\Pi P_{1})\\
\end{aligned}
\] Hence, $(d\sigma)_{e}
=
\operatorname{ad}\big|_{\mathfrak{o}(B_{\mathrm{red}})}.$ Therefore, $\sigma$ defines an SHCP structure
\[
\bigl(
O(B_{\mathrm{red}}),
\mathfrak{o}(\mathbf{Q}_{B}),
\sigma
\bigr).
\]
And consequently, $\mathrm{HC}
\bigl(
O(B_{\mathrm{red}}),
\mathfrak{o}(\mathbf{Q}_{B})
\bigr)
\neq\varnothing.$ By the equivalence of categories between Lie supergroups and SHCPs, the split supermanifold
\[
\mathbf{O}(B_{\mathrm{red}})
=
\left(
O(B_{\mathrm{red}}),
\mathcal{C}_{O(B_{\mathrm{red}})}^{\infty}
\otimes
\bigwedge
\bigl(
\Pi\mathfrak{o}(B_{\mathrm{red}})
\bigr)^{*}
\right)
\]
admits at least one Lie supergroup structure whose reduced Lie group
is \(O(B_{\mathrm{red}})\) and whose Lie superalgebra is $\mathfrak{o}(\mathbf{Q}_{B})
=
\mathfrak{o}(B_{\mathrm{red}})
\oplus
\Pi\mathfrak{o}(B_{\mathrm{red}}),$ characterized by the triple $\left(
\mathfrak{o}(B_{\mathrm{red}}),
\operatorname{ad}^{\Pi},
0
\right).$ This Lie supergroup structure is the one corresponding to the natural
SHCP
\[
\bigl(
O(B_{\mathrm{red}}),
\mathfrak{o}(\mathbf{Q}_{B}),
\sigma
\bigr).
\]

This construction provides a natural supersymmetrization, in the sense
of a SHCP, of every orthogonal group $O(p,q)$.
Among these examples, some are of particular interest in geometry and
mathematical physics. In what follows, we focus on the Lorentz group
$O(1,3)$.

\part{Lorentz Supertransformations}
\label{part:lorentz}

In this third part, we apply the main constructions developed in the
preceding two parts to a concrete example of central importance in
geometry, mathematical physics, and theoretical physics: the Lorentz
group \(O(1,3)\). Since \(O(1,3)\) is disconnected, its infinitesimal
Lorentz symmetries do not necessarily determine a unique global
supersymmetric extension. This makes it a natural setting in which to
study the moduli space
\[
\mathrm{HC}\bigl(
O(1,3),
\mathfrak{o}(\mathbf{Q}_{\eta})
\bigr),
\]
where $\eta:
\mathbb{R}^{4|4}\times\mathbb{R}^{4|4}
\longrightarrow
\mathbb{R}^{1|1}$ is the superbilinear morphism determined by the Minkowski matrix
\[
\mathbf{L}
=
\begin{pmatrix}
-1&0&0&0\\
0&1&0&0\\
0&0&1&0\\
0&0&0&1
\end{pmatrix},
\]
and \(\mathbf{Q}_{\eta}\) is its associated quadratic superform. We
call the resulting superlinear geometric model $\mathbb{M}^{4|4}
:=
\bigl(
\mathbb{R}^{4|4},
\mathbf{Q}_{\eta}
\bigr)$ the \emph{Minkowski superspacetime}. The reduced punctured null cone is $N_{\mathbf{Q}_{\eta}}^{\times}
=
\left\{
p\in\mathbb{R}^{4}-\{0\}
\;\middle|\;
p^{\top}\mathbf{L}p=0
\right\}.$ The corresponding \emph{punctured null supercone} is the split
subsupermanifold
\[
\mathcal{N}_{\mathbf{Q}_{\eta}}^{\times}
:=
\left(
N_{\mathbf{Q}_{\eta}}^{\times},
\bigwedge
\mathcal{T}_{N_{\mathbf{Q}_{\eta}}^{\times}}^{*}
\right)
\subseteq
\mathbb{R}^{4|4}.
\]
It has dimension \(3|3\), and its odd directions at each
\(p\in N_{\mathbf{Q}_{\eta}}^{\times}\) are naturally identified with
\(\Pi T_{p}N_{\mathbf{Q}_{\eta}}^{\times}\).

Our aim is to determine the SHCPs parametrized by this moduli space
and to describe their corresponding actions on
\(\mathbb{M}^{4|4}\). In this way, we examine how different global
extensions of the same infinitesimal data give rise to distinct
Lorentz supertransformations and, consequently, to different
supergeometric behaviors. In particular, we study whether these
actions preserve the superlinear metric structure or, more generally,
the punctured null supercone and the causal structure that it
determines.

\section{Minkowski Superspacetime $\mathbb{M}^{4|4}$}

We begin by recalling the basic structure of the Lorentz group
\(O(1,3)\) and its Lie algebra \(\mathfrak{o}(1,3)\); see
\cite[Section~19.3]{Frankel} and \cite[Section 2.3]{WeinbergI}  for further details.

\subsection{Lorentz Lie Group}

We work on $\mathbb{R}^{4}$ with the Lorentzian metric
\[
\mathbf{L}
=
\begin{pmatrix}
-1&0&0&0\\
0&1&0&0\\
0&0&1&0\\
0&0&0&1
\end{pmatrix}.
\]
The Lorentz group is $O(1,3)
=
\left\{
A\in\mathrm{GL}(4,\mathbb{R})
\;\middle|\;
A^{t}\mathbf{L}A=\mathbf{L}
\right\}.$ Its identity component is the proper orthochronous Lorentz group
\[
SO^{+}(1,3)
=
\left\{
A\in O(1,3)
\;\middle|\;
\det(A)=1,\quad A^{0}{}_{0}\geq1
\right\}.
\] Consider the parity and time-reversal transformations
\[
\mathbf{P}
=
\begin{pmatrix}
1&0&0&0\\
0&-1&0&0\\
0&0&-1&0\\
0&0&0&-1
\end{pmatrix},
\qquad
\mathbf{T}
=
\begin{pmatrix}
-1&0&0&0\\
0&1&0&0\\
0&0&1&0\\
0&0&0&1
\end{pmatrix}.
\]
Then $O(1,3)$ has four connected components:
\[
O(1,3)
=
SO^{+}(1,3)
\sqcup
\mathbf{P}\,SO^{+}(1,3)
\sqcup
\mathbf{T}\,SO^{+}(1,3)
\sqcup
\mathbf{P}\mathbf{T}\,SO^{+}(1,3).
\]
Each connected component is diffeomorphic to $SO^{+}(1,3)$.
Therefore, $O(1,3)$ is a six-dimensional, noncompact, disconnected
Lie group. Since $SO^{+}(1,3)$ is a normal subgroup of $O(1,3)$, its left and
right cosets coincide:
\[
\mathbf{P}\,SO^{+}(1,3)
=
SO^{+}(1,3)\,\mathbf{P},
 \ 
\mathbf{T}\,SO^{+}(1,3)
=
SO^{+}(1,3)\,\mathbf{T},
\]
and $\mathbf{P}\mathbf{T}\,SO^{+}(1,3)
=
SO^{+}(1,3)\,\mathbf{P}\mathbf{T}.$ Every element of $O(1,3)$ can be written uniquely as
\[
g\mathbf{P}^{a}\mathbf{T}^{b},
\qquad
g\in SO^{+}(1,3),
\qquad
a,b\in\{0,1\}.
\]
Consequently, $O(1,3)
\cong
SO^{+}(1,3)
\rtimes
\bigl(\mathbb{Z}_{2}\times\mathbb{Z}_{2}\bigr),$ and its group of connected components is
$O(1,3)/SO^{+}(1,3)
\cong
\mathbb{Z}_{2}\times\mathbb{Z}_{2}.$ The Lie algebra of $O(1,3)$ is $$\mathfrak{o}(1,3)
=
\left\{
X\in\mathfrak{gl}(4,\mathbb{R})
\;\middle|\;
X^{t}\mathbf{L}+\mathbf{L}X=0
\right\},$$ and $\dim\mathfrak{o}(1,3)=6.$ A basis is given by three boost generators
$K_{1},K_{2},K_{3}$ and three rotation generators
$J_{1},J_{2},J_{3}$. The commutation relations among the rotation
generators are
\[
[J_{1},J_{2}]=J_{3},
\qquad
[J_{2},J_{3}]=J_{1},
\qquad
[J_{3},J_{1}]=J_{2}.
\]
The commutation relations between the rotation and boost generators
are

\[
\relax
[J_{1},K_{1}]=0,
 \ 
[J_{1},K_{2}]=K_{3},
\ [J_{1},K_{3}]=-K_{2},
 \ 
[J_{2},K_{1}]=-K_{3},
 \ 
[J_{2},K_{2}]=0,
\]
\[
\relax
[J_{2},K_{3}]=K_{1}, \ [J_{3},K_{1}]=K_{2},
 \ [J_{3},K_{2}]=-K_{1},
 \ 
[J_{3},K_{3}]=0.
\]

Finally, the commutation relations among the boost generators are
\[
[K_{1},K_{2}]=-J_{3},
\qquad
[K_{2},K_{3}]=-J_{1},
\qquad
[K_{3},K_{1}]=-J_{2}.
\]
The remaining relations follow from skew-symmetry and bilinearity of
the Lie bracket. The exponential map $\exp:
\mathfrak{o}(1,3)
\longrightarrow
SO^{+}(1,3)$ takes infinitesimal Lorentz transformations to proper orthochronous
Lorentz transformations, and $SO^{+}(1,3)$ is generated by the image
of this map.

\subsection{Lorentzian Supergeometric Structure}

Consider the symmetric matrix
\[
\mathbf{L}
=
\begin{pmatrix}
-1&0&0&0\\
0&1&0&0\\
0&0&1&0\\
0&0&0&1
\end{pmatrix}.
\]
We define the superbilinear morphism $\eta:
\mathbb{R}^{4|4}\times\mathbb{R}^{4|4}
\longrightarrow
\mathbb{R}^{1|1}$ by
\[
\eta^{*}(x)
=
\boldsymbol{X}^{\top}\mathbf{L}\boldsymbol{Y}
+
\boldsymbol{\Theta}^{\top}\mathbf{L}\boldsymbol{\Xi},
\qquad
\mathrm{and}
\qquad
\eta^{*}(\theta)
=
\boldsymbol{X}^{\top}\mathbf{L}\boldsymbol{\Xi}
+
\boldsymbol{\Theta}^{\top}\mathbf{L}\boldsymbol{Y},
\]
where $\boldsymbol{X}^{\top}
=
\begin{pmatrix}
x^{0}&
x^{1}&
x^{2}&
x^{3}
\end{pmatrix},
\ \
\boldsymbol{\Theta}^{\top}
=
\begin{pmatrix}
\theta^{0}&
\theta^{1}&
\theta^{2}&
\theta^{3}
\end{pmatrix}$ are the canonical linear coordinates on the first factor, and $$\boldsymbol{Y}^{\top}
=
\begin{pmatrix}
y^{0}&
y^{1}&
y^{2}&
y^{3}
\end{pmatrix},
\ \ 
\boldsymbol{\Xi}^{\top}
=
\begin{pmatrix}
\xi^{0}&
\xi^{1}&
\xi^{2}&
\xi^{3}
\end{pmatrix}$$ are the canonical linear coordinates on the second factor. The associated quadratic superform $\mathbf{Q}_{\eta}:
\mathbb{R}^{4|4}
\longrightarrow
\mathbb{R}^{1|1}$ is given, in canonical linear coordinates
$\{\boldsymbol{X};\boldsymbol{\Theta}\}$ on $\mathbb{R}^{4|4}$ and
$\{x;\theta\}$ on $\mathbb{R}^{1|1}$, by
\[
\mathbf{Q}_{\eta}^{*}(x)
=
\boldsymbol{X}^{\top}\mathbf{L}\boldsymbol{X},
\qquad
\mathbf{Q}_{\eta}^{*}(\theta)
=
2\boldsymbol{X}^{\top}\mathbf{L}\boldsymbol{\Theta}.
\]
This defines the geometric model $\mathbb{M}^{4|4}
=
\bigl(\mathbb{R}^{4|4},\mathbf{Q}_{\eta}\bigr),$ which we call the \emph{$4|4$-dimensional Minkowski superspacetime}.

\subsection{The Natural Lorentz SHCP}\label{nlshcp}

As shown above, the supergeometric model $\mathbb{M}^{4|4}$
naturally determines the SHCP
\[
\left(
O(1,3),
\mathfrak{o}(\mathbf{Q}_{\eta}),
\sigma
\right).
\] Here, $\sigma:
O(1,3)
\longrightarrow
\operatorname{Aut}\bigl(\mathfrak{o}(\mathbf{Q}_{\eta})\bigr)$ is the representation defined by

\[
\sigma(M)(P_{0}+\Pi P_{1})
=
\operatorname{Ad}_{O(1,3)}(M)(P_{0})
+
\Pi\operatorname{Ad}_{O(1,3)}(M)(P_{1}),
\]
for every $M\in O(1,3)$ and
$P_{0},P_{1}\in\mathfrak{o}(1,3)$.

\subsection{Light Rays}To introduce the notion of a light ray in $\mathbb{M}^{4|4}
=
\bigl(\mathbb{R}^{4|4},\mathbf{Q}_{\eta}\bigr),$ we first define the concept of a superlinear subspace of
$\mathbb{R}^{k|k}$. Let $$V=V_{0}\oplus V_{1}
\subset
\mathbb{R}^{k}\oplus\mathbb{R}^{k}$$ be a vector supersubspace of dimension $l|l$, with $l<k$. It defines
the affine subsupermanifold
\[
SV
=
\left(
V_{0},
\mathcal{C}^{\infty}_{V_{0}}
\otimes
\bigwedge(V_{1}^{*})
\right)
\subset
\mathbb{R}^{k|k},
\]
together with a natural embedding $\iota_{SV}:SV\longrightarrow\mathbb{R}^{k|k},$ given by
\[
\iota_{SV}^{*}
\begin{pmatrix}
x^{1}\\
\vdots\\
x^{k}
\end{pmatrix}
=
\begin{pmatrix}
x^{1}|_{V_{0}}\\
\vdots\\
x^{k}|_{V_{0}}
\end{pmatrix},
\qquad
\iota_{SV}^{*}
\begin{pmatrix}
\theta^{1}\\
\vdots\\
\theta^{k}
\end{pmatrix}
=
\begin{pmatrix}
\theta^{1}|_{V_{1}}\\
\vdots\\
\theta^{k}|_{V_{1}}
\end{pmatrix},
\]
where $x^{i}|_{V_{0}}
\in
V_{0}^{*}
\subset
\mathcal{C}^{\infty}_{V_{0}}(V_{0}),
\
\theta^{i}|_{V_{1}}\in V_{1}^{*}.$ The morphism $(\iota_{SV})_{\mathrm{red}}:V_{0}\longrightarrow\mathbb{R}^{k}$ is simply the inclusion of $V_{0}$ into $\mathbb{R}^{k}$.

\begin{Def}
A superlinear subspace of $\mathbb{R}^{k|k}$ of dimension $l|l$ is a
subsupermanifold of the form $SV\subset\mathbb{R}^{k|k},$ where $V=V_{0}\oplus V_{1}
\subset
\mathbb{R}^{k}\oplus\mathbb{R}^{k}$ is a vector supersubspace.
\end{Def}

\begin{Def}
A \emph{light ray} in $\mathbb{M}^{4|4}$ is a superlinear subspace
\[
SV
=
\left(
V_{0},
\mathcal{C}^{\infty}_{V_{0}}
\otimes
\bigwedge(V_{1}^{*})
\right)
\subset
\mathbb{R}^{4|4}
\]
of dimension $1|1$ that is null with respect to the quadratic superform
$\mathbf{Q}_{\eta}$; that is,
\[
\mathbf{Q}_{\eta}\circ\iota_{SV}=0.
\]
\end{Def}

\begin{Thm}
Let $SV
=
\Bigl(
V_{0},
\mathcal{C}^{\infty}_{V_{0}}
\otimes
\bigwedge(V_{1})^{*}
\Bigr)
\subset\mathbb{M}^{4|4}$ be a superlinear subspace of dimension $1|1$. Then $SV$ is a light ray if and only if $V_{0}$ is null with respect to
\[
\bigl(\mathbf{Q}_{\eta}\bigr)_{\mathrm{red}}
:
\mathbb{R}^{4}\longrightarrow\mathbb{R}
\]
and $V_{1}$ is orthogonal to $V_{0}$ with respect to the Lorentzian bilinear form determined by $\mathbf{L}$.
\end{Thm}

\begin{proof}
Let $V_{0}
=
\operatorname{Span}_{\mathbb{R}}\{e_{1}\},
 \ \ 
V_{1}
=
\operatorname{Span}_{\mathbb{R}}\{\varepsilon_{1}\},$
where
\[
e_{1}
=
\begin{pmatrix}
\alpha_{0}&
\alpha_{1}&
\alpha_{2}&
\alpha_{3}
\end{pmatrix},
\ \ 
\varepsilon_{1}
=
\begin{pmatrix}
\beta_{0}&
\beta_{1}&
\beta_{2}&
\beta_{3}
\end{pmatrix}.
\] If $e^{1}$ and $\varepsilon^{1}$ denote the linear coordinates on
$V_{0}$ and $V_{1}$ dual to $e_{1}$ and $\varepsilon_{1}$, respectively, then $\iota_{SV}^{*}(x^{i})
=
x^{i}\big|_{V_{0}}
=
\alpha_{i}e^{1},
\
\iota_{SV}^{*}(\theta^{i})
=
\theta^{i}\big|_{V_{1}}
=
\beta_{i}\varepsilon^{1},$ for $i\in\{0,1,2,3\}$. By definition, $SV$ is a light ray if and only if $\mathbf{Q}_{\eta}\circ\iota_{SV}=0.$ For the even coordinate $x$ of $\mathbb{R}^{1|1}$, we have\[
\begin{aligned}
\bigl(\mathbf{Q}_{\eta}\circ\iota_{SV}\bigr)^{*}(x)
&=
\iota_{SV}^{*}\bigl(\mathbf{Q}_{\eta}^{*}(x)\bigr)
=
\iota_{SV}^{*}\left(
\boldsymbol{X}^{\top}\mathbf{L}\boldsymbol{X}
\right)
\\
&=
\iota_{SV}^{*}\left(
-(x^{0})^{2}+(x^{1})^{2}+(x^{2})^{2}+(x^{3})^{2}
\right)\\
&=
\left(
-\alpha_{0}^{2}+\alpha_{1}^{2}+\alpha_{2}^{2}+\alpha_{3}^{2}
\right)(e^{1})^{2}.
\end{aligned}
\]
Therefore, $\bigl(\mathbf{Q}_{\eta}\circ\iota_{SV}\bigr)^{*}(x)=0$ if and only if $-\alpha_{0}^{2}
+\alpha_{1}^{2}
+\alpha_{2}^{2}
+\alpha_{3}^{2}
=0.$ Equivalently, $e_{1}^{\top}\mathbf{L}e_{1}=0,$ which means that $V_{0}$ is null with respect to
$\bigl(\mathbf{Q}_{\eta}\bigr)_{\mathrm{red}}$. For the odd coordinate $\theta$ of $\mathbb{R}^{1|1}$, we obtain\[
\begin{aligned}
\bigl(\mathbf{Q}_{\eta}\circ\iota_{SV}\bigr)^{*}(\theta)
&=
\iota_{SV}^{*}\bigl(\mathbf{Q}_{\eta}^{*}(\theta)\bigr)
=
2\iota_{SV}^{*}\left(
\boldsymbol{X}^{\top}\mathbf{L}\boldsymbol{\Theta}
\right)
\\
&=
2\iota_{SV}^{*}\left(
-x^{0}\theta^{0}
+x^{1}\theta^{1}
+x^{2}\theta^{2}
+x^{3}\theta^{3}
\right)
\\
&=
2\left(
-\alpha_{0}\beta_{0}
+\alpha_{1}\beta_{1}
+\alpha_{2}\beta_{2}
+\alpha_{3}\beta_{3}
\right)e^{1}\varepsilon^{1}.
\end{aligned}
\] Thus, $\bigl(\mathbf{Q}_{\eta}\circ\iota_{SV}\bigr)^{*}(\theta)=0$ if and only if $-\alpha_{0}\beta_{0}
+\alpha_{1}\beta_{1}
+\alpha_{2}\beta_{2}
+\alpha_{3}\beta_{3}
=0.$ Equivalently, $e_{1}^{\top}\mathbf{L}\varepsilon_{1}=0,$ which means that $V_{1}$ is orthogonal to $V_{0}$. Consequently, $\mathbf{Q}_{\eta}\circ\iota_{SV}=0$ if and only if $V_{0}$ is null and $V_{1}$ is orthogonal to $V_{0}$.
\end{proof}

\begin{Rem}
Consequently, a superlinear subspace $$SV
=
\Bigl(
V_{0},
\mathcal{C}^{\infty}_{V_{0}}
\otimes
\bigwedge(V_{1})^{*}
\Bigr)
\subset\mathbb{R}^{4|4}$$ of dimension \(1|1\) is a light ray if and only if \(V_{0}\) is a
classical light ray and $V_{1}\subseteq V_{0}^{\perp}.$ Indeed, if $q(p)=p^{\top}\mathbf{L}p,
\
N_{\mathbf{Q}_{\eta}}^{\times}
=
q^{-1}(0)-\{0\},$ then, for every \(\ell\in N_{\mathbf{Q}_{\eta}}^{\times}\),
\[
(dq)_{\ell}(v)
=
2\ell^{\top}\mathbf{L}v.
\]
Therefore, $T_{\ell}N_{\mathbf{Q}_{\eta}}^{\times}
=
\ker(dq)_{\ell}
=
\ell^{\perp}.$ Hence, if $V_{0}=\operatorname{Span}_{\mathbb{R}}\{\ell\}$, then $V_{0}^{\perp}
=
T_{\ell}N_{\mathbf{Q}_{\eta}}^{\times}.$ Thus, the odd direction \(V_{1}\) may be any one-dimensional subspace
of the tangent hyperplane to the null cone at \(\ell\).
\end{Rem}

\subsection{The Null Supercone}

Consider the punctured classical null cone of Minkowski spacetime,
\[
N_{\mathbf{Q}_{\eta}}^{\times}
=
\left\{
p\in\mathbb{R}^{4}-\{0\}
\;\middle|\;
\eta_{\mathrm{red}}(p,p)=0
\right\}
\subset\mathbb{R}^{4}.
\]
To construct a subsupermanifold of $\mathbb{R}^{4|4}$ associated with
the light rays of $\mathbb{M}^{4|4}$, we equip
$N_{\mathbf{Q}_{\eta}}^{\times}$ with odd directions. For this
purpose, consider its tangent bundle
\[
TN_{\mathbf{Q}_{\eta}}^{\times}
\longrightarrow
N_{\mathbf{Q}_{\eta}}^{\times}.
\] Let $\bigwedge\mathcal{T}_{N_{\mathbf{Q}_{\eta}}^{\times}}^{*}$ 
denote the sheaf of sections of
$\bigwedge(TN_{\mathbf{Q}_{\eta}}^{\times})^{*}$. We define the
\emph{punctured null supercone} by
\[
\mathcal{N}_{\mathbf{Q}_{\eta}}^{\times}
=
\left(
N_{\mathbf{Q}_{\eta}}^{\times},
\bigwedge\mathcal{T}_{N_{\mathbf{Q}_{\eta}}^{\times}}^{*}
\right).
\] This is a subsupermanifold of $\mathbb{R}^{4|4}$. The choice of $TN_{\mathbf{Q}_{\eta}}^{\times}$ as the Batchelor
bundle is motivated by the description of the light rays in
$\mathbb{M}^{4|4}$. Each light ray is a superlinear subspace of the
form $SV
=
\left(
V_{0},
\mathcal{C}_{V_{0}}^{\infty}
\otimes
\bigwedge(V_{1})^{*}
\right),$ where $V_{0}\subset\mathbb{R}^{4}$ is a classical null line and
$V_{1}\subset\mathbb{R}^{4}$ is a line orthogonal to $V_{0}$. If
$p\in V_{0}-\{0\}$, then $V_{1}
\subseteq
T_{p}N_{\mathbf{Q}_{\eta}}^{\times}.$ Thus, the odd directions of every light ray are contained in the
fibers of the Batchelor bundle
$TN_{\mathbf{Q}_{\eta}}^{\times}$.

\section{Moduli Space
$\mathrm{HC}\bigl(O(1,3),\mathfrak{o}(\mathbf{Q}_{\eta})\bigr)$}

We now describe the moduli space $\mathrm{HC}\bigl(
O(1,3),
\mathfrak{o}(\mathbf{Q}_{\eta})
\bigr).$ We already know that this space is nonempty, since it contains the
canonical SHCP structure constructed above. Because $O(1,3)$ is
disconnected, the moduli space may contain more than one point. The
existence of additional points would correspond to exotic
supersymmetrizations of the Lorentz group $O(1,3)$. It is therefore
natural to identify these possible exotic structures and investigate
how they act on the supermanifold $\mathbb{R}^{4|4}$.

\subsection{The Automorphism Group
$\mathrm{Aut}(\mathfrak{o}(\mathbf{Q}_{\eta}))$}

The Lie superalgebra $\mathfrak{o}(\mathbf{Q}_{\eta})$ is characterized
by the triple $\left(
\mathfrak{o}(1,3),
\operatorname{ad}^{\Pi},
0
\right).$ As shown in Appendix~\ref{autsuplor}, its automorphism group is
\[
\mathrm{Aut}\bigl(\mathfrak{o}(\mathbf{Q}_{\eta})\bigr)
\cong
\mathrm{Comm}(\operatorname{ad})
\rtimes
\mathrm{Aut}\bigl(\mathfrak{o}(1,3)\bigr)
\cong
\mathbb{C}^{\times}
\rtimes
\mathrm{Aut}\bigl(\mathfrak{o}(1,3)\bigr),
\]
where
\[
\mathrm{Comm}(\operatorname{ad})
=
\left\{
T\in\mathrm{GL}\bigl(\mathfrak{o}(1,3)\bigr)
\;\middle|\;
T\circ\operatorname{ad}(P)
=
\operatorname{ad}(P)\circ T
\text{ for every }
P\in\mathfrak{o}(1,3)
\right\}
\cong
\mathbb{C}^{\times}.
\] More precisely, for each
\(z=a+\mathbf{i}b\in\mathbb{C}^{\times}\), define $T_z
=
a\,\mathrm{id}_{\mathfrak{o}(1,3)}
+
b\,\star_{\mathfrak{o}},$ where $$\star_{\mathfrak{o}}:
\mathfrak{o}(1,3)
\longrightarrow
\mathfrak{o}(1,3)$$ is the Hodge operator on \(\mathfrak{o}(1,3)\), which satisfies $\star_{\mathfrak{o}}^{2}
=
-\mathrm{id}_{\mathfrak{o}(1,3)};$ 
see~\eqref{hodges}. 

For every $\varphi_{0}
\in
\mathrm{Aut}\bigl(\mathfrak{o}(1,3)\bigr)$ and $z\in\mathbb{C}^{\times}$, the corresponding automorphism $F_{\varphi_{0},T_{z}}
\in
\mathrm{Aut}\bigl(\mathfrak{o}(\mathbf{Q}_{\eta})\bigr)$ is given by
\[
F_{\varphi_{0},T_{z}}
\bigl(P_{0}+\Pi P_{1}\bigr)
=
\varphi_{0}(P_{0})
+
\Pi\Bigl(
T_{z}\bigl(\varphi_{0}(P_{1})\bigr)
\Bigr),
\]
for every $P_{0},P_{1}\in\mathfrak{o}(1,3).$

\subsection{The Space
$\widetilde{\mathrm{HC}}
\bigl(O(1,3),\mathfrak{o}(\mathbf{Q}_{\eta})\bigr)$}

According to \eqref{remHC}, the space
$$\widetilde{\mathrm{HC}}
\bigl(O(1,3),\mathfrak{o}(\mathbf{Q}_{\eta})\bigr)$$ consists of the representations $\sigma_{1}:
O(1,3)
\to
\mathrm{GL}\bigl(\Pi\mathfrak{o}(1,3)\bigr)$ satisfying $(d\sigma_{1})_{e}
=
\operatorname{ad}^{\Pi}$ and
\[
\operatorname{Ad}_{O(1,3)}(M)
\oplus
\sigma_{1}(M)
\in
\operatorname{Aut}\bigl(\mathfrak{o}(\mathbf{Q}_{\eta})\bigr)
\]
for every \(M\in O(1,3)\). To describe this space, recall the natural SHCP structure introduced
in Section~\ref{nlshcp}. Its representation on the odd part is
\[
\sigma_{+}:
O(1,3)
\longrightarrow
\mathrm{GL}\bigl(\Pi\mathfrak{o}(1,3)\bigr),
\]
defined by $\sigma_{+}(M)(\Pi P_{1})
=
\Pi\bigl(MP_{1}M^{-1}\bigr)
=
\Pi\bigl(
\operatorname{Ad}_{O(1,3)}(M)(P_{1})
\bigr).$ Its differential is precisely the
representation \(\operatorname{ad}^{\Pi}\), since
\[
\begin{aligned}
(d\sigma_{+})_{e}(P_{0})(\Pi P_{1})
&=
\left.\frac{d}{dt}\right|_{t=0}
\sigma_{+}\bigl(\exp(tP_{0})\bigr)(\Pi P_{1})
=
\left.\frac{d}{dt}\right|_{t=0}
\Pi\bigl(\exp(tP_{0})P_{1}\exp(-tP_{0})\bigr)
\\
&=
\Pi[P_{0},P_{1}]
=
\operatorname{ad}^{\Pi}(P_{0})(\Pi P_{1}).
\end{aligned}
\]
Therefore, $(d\sigma_{+})_{e}
=
\operatorname{ad}^{\Pi}.$ Every representation $\sigma\in
\widetilde{\mathrm{HC}}
\bigl(O(1,3),\mathfrak{o}(\mathbf{Q}_{\eta})\bigr)$ must coincide with $\sigma_{+}$ when restricted to the identity
component $SO^{+}(1,3)$; that is,
\[
\left.\sigma\right|_{SO^{+}(1,3)}
=
\left.\sigma_{+}\right|_{SO^{+}(1,3)}.
\]
The group of connected components $O(1,3)/SO^{+}(1,3)
\cong
\mathbb{Z}_{2}\times\mathbb{Z}_{2}$ is generated by the classes represented by the parity and
time-reversal transformations $\mathbf{P}$ and $\mathbf{T}$,
respectively. Since the exact sequence
\[
\{e\}
\longrightarrow
SO^{+}(1,3)
\longrightarrow
O(1,3)
\longrightarrow
O(1,3)/SO^{+}(1,3)
\cong
\mathbb{Z}_{2}\times\mathbb{Z}_{2}
\longrightarrow
\{e\}
\]
splits, Lemma~\ref{ext1} implies that the set $\mathrm{E}\bigl(
\left.\sigma_{+}\right|_{SO^{+}(1,3)},O(1,3)
\bigr)$ of extensions of
$\left.\sigma_{+}\right|_{SO^{+}(1,3)}$ to the whole group
$O(1,3)$ is in bijective correspondence with the homomorphisms $\alpha:
\mathbb{Z}_{2}\times\mathbb{Z}_{2}
\longrightarrow
\mathrm{GL}\bigl(\Pi\mathfrak{o}(1,3)\bigr)$ satisfying \begin{equation}\label{Condext}
\alpha(\mathbf{P}^{m}\mathbf{T}^{n})
\circ
\sigma_{+}(M)
=
\sigma_{+}(\widetilde{M})
\circ
\alpha(\mathbf{P}^{m}\mathbf{T}^{n}),    
\end{equation} where $m,n\in\{0,1\},
 \ 
M,\widetilde{M}\in SO^{+}(1,3),$ and $\widetilde{M}$ is uniquely determined by
\[
\mathbf{P}^{m}\mathbf{T}^{n}M
=
\widetilde{M}\mathbf{P}^{m}\mathbf{T}^{n}.
\]
Since $\mathbf{P}^{2}
=
\mathbf{T}^{2}
=
\mathbbm{1}_{4},
 \ 
\mathbf{P}\mathbf{T}
=
\mathbf{T}\mathbf{P},$ we have $\widetilde{M}
=
\mathbf{P}^{m}\mathbf{T}^{n}
M
\mathbf{T}^{n}\mathbf{P}^{m}.$ Given such a homomorphism $\alpha$, by \eqref{extA1} the corresponding extension $\sigma_{\alpha}:
O(1,3)
\longrightarrow
\mathrm{GL}\bigl(\Pi\mathfrak{o}(1,3)\bigr)$ is defined by \begin{equation}\label{extdef}
\sigma_{\alpha}
\bigl(M\mathbf{P}^{m}\mathbf{T}^{n}\bigr)
=
\sigma_{+}(M)
\circ
\alpha(\mathbf{P}^{m}\mathbf{T}^{n}),
\end{equation} where $M\in SO^{+}(1,3),
\ 
m,n\in\{0,1\}.$ The compatibility condition \eqref{Condext} guarantees that $\sigma_{\alpha}$ is a
group homomorphism, and its restriction to $SO^{+}(1,3)$ is precisely
$\sigma_{+}$. To describe all extensions of this representation, we must determine
the possible values of $\alpha(\mathbf{P})$ and
$\alpha(\mathbf{T})$. We first observe that $\mathbf{P}\mathbf{T}
=
-\mathbbm{1}_{4}.$ Since $-\mathbbm{1}_{4}$ is central in $O(1,3)$, its adjoint action
on $\mathfrak{o}(1,3)$ is trivial. Therefore,
\[
\sigma_{+}(\mathbf{P}\mathbf{T})
=
\sigma_{+}(-\mathbbm{1}_{4})
=
\mathrm{id}_{\Pi\mathfrak{o}(1,3)}.
\]
Since $\sigma_{+}$ is a representation, it follows that $\sigma_{+}(\mathbf{P})
\circ
\sigma_{+}(\mathbf{T})
=
\mathrm{id}_{\Pi\mathfrak{o}(1,3)}.$ Moreover, both $\sigma_{+}(\mathbf{P})$ and
$\sigma_{+}(\mathbf{T})$ are involutions. Hence, $\sigma_{+}(\mathbf{P})
=
\sigma_{+}(\mathbf{T}).$ We denote this common involution by $\mathbf{I}
:=
\sigma_{+}(\mathbf{P})
=
\sigma_{+}(\mathbf{T}).$ With this observation in mind, we prove the following lemma.

\begin{Lema}
Let $\alpha:
\mathbb{Z}_{2}\times\mathbb{Z}_{2}
\longrightarrow
\mathrm{GL}\bigl(\Pi\mathfrak{o}(1,3)\bigr)$ be a homomorphism satisfying the compatibility condition
\eqref{Condext}. Then there exist $z\in\mathbb{S}^{1}\subset\mathbb{C},
 \ 
\varepsilon\in\{1,-1\},$ such that $\alpha(\mathbf{P})
=
\mathbf{I}\circ C_{z},
 \ 
\alpha(\mathbf{T})
=
\varepsilon\,\mathbf{I}\circ C_{z}.$
\end{Lema}

\begin{proof}
By the compatibility condition, for every
$M\in SO^{+}(1,3)$,
\[
\alpha(\mathbf{P})\circ\sigma_{+}(M)
=
\sigma_{+}(\mathbf{P}M\mathbf{P})
\circ\alpha(\mathbf{P}).
\]
Since $\mathbf{P}^{2}=\mathbbm{1}_{4}$ and $\alpha$ is a group
homomorphism, $\alpha(\mathbf{P})^{2}
=
\mathrm{id}_{\Pi\mathfrak{o}(1,3)}.$ Consequently,
\[
\alpha(\mathbf{P})
\circ\sigma_{+}(M)
\circ\alpha(\mathbf{P})
=
\sigma_{+}(\mathbf{P}M\mathbf{P}).
\] Set $C_{\mathbf{P}}
:=
\mathbf{I}\circ\alpha(\mathbf{P}),$ where $\mathbf{I}
=
\sigma_{+}(\mathbf{P})
=
\sigma_{+}(\mathbf{T}).$ Since both $\mathbf{I}$ and $\alpha(\mathbf{P})$ are involutions, $C_{\mathbf{P}}^{-1}
=
\alpha(\mathbf{P})\circ\mathbf{I}.$ Therefore,

\[
C_{\mathbf{P}}\circ\sigma_{+}(M)\circ C_{\mathbf{P}}^{-1}
=
\mathbf{I}\circ\alpha(\mathbf{P})\circ\sigma_{+}(M)
\circ\alpha(\mathbf{P})\circ\mathbf{I}
=
\sigma_{+}(\mathbf{P})\circ\sigma_{+}(\mathbf{P}M\mathbf{P})
\circ\sigma_{+}(\mathbf{P})
=
\sigma_{+}(M).
\]
Thus, $C_{\mathbf{P}}\circ\sigma_{+}(M)
=
\sigma_{+}(M)\circ C_{\mathbf{P}}$ for every \(M\in SO^{+}(1,3)\). Differentiating this identity at
\(\mathbbm{1}_{4}\in SO^{+}(1,3)\), we obtain $C_{\mathbf{P}}\circ(d\sigma_{+})_{e}(X)
=
(d\sigma_{+})_{e}(X)\circ C_{\mathbf{P}}$ for every \(X\in\mathfrak{o}(1,3)\). Since $(d\sigma_{+})_{e}
=
\operatorname{ad}^{\Pi},$ it follows that $C_{\mathbf{P}}
\in
\mathrm{Comm}(\operatorname{ad}^{\Pi}).$ Replacing \(\mathbf{P}\) by \(\mathbf{T}\) in the preceding argument
shows that $C_{\mathbf{T}}
:=
\mathbf{I}\circ\alpha(\mathbf{T})
\in
\mathrm{Comm}(\operatorname{ad}^{\Pi}).$ Hence, there exist \(z,w\in\mathbb{C}^{\times}\) such that $C_{\mathbf{P}}=C_z,
 \
C_{\mathbf{T}}=C_w.$ Since \(\mathbf{I}^{2}=\mathrm{id}_{\Pi\mathfrak{o}(1,3)}\), we obtain
\[
\alpha(\mathbf{P})
=
\mathbf{I}\circ C_z,
\qquad
\alpha(\mathbf{T})
=
\mathbf{I}\circ C_w.
\]  By Lemma~\ref{comancom}, the involution \(\mathbf{I}\) anticommutes
with \(\star_{\mathfrak{o}}^{\Pi}\). Then, $\mathbf{I}\circ C_u
=
C_{\overline{u}}\circ\mathbf{I}$ for every \(u\in\mathbb{C}^{\times}\). Therefore,
\[
\alpha(\mathbf{P})^{2}
=
\mathbf{I}\circ C_z\circ\mathbf{I}\circ C_z
=
C_{\overline{z}}\circ C_z
=
C_{\overline{z}z}
=
|z|^{2}\mathrm{id}_{\Pi\mathfrak{o}(1,3)}.
\]
Since \(\alpha(\mathbf{P})^{2}
=\mathrm{id}_{\Pi\mathfrak{o}(1,3)}\), it follows that $|z|=1.$ Similarly, the condition
\[
\alpha(\mathbf{T})^{2}
=
\mathrm{id}_{\Pi\mathfrak{o}(1,3)}
\]
implies that $|w|=1.$ Hence, $z,w\in\mathbb{S}^{1}.$ Since \(\mathbf{P}\) and \(\mathbf{T}\) commute and \(\alpha\) is a
group homomorphism, $\alpha(\mathbf{P})\circ\alpha(\mathbf{T})
=
\alpha(\mathbf{T})\circ\alpha(\mathbf{P}).$ On the one hand,
\[
\alpha(\mathbf{P})\circ\alpha(\mathbf{T})
=
\mathbf{I}\circ C_z\circ\mathbf{I}\circ C_w
=
C_{\overline{z}w}.
\] On the other hand, $\alpha(\mathbf{T})\circ\alpha(\mathbf{P})
=
\mathbf{I}\circ C_w
\circ\mathbf{I}\circ C_z
=
C_{\overline w z}.$ Since the map
\[
\mathbb{C}^{\times}
\longrightarrow
\mathrm{Comm}(\operatorname{ad}^{\Pi}),
\qquad
u\longmapsto C_u,
\]
is injective, we obtain $\overline z w
=
\overline w z.$ Setting $\varepsilon:=\frac{w}{z}\in\mathbb{S}^{1},$ this equality becomes $\varepsilon=\overline \varepsilon.$ Thus, $\varepsilon\in\mathbb{R}$. Since $|\varepsilon|=1$, $\varepsilon\in\{1,-1\}.$ Consequently, $w=\varepsilon z.$ Finally,
\[
\alpha(\mathbf{P})
=
\mathbf{I}\circ C_z,
\qquad
\alpha(\mathbf{T})
=
\mathbf{I}\circ C_{\varepsilon z}
=
\varepsilon\,\mathbf{I}\circ C_z.
\]
\end{proof} Consequently, we obtain the following immediate corollary.

\begin{Coro}
The set $\left\{
\alpha\in\mathrm{Hom}\big(\mathbb{Z}_{2}\times\mathbb{Z}_{2},\mathrm{GL}(\Pi\mathfrak{o}(1,3))\big)
\;\middle|\;
\alpha\text{ satisfies \eqref{Condext}}
\right\}$ is in bijective correspondence with $\mathbb{S}^{1}\times\{1,-1\}.$ 
\end{Coro}

\begin{proof}
By the preceding lemma, every homomorphism $\alpha:
\mathbb{Z}_{2}\times\mathbb{Z}_{2}
\longrightarrow
\mathrm{GL}\bigl(\Pi\mathfrak{o}(1,3)\bigr)$ satisfying \eqref{Condext} is uniquely determined by a pair $(z,\varepsilon)
\in
\mathbb{S}^{1}\times\{1,-1\}.$ Under the identification
\[
\mathbb{Z}_{2}\times\mathbb{Z}_{2}
=
\left\{
\mathbbm{1}_{4},
\mathbf{P},
\mathbf{T},
\mathbf{P}\mathbf{T}
\right\},
\]
the corresponding homomorphism is given by
\[
\alpha_{z,\varepsilon}(\mathbbm{1}_{4})
=
\mathrm{id}_{\Pi\mathfrak{o}(1,3)},
 \ 
\alpha_{z,\varepsilon}(\mathbf{P})
=
\mathbf{I}\circ C_z,
 \ \alpha_{z,\varepsilon}(\mathbf{T})
=
\varepsilon\,\mathbf{I}\circ C_z,
 \ 
\alpha_{z,\varepsilon}(\mathbf{P}\mathbf{T})
=
\varepsilon\,\mathrm{id}_{\Pi\mathfrak{o}(1,3)}.
\] Conversely, for every $(z,\varepsilon)
\in
\mathbb{S}^{1}\times\{1,-1\},$ the preceding formulas define a homomorphism $\alpha_{z,\varepsilon}:
\mathbb{Z}_{2}\times\mathbb{Z}_{2}
\longrightarrow
\mathrm{GL}\bigl(\Pi\mathfrak{o}(1,3)\bigr)$ satisfying \eqref{Condext}. It follows directly that the correspondence $(z,\varepsilon)
\longmapsto
\alpha_{z,\varepsilon}$ is a bijection.
\end{proof}

We can now describe the set of extensions $\mathrm{E}(\sigma_{+}|_{SO^{+}(1,3)},O(1,3)).$

\begin{Prop}
The set $\mathrm{E}\bigl(
\left.\sigma_{+}\right|_{SO^{+}(1,3)},O(1,3)
\bigr)$ of extensions of the representation
\[
\left.\sigma_{+}\right|_{SO^{+}(1,3)}:
SO^{+}(1,3)
\longrightarrow
\mathrm{GL}\bigl(\Pi\mathfrak{o}(1,3)\bigr)
\]
is in bijective correspondence with $\mathbb{S}^{1}\times\{1,-1\}.$ More precisely, for each
\[
(z,\varepsilon)
=
(a+\mathbf{i}b,\varepsilon)
\in
\mathbb{S}^{1}\times\{1,-1\},
\]
the corresponding extension $\sigma_{z,\varepsilon}:
O(1,3)
\longrightarrow
\mathrm{GL}\bigl(\Pi\mathfrak{o}(1,3)\bigr)$ is given by
\[
\sigma_{z,\varepsilon}(g)(\Pi Q_{1})
=
\begin{cases}
\Pi\bigl(
\operatorname{Ad}_{O(1,3)}(M)(Q_{1})
\bigr),
&
g=M,
\\[4pt]
\Pi\Bigl(
\bigl(
\operatorname{Ad}_{O(1,3)}(M\mathbf{P})
\circ C_{z}
\bigr)(Q_{1})
\Bigr),
&
g=M\mathbf{P},
\\[4pt]
\varepsilon\,
\Pi\Bigl(
\bigl(
\operatorname{Ad}_{O(1,3)}(M\mathbf{T})
\circ C_{z}
\bigr)(Q_{1})
\Bigr),
&
g=M\mathbf{T},
\\[4pt]
\varepsilon\,
\Pi\bigl(
\operatorname{Ad}_{O(1,3)}(M)(Q_{1})
\bigr),
&
g=M\mathbf{P}\mathbf{T},
\end{cases}
\]
where $M\in SO^{+}(1,3),
 \ 
Q_{1}\in\mathfrak{o}(1,3),$ and $C_{z}
=
a\,\mathrm{id}_{\mathfrak{o}(1,3)}
+
b\,\star_{\mathfrak{o}}.$ 
\end{Prop}
\begin{proof}
For every homomorphism $\alpha_{z,\varepsilon}:
\mathbb{Z}_{2}\times\mathbb{Z}_{2}
\longrightarrow
\mathrm{GL}\bigl(\Pi\mathfrak{o}(1,3)\bigr)$ satisfying \eqref{Condext}, the construction in \eqref{extdef}
determines an extension $\sigma_{z,\varepsilon}:
O(1,3)
\longrightarrow
\mathrm{GL}\bigl(\Pi\mathfrak{o}(1,3)\bigr)$ defined by $\sigma_{z,\varepsilon}
\bigl(M\mathbf{P}^{m}\mathbf{T}^{n}\bigr)
=
\sigma_{+}(M)
\circ
\alpha_{z,\varepsilon}
\bigl(\mathbf{P}^{m}\mathbf{T}^{n}\bigr),$ where $M\in SO^{+}(1,3),
 \ 
m,n\in\{0,1\}.$ Its values on the four connected components of \(O(1,3)\) are
\[
\sigma_{z,\varepsilon}(M)
=
\sigma_{+}(M),
\]
\[
\sigma_{z,\varepsilon}(M\mathbf{P})
=
\sigma_{+}(M)\circ\alpha_{z,\varepsilon}(\mathbf{P})
=
\sigma_{+}(M)\circ\mathbf{I}\circ C_z
=
\sigma_{+}(M\mathbf{P})\circ C_z,
\]

\[
\sigma_{z,\varepsilon}(M\mathbf{T})
=
\sigma_{+}(M)\circ\alpha_{z,\varepsilon}(\mathbf{T})
=
\varepsilon\,\sigma_{+}(M)\circ\mathbf{I}\circ C_z
=
\varepsilon\,\sigma_{+}(M\mathbf{T})\circ C_z,
\]
and $\sigma_{z,\varepsilon}(M\mathbf{P}\mathbf{T})
=
\sigma_{+}(M)\circ
\alpha_{z,\varepsilon}(\mathbf{P}\mathbf{T})
=
\varepsilon\,\sigma_{+}(M).$ Therefore, the set of extensions $\mathrm{E}\bigl(
\left.\sigma_{+}\right|_{SO^{+}(1,3)},
O(1,3)
\bigr)$ is in bijective correspondence with $\mathbb{S}^{1}\times\{1,-1\}.$ 
\end{proof}

Among all extensions of the representation $\left.\sigma_{+}\right|_{SO^{+}(1,3)},$ we must determine which ones combine with $\mathrm{Ad}_{O(1,3)}$ to define an automorphism of the Lie superalgebra $\mathfrak{o}(\mathbf{Q}_{\eta})$, and hence satisfy the requirements in  \eqref{remHC}.

\begin{Prop}
Every extension $\sigma_{z,\varepsilon}
\in
\mathrm{E}\bigl(
\left.\sigma_{+}\right|_{SO^{+}(1,3)},O(1,3)
\bigr),$ satisfies
\[
\mathrm{Ad}_{O(1,3)}(g)
\oplus
\sigma_{z,\varepsilon}(g)
\in
\mathrm{Aut}\bigl(\mathfrak{o}(\mathbf{Q}_{\eta})\bigr)
\]
for every $g\in O(1,3)$. Consequently,
\[
\widetilde{\mathrm{HC}}
\bigl(O(1,3),\mathfrak{o}(\mathbf{Q}_{\eta})\bigr)
=
\mathrm{E}\bigl(
\left.\sigma_{+}\right|_{SO^{+}(1,3)},O(1,3)
\bigr)
\cong
\mathbb{S}^{1}\times\{1,-1\}.
\]
\end{Prop}

\begin{proof}
Recall that every automorphism of
$\mathfrak{o}(\mathbf{Q}_{\eta})$ is of the form
\[
F_{\varphi_{0},T}
\bigl(P_{0}+\Pi P_{1}\bigr)
=
\varphi_{0}(P_{0})
+
\Pi\Bigl(
T\bigl(\varphi_{0}(P_{1})\bigr)
\Bigr),
\]
where $\varphi_{0}
\in
\mathrm{Aut}\bigl(\mathfrak{o}(1,3)\bigr),
 \ 
T\in\mathrm{Comm}(\operatorname{ad}).$
We verify the compatibility condition
\[
\operatorname{Ad}_{O(1,3)}(g)
\oplus
\sigma_{z,\varepsilon}(g)
\in
\mathrm{Aut}\bigl(\mathfrak{o}(\mathbf{Q}_{\eta})\bigr)
\]
by considering separately the four connected components of
$O(1,3)$. Suppose first that $g=M\in SO^{+}(1,3).$ By definition, $\sigma_{z,\varepsilon}(M)
=
\sigma_{+}(M).$ Moreover, for every \(P_{1}\in\mathfrak{o}(1,3)\), $\sigma_{+}(M)(\Pi P_{1})
=
\Pi\Bigl(
\operatorname{Ad}_{O(1,3)}(M)(P_{1})
\Bigr).$ Therefore, $$\operatorname{Ad}_{O(1,3)}(M)
\oplus
\sigma_{z,\varepsilon}(M)
=
F_{\operatorname{Ad}_{O(1,3)}(M),\mathrm{id}}.$$ Since $\operatorname{Ad}_{O(1,3)}(M)
\in
\mathrm{Aut}\bigl(\mathfrak{o}(1,3)\bigr)$ and $\mathrm{id}_{\mathfrak{o}(1,3)}
\in
\mathrm{Comm}(\operatorname{ad}),$ we conclude that
\[
\operatorname{Ad}_{O(1,3)}(M)
\oplus
\sigma_{z,\varepsilon}(M)
\in
\mathrm{Aut}\bigl(\mathfrak{o}(\mathbf{Q}_{\eta})\bigr).
\] Now let \(g=M\mathbf{P}\). By Lemma~\ref{comancom}, its adjoint action
anticommutes with the Hodge operator:
\[
\mathrm{Ad}_{O(1,3)}(M\mathbf{P})
\circ\star_{\mathfrak{o}}\circ
\mathrm{Ad}_{O(1,3)}(M\mathbf{P})^{-1}
=
-\star_{\mathfrak{o}}.
\] Therefore,
$\mathrm{Ad}_{O(1,3)}(M\mathbf{P})
\circ C_{z}\circ
\mathrm{Ad}_{O(1,3)}(M\mathbf{P})^{-1}
=
C_{\overline{z}},$ and thus \[
\sigma_{z,\varepsilon}(M\mathbf{P})
=
\sigma_{+}(M\mathbf{P})\circ C_{z}
=
C_{\overline{z}}\circ\sigma_{+}(M\mathbf{P}).
\] Since $C_{\overline{z}}\in\mathrm{Comm}(\mathrm{ad})$, we obtain $\mathrm{Ad}_{O(1,3)}(M\mathbf{P})
\oplus
\sigma_{z,\varepsilon}(M\mathbf{P})
=
F_{\mathrm{Ad}_{O(1,3)}(M\mathbf{P}),C_{\overline{z}}}.$ Similarly, if $g=M\mathbf{T}$, then $$\sigma_{z,\varepsilon}(M\mathbf{T})
=
\varepsilon\,\sigma_{+}(M\mathbf{T})\circ C_{z}
=
\varepsilon C_{\overline{z}}\circ\sigma_{+}(M\mathbf{T}),$$ and therefore $\mathrm{Ad}_{O(1,3)}(M\mathbf{T})
\oplus
\sigma_{z,\varepsilon}(M\mathbf{T})
=
F_{\mathrm{Ad}_{O(1,3)}(M\mathbf{T}),
\,\varepsilon C_{\overline{z}}}.$  Finally, if $g=M\mathbf{PT}$, then $\mathbf{PT}=-\mathbbm{1}_{4}$ is central in
$O(1,3)$, so
\[
\mathrm{Ad}_{O(1,3)}(M\mathbf{PT})
=
\mathrm{Ad}_{O(1,3)}(M).
\]
Moreover, $\sigma_{z,\varepsilon}(M\mathbf{PT})
=
\varepsilon\,\sigma_{+}(M),$ and hence
\[
\mathrm{Ad}_{O(1,3)}(M\mathbf{PT})
\oplus
\sigma_{z,\varepsilon}(M\mathbf{PT})
=
F_{\mathrm{Ad}_{O(1,3)}(M),\,
\varepsilon\mathrm{id}}.
\] In every case, $\mathrm{Ad}_{O(1,3)}(g)
\oplus
\sigma_{z,\varepsilon}(g)
\in
\mathrm{Aut}\bigl(\mathfrak{o}(\mathbf{Q}_{\eta})\bigr)$ for every $g\in O(1,3)$ and every
$(z,\varepsilon)\in\mathbb S^{1}\times\{1,-1\}$.
\end{proof}

\subsection{Final Description of 
$\mathrm{HC}\bigl(O(1,3),\mathfrak{o}(\mathbf{Q}_{\eta})\bigr)$}

Before giving the final description of the moduli space
\[
\mathrm{HC}\bigl(
O(1,3),
\mathfrak{o}(\mathbf{Q}_{\eta})
\bigr),
\]
we establish some properties of the automorphism group
\(\mathrm{Aut}(O(1,3))\). We begin with the following standard result;
see \cite[Proposition~1.14]{Meinrenken}.

\begin{Lema}
The center of the Lorentz group is $Z\bigl(O(1,3)\bigr)
=
\left\{
\mathbbm{1}_{4},
-\mathbbm{1}_{4}
\right\}.$ \end{Lema}

We now establish some properties of the automorphisms of \(O(1,3)\).

\begin{Lema}\label{autLorentz}
Let $\Phi\in\mathrm{Aut}\bigl(O(1,3)\bigr).$ Then the following properties hold:

\begin{enumerate}
    \item $\Phi$ preserves the identity component
    $\Phi\bigl(SO^{+}(1,3)\bigr)
    =
    SO^{+}(1,3).$  
\item $\Phi$ fixes the element $\mathbf{PT}=-\mathbbm{1}_{4}.$
\item The automorphism induced by $\Phi$ on the group of connected
    components
    \[
    O(1,3)/SO^{+}(1,3)
    \cong
    \mathbb{Z}_{2}\times\mathbb{Z}_{2}
    \]
    fixes the class of $\mathbf{PT}$. Consequently, it either fixes the classes
    of $\mathbf{P}$ and $\mathbf{T}$ or interchanges them.
\end{enumerate}
\end{Lema}

\begin{proof}
The identity component of any Lie group is a characteristic subgroup.
Therefore, every Lie group automorphism of $O(1,3)$ preserves
$SO^{+}(1,3)$:
\[
\Phi\bigl(SO^{+}(1,3)\bigr)
=
SO^{+}(1,3).
\]
Hence, $\Phi$ induces an automorphism $\overline{\Phi}:
O(1,3)/SO^{+}(1,3)
\longrightarrow
O(1,3)/SO^{+}(1,3).$ Now, the center of the Lorentz group is $Z\bigl(O(1,3)\bigr)
=
\{\mathbbm{1}_{4},-\mathbbm{1}_{4}\}
=
\{\mathbbm{1}_{4},\mathbf{PT}\}.$ Since the center is a characteristic subgroup, $\Phi$ preserves it.
Moreover, every group automorphism fixes the identity element, so $\Phi(\mathbbm{1}_{4})=\mathbbm{1}_{4}.$ It follows that $$\Phi(\mathbf{PT})=\mathbf{PT}.$$ Consequently, the induced automorphism $\overline{\Phi}$ fixes the
class $\mathbf{PT}\,SO^{+}(1,3).$ The three nontrivial elements of
$\mathbb{Z}_{2}\times\mathbb{Z}_{2}$ are represented by $\mathbf{P}$, $\mathbf{T}$, and
$\mathbf{PT}$. Since the class of $\mathbf{PT}$ is fixed, there are only two
possibilities: \[
\overline{\Phi}(\mathbf{P})=\mathbf{P},
\quad
\overline{\Phi}(\mathbf{T})=\mathbf{T},
\qquad\text{or}\qquad
\overline{\Phi}(\mathbf{P})=\mathbf{T},
\quad
\overline{\Phi}(\mathbf{T})=\mathbf{P}.
\]
Thus, $\overline{\Phi}$ either fixes or interchanges the classes of
$\mathbf{P}$ and $\mathbf{T}$.
\end{proof}

\begin{Thm}
The moduli space $\mathrm{HC}\bigl(
O(1,3),\mathfrak{o}(\mathbf{Q}_{\eta})
\bigr)$ consists of exactly two points. More precisely,
\[
\mathrm{HC}\bigl(
O(1,3),\mathfrak{o}(\mathbf{Q}_{\eta})
\bigr)
=
\big\{
[\sigma_{+}],
[\sigma_{-}]
\big\}.
\]
Equivalently, for every \(z,z'\in\mathbb{S}^{1}\) and
\(\varepsilon,\varepsilon'\in\{1,-1\}\),
\[
\sigma_{z,\varepsilon}
\sim
\sigma_{z',\varepsilon'}
\quad\text{if and only if}\quad
\varepsilon=\varepsilon'.
\]
\end{Thm}

\begin{proof}
We first prove that, for every \(z,z'\in\mathbb{S}^{1}\) and every
fixed \(\varepsilon\in\{1,-1\}\),
\[
\sigma_{z,\varepsilon}
\sim
\sigma_{z',\varepsilon}.
\]
Recall that
\[
\sigma_{z,\varepsilon}(g)
=
\begin{cases}
\sigma_{+}(M),
& g=M,\\[2mm]
\sigma_{+}(M\mathbf{P})\circ C_z,
& g=M\mathbf{P},\\[2mm]
\varepsilon\,\sigma_{+}(M\mathbf{T})\circ C_z,
& g=M\mathbf{T},\\[2mm]
\varepsilon\,\sigma_{+}(M\mathbf{P}\mathbf{T}),
& g=M\mathbf{P}\mathbf{T},
\end{cases}
\qquad
M\in SO^{+}(1,3).
\] Choose \(w\in\mathbb{C}^{\times}\) such that $\frac{\overline w}{w}
=
\frac{z'}{z},$ and consider the automorphism
\[
F_{\mathrm{id},C_w}
\in
\mathrm{Aut}\bigl(\mathfrak{o}(\mathbf{Q}_{\eta})\bigr).
\]
Its restriction to the even part is the identity, whereas its
restriction to the odd part is \(C_w\). We take $\Phi=\mathrm{id}_{O(1,3)}.$ Then $(d\Phi)_{e}
=
\mathrm{id}_{\mathfrak{o}(1,3)}
=
\left.F_{\mathrm{id},C_w}\right|_
{\mathfrak{o}(\mathbf{Q}_{\eta})_{0}},$ Thus, the required compatibility between the group and Lie
superalgebra automorphisms is satisfied; see~\eqref{HCclass}. Define $\sigma'(g)
=
C_w\circ\sigma_{z,\varepsilon}(g)\circ C_{w^{-1}}.$ We verify that $\sigma'(g)=\sigma_{z',\varepsilon}(g)$ on the four connected components of \(O(1,3)\). By Lemma~\ref{comancom}, \(C_w\) commutes with \(\sigma_{+}(M)\) for
every \(M\in SO^{+}(1,3)\),
\[
\sigma'(M)
=
C_w\circ\sigma_{+}(M)\circ C_{w^{-1}}
=
\sigma_{+}(M)
=
\sigma_{z',\varepsilon}(M).
\]
Now let \(g=M\mathbf{P}\). By Lemma~\ref{comancom}, since
\(M\mathbf{P}\) reverses orientation, its adjoint action anticommutes
with the Hodge operator. Therefore,
\[
C_w\circ\sigma_{+}(M\mathbf{P})
=
\sigma_{+}(M\mathbf{P})\circ C_{\overline w}.
\]
It follows that
\[
\begin{aligned}
\sigma'(M\mathbf{P})
&=
C_w\circ\sigma_{+}(M\mathbf{P})\circ C_z\circ C_{w^{-1}}
=
\sigma_{+}(M\mathbf{P})
\circ C_{\overline{w}}\circ C_z\circ C_{w^{-1}}
\\
&=
\sigma_{+}(M\mathbf{P})\circ C_{\overline{w}zw^{-1}}
=
\sigma_{+}(M\mathbf{P})\circ C_{z'}
=
\sigma_{z',\varepsilon}(M\mathbf{P}).
\end{aligned}
\] The same argument applies to \(g=M\mathbf{T}\), giving $$\sigma'(M\mathbf{T})
=
\varepsilon\,
\sigma_{+}(M\mathbf{T})\circ C_{z'}
=
\sigma_{z',\varepsilon}(M\mathbf{T}).$$ Finally, \(M\mathbf{P}\mathbf{T}\) preserves orientation, so \(C_w\)
commutes with \(\sigma_{+}(M\mathbf{P}\mathbf{T})\). Hence,
\[
\sigma'(M\mathbf{P}\mathbf{T})
=
C_w\circ
\bigl(\varepsilon\,\sigma_{+}(M\mathbf{P}\mathbf{T})\bigr)
\circ C_{w^{-1}}
=
\varepsilon\,\sigma_{+}(M\mathbf{P}\mathbf{T})
=
\sigma_{z',\varepsilon}(M\mathbf{P}\mathbf{T}).
\]
Therefore, $\sigma_{z,\varepsilon}
\sim
\sigma_{z',\varepsilon}.$ 

It remains to prove that the classes corresponding to
\(\varepsilon=1\) and \(\varepsilon=-1\) are distinct. Suppose that $\sigma_{z,\varepsilon}
\sim
\sigma_{z',\varepsilon'}.$ Then there exist $\Phi\in\mathrm{Aut}\bigl(O(1,3)\bigr)$ and a automorphism $F=F_0\oplus F_1
\in
\mathrm{Aut}\bigl(\mathfrak{o}(\mathbf{Q}_{\eta})\bigr)$ such that $F_0=(d\Phi)_{e}$ and
\begin{equation}\label{HClor}
\sigma_{z',\varepsilon'}(g)
=
F_1\circ
\sigma_{z,\varepsilon}\bigl(\Phi(g)\bigr)
\circ F_1^{-1}
\end{equation}
for every \(g\in O(1,3)\). Every automorphism of \(O(1,3)\) preserves its identity component.
Moreover,
\[
Z\bigl(O(1,3)\bigr)
=
\left\{
\mathbbm{1}_{4},
-\mathbbm{1}_{4}
\right\}
=
\left\{
\mathbbm{1}_{4},
\mathbf{P}\mathbf{T}
\right\}.
\]
Since a group automorphism preserves the center and fixes the
identity, while also being injective, we have $\Phi(\mathbf{P}\mathbf{T})
=
\mathbf{P}\mathbf{T}.$ Consequently, \(\Phi\) preserves both $SO^{+}(1,3)$ and $\mathbf{P}\mathbf{T}\,SO^{+}(1,3).$ Evaluating \eqref{HClor} at \(\mathbf{P}\mathbf{T}\), we obtain $\sigma_{z',\varepsilon'}(\mathbf{P}\mathbf{T})
=
\varepsilon'\,
\mathrm{id}_{\mathfrak{o}(\mathbf{Q}_{\eta})_{1}},$ because $\operatorname{Ad}_{O(1,3)}(\mathbf{P}\mathbf{T})
=
\operatorname{Ad}_{O(1,3)}(-\mathbbm{1}_{4})
=
\mathrm{id}_{\mathfrak{o}(1,3)}.$ On the other hand,
\[
F_1\circ\sigma_{z,\varepsilon}\bigl(\Phi(\mathbf{P}\mathbf{T})\bigr)
\circ F_1^{-1}
=
F_1\circ\sigma_{z,\varepsilon}(\mathbf{P}\mathbf{T})\circ F_1^{-1}
=
F_1\circ
\left(\varepsilon\,\mathrm{id}_{\mathfrak{o}(\mathbf{Q}_{\eta})_{1}}\right)
\circ F_1^{-1}
=
\varepsilon\,\mathrm{id}_{\mathfrak{o}(\mathbf{Q}_{\eta})_{1}}.
\]
Therefore, $\varepsilon'=\varepsilon.$ Thus, the extensions with \(\varepsilon=1\) are not equivalent to
those with \(\varepsilon=-1\). Defining $\sigma_{+}:=\sigma_{1,1},
 \ 
\sigma_{-}:=\sigma_{1,-1},$ we conclude that $$\mathrm{HC}\bigl(
O(1,3),\mathfrak{o}(\mathbf{Q}_{\eta})
\bigr)
=
\left\{
[\sigma_{+}],
[\sigma_{-}]
\right\}.$$
\end{proof}

In conclusion, by the equivalence of categories between Lie
supergroups and super Harish--Chandra pairs
(see \cite{Fioresi,Vishnyakova}), the split supermanifold
\[
\mathbf{O}(1,3)
=
\left(
O(1,3),
\mathcal{C}^{\infty}_{O(1,3)}
\otimes
\bigwedge
\bigl(
\Pi\mathfrak{o}(1,3)
\bigr)^{*}
\right)
\]
admits exactly two isomorphism classes of Lie supergroup structures
whose reduced Lie group is \(O(1,3)\) and whose Lie superalgebra is
\[
\mathfrak{o}(\mathbf{Q}_{\eta})
=
\mathfrak{o}(1,3)
\oplus
\Pi\mathfrak{o}(1,3),
\]
characterized by the triple $\left(
\mathfrak{o}(1,3),
\operatorname{ad}^{\Pi},
0
\right).$ These two isomorphism classes correspond to the SHCP structures
determined by \(\sigma_{+}\) and \(\sigma_{-}\), respectively.

\section{Actions on $\mathbb{M}^{4|4}$}

We have obtained two isomorphism classes of SHCP structures with Lie
group $O(1,3)$ and Lie superalgebra
$\mathfrak{o}(\mathbf{Q}_{\eta})$. The first is the natural structure
$[\sigma_{+}]$, whose action on the supermanifold
$\mathbb{R}^{4|4}$ has already been described. The second class,
$[\sigma_{-}]$, defines an ``exotic'' SHCP structure. We now describe
how this structures acts on $\mathbb{M}^{4|4}$ and examine the
geometric properties of the resulting action. 

\subsection{Action of
$(O(1,3),\mathfrak{o}(\mathbf{Q}_{\eta}),
\mathrm{Ad}_{O(1,3)}\oplus\sigma_{+})$
on $\mathbb{M}^{4|4}$}

In view of the descriptions of global superlinear isometries and
infinitesimal isometries given in Sections~\ref{Giso}
and~\ref{Iiso}, it is natural to define an action
\((\psi,\rho)\) of the SHCP
\[
\bigl(
O(1,3),
\mathfrak{o}(\mathbf{Q}_{\eta}),
\mathrm{Ad}_{O(1,3)}\oplus\sigma_{+}
\bigr)
\]
on \(\mathbb{M}^{4|4}\) by global and infinitesimal isometries.

Define $\psi:
\bigl(O(1,3),\mathcal{C}_{O(1,3)}^{\infty}\bigr)
\times\mathbb{R}^{4|4}
\longrightarrow
\mathbb{R}^{4|4}$ in the coordinates
\(\{\boldsymbol{X};\boldsymbol{\Theta}\}\) by
\[
\psi^{*}(\boldsymbol{X})
=
\mathbf{A}|_{O(1,3)}\boldsymbol{X},
\qquad
\psi^{*}(\boldsymbol{\Theta})
=
\mathbf{A}|_{O(1,3)}\boldsymbol{\Theta},
\]
where \(\mathbf{A}|_{O(1,3)}\) denotes the matrix of coordinate
functions on \(\mathrm{GL}(4,\mathbb{R})\) restricted to \(O(1,3)\).
For every \(M\in O(1,3)\), the induced morphism $\psi_M:
\mathbb{R}^{4|4}
\longrightarrow
\mathbb{R}^{4|4}$ is a global superlinear isometry, as shown in
Section~\ref{Giso}. The Lie superalgebra antimorphism $\rho:
\mathfrak{o}(\mathbf{Q}_{\eta})
\longrightarrow
\mathrm{Der}(\mathcal{R}^{4|4})$ is defined by
\[
\rho(P_0+\Pi P_1)
=
V_{P_0}+V_{P_1}
=
\begin{pmatrix}
P_0&0\\
0&P_0
\end{pmatrix}
+
\begin{pmatrix}
0&0\\
P_1&0
\end{pmatrix},
\]
where \(P_0,P_1\in\mathfrak{o}(1,3)\). As shown in
Section~\ref{Iiso}, the image of \(\rho\) consists of linear
infinitesimal isometries of
\(\mathbb{M}^{4|4}=(\mathbb{R}^{4|4},\mathbf{Q}_{\eta})\). Moreover, for every pair of
homogeneous elements
\(X,Y\in\mathfrak{o}(\mathbf{Q}_{\eta})\), $\llbracket\rho(X),\rho(Y)\rrbracket
=
-\rho\bigl(\llbracket X,Y\rrbracket\bigr).$ Therefore, \(\rho\) is a Lie superalgebra antimorphism. It remains to verify the compatibility conditions for an SHCP action;
see Definition~\ref{SHCPact}. For
\(P_0\in\mathfrak{o}(1,3)\), we have
\[
\rho(P_0)
\begin{pmatrix}
\boldsymbol{X}\\
\boldsymbol{\Theta}
\end{pmatrix}
=
\begin{pmatrix}
P_0&0\\
0&P_0
\end{pmatrix}
\begin{pmatrix}
\boldsymbol{X}\\
\boldsymbol{\Theta}
\end{pmatrix}
=
\begin{pmatrix}
P_0\boldsymbol{X}\\
P_0\boldsymbol{\Theta}
\end{pmatrix}.
\]
On the other hand,
\[
\left(
(P_0\otimes\mathrm{id}_{\mathcal{R}^{4|4}})\circ\psi^{*}
\right)
\begin{pmatrix}
\boldsymbol{X}\\
\boldsymbol{\Theta}
\end{pmatrix}
=
(P_0\otimes\mathrm{id}_{\mathcal{R}^{4|4}})
\begin{pmatrix}
\mathbf{A}|_{O(1,3)}\boldsymbol{X}\\
\mathbf{A}|_{O(1,3)}\boldsymbol{\Theta}
\end{pmatrix}
=
\begin{pmatrix}
P_0\boldsymbol{X}\\
P_0\boldsymbol{\Theta}
\end{pmatrix}.
\]
Indeed,
\[
P_0\bigl(\mathbf{A}|_{O(1,3)}\bigr)
=
\left.\frac{d}{dt}\right|_{t=0}
\mathbf{A}|_{O(1,3)}\bigl(\exp(tP_0)\bigr)
=
\left.\frac{d}{dt}\right|_{t=0}\exp(tP_0)
=
P_0.
\]
Therefore, $\rho(P_0)
=
\left(
(P_0\otimes\mathrm{id}_{\mathcal{R}^{4|4}})
\circ\psi^{*}
\right)$. We now verify the second compatibility condition. For every
\(M\in O(1,3)\) and
\(P_0+\Pi P_1\in\mathfrak{o}(\mathbf{Q}_{\eta})\), we have
\[
\begin{aligned}
\bigl(
\mathrm{Ad}_{O(1,3)}(M)\oplus\sigma_{+}(M)
\bigr)
(P_0+\Pi P_1)
&=
\mathrm{Ad}_{O(1,3)}(M)(P_0)
+
\Pi\mathrm{Ad}_{O(1,3)}(M)(P_1)\\
&=
MP_0M^{-1}
+
\Pi MP_1M^{-1}.
\end{aligned}
\]
Consequently,

$$
\rho\left(
\bigl(
\mathrm{Ad}_{O(1,3)}(M)\oplus\sigma_{+}(M)
\bigr)
(P_0+\Pi P_1)
\right)=V_{MP_0M^{-1}}
+
V_{MP_1M^{-1}}.
$$

On the other hand, in the coordinates
\(\{\boldsymbol{X};\boldsymbol{\Theta}\}\), we obtain

\[
\begin{array}{ll}
\displaystyle
\left(
\psi_{M^{-1}}^{*}
\circ
\rho(P_0+\Pi P_1)
\circ
\psi_M^{*}
\right)
\begin{pmatrix}
\boldsymbol{X}\\
\boldsymbol{\Theta}
\end{pmatrix}
&
\displaystyle =
\begin{pmatrix}
MP_0M^{-1}\boldsymbol{X}\\
MP_0M^{-1}\boldsymbol{\Theta}
\end{pmatrix}
+
\begin{pmatrix}
0\\
MP_1M^{-1}\boldsymbol{X}
\end{pmatrix}
\\[6mm]
&
\displaystyle =
\left(
V_{MP_0M^{-1}}
+
V_{MP_1M^{-1}}
\right)
\begin{pmatrix}
\boldsymbol{X}\\
\boldsymbol{\Theta}
\end{pmatrix}.
\end{array}
\]

Hence,
\[
\begin{aligned}
\psi_{M^{-1}}^{*}
\circ
\rho(P_0+\Pi P_1)
\circ
\psi_M^{*}
&=
\rho\bigl(
MP_0M^{-1}
+
\Pi MP_1M^{-1}
\bigr)\\
&=
\rho\left(
\bigl(
\mathrm{Ad}_{O(1,3)}(M)\oplus\sigma_{+}(M)
\bigr)
(P_0+\Pi P_1)
\right).
\end{aligned}
\]

Thus, the pair \((\psi,\rho)\) defines an action of $\bigl(
O(1,3),
\mathfrak{o}(\mathbf{Q}_{\eta}),
\mathrm{Ad}_{O(1,3)}\oplus\sigma_{+}
\bigr)$ on \(\mathbb{M}^{4|4}\) by global and infinitesimal superlinear
isometries.

\subsection{Invariance of Causality}

Let $SV
=
\left(
V_{0},
\mathcal{C}_{V_{0}}^{\infty}
\otimes
\bigwedge(V_{1})^{*}
\right)
\subset
\mathbb{R}^{4|4}$ be a light ray. By definition, its canonical embedding $\iota_{SV}:SV\longrightarrow\mathbb{R}^{4|4}$ satisfies
\[
\mathbf{Q}_{\eta}\circ\iota_{SV}=0.
\] For every $M\in O(1,3)$, the morphism $\psi_{M}:\mathbb{R}^{4|4}\longrightarrow\mathbb{R}^{4|4}$ is a global superlinear $\mathbf{Q}_{\eta}$-isometry. Therefore, $\mathbf{Q}_{\eta}\circ\psi_{M}
=
\mathbf{Q}_{\eta},$ and hence
\[
\mathbf{Q}_{\eta}\circ\psi_{M}\circ\iota_{SV}
=
\mathbf{Q}_{\eta}\circ\iota_{SV}
=
0.
\]
Consequently, $\psi_{M}(SV)=(MV_{0},\mathcal{C}_{MV_{0}}^{\infty}\otimes\bigwedge(MV_{1})^{*})$ is again a light ray. Thus, the global
action of $O(1,3)$ preserves the family of light rays and, therefore,
 preserves the global causal structure of \(\mathbb{M}^{4|4}\).
\\

The punctured null supercone is the split supermanifold
\[
\mathcal{N}_{\mathbf{Q}_{\eta}}^{\times}
=
\left(
N_{\mathbf{Q}_{\eta}}^{\times},
\bigwedge
\mathcal{T}_{N_{\mathbf{Q}_{\eta}}^{\times}}^{*}
\right).
\]
Therefore, applying Remark~\ref{tansup}, for every
\(p\in N_{\mathbf{Q}_{\eta}}^{\times}\) its tangent superspace is
given by
\[
T_{p}\mathcal{N}_{\mathbf{Q}_{\eta}}^{\times}
=
T_{p}N_{\mathbf{Q}_{\eta}}^{\times}
\oplus
\Pi T_{p}N_{\mathbf{Q}_{\eta}}^{\times}.
\] The fundamental vector superfields of the action \((\psi,\rho)\) are
the vector superfields
\[
\rho(Q_{0}+\Pi Q_{1})
=
V_{Q_{0}}+V_{Q_{1}},
\qquad
Q_{0},Q_{1}\in\mathfrak{o}(1,3).
\]
We claim that they are tangent to
\(\mathcal{N}_{\mathbf{Q}_{\eta}}^{\times}\). Indeed, the reduced null cone is
\[
N_{\mathbf{Q}_{\eta}}^{\times}
=
\left\{
p\in\mathbb{R}^{4}-\{0\}
\;\middle|\;
\eta_{\mathrm{red}}(p,p)=0
\right\}.
\]
Consequently, $T_{p}N_{\mathbf{Q}_{\eta}}^{\times}
=
\left\{
v\in\mathbb{R}^{4}
\;\middle|\;
\eta_{\mathrm{red}}(p,v)=0
\right\}.$ For every \(Q\in\mathfrak{o}(1,3)\), the defining relation $Q^{\top}\mathbf{L}+\mathbf{L} Q=0$ implies $(Qp)^{\top}\mathbf{L}p+p^{\top}\mathbf{L}Qp=0.$ Since \(\mathbf{L}\) is symmetric, $$(Qp)^{\top}\mathbf{L}p=p^{\top}\mathbf{L}Qp,$$ and hence 
$2p^{\top}\mathbf{L}Qp=0.$ Therefore, $p^{\top}\mathbf{L}Qp=0,$
which shows that $Qp\in T_{p}N_{\mathbf{Q}_{\eta}}^{\times}.$ Applying this observation to both \(Q_{0}\) and \(Q_{1}\), we obtain
\[
Q_{0}p\in T_{p}N_{\mathbf{Q}_{\eta}}^{\times},
\qquad
Q_{1}p\in T_{p}N_{\mathbf{Q}_{\eta}}^{\times}.
\]
Thus by Remark \ref{lintanvec},
\[
\rho(Q_{0}+\Pi Q_{1})_{p}
=
Q_{0}p+\Pi Q_{1}p
\in
T_{p}N_{\mathbf{Q}_{\eta}}^{\times}
\oplus
\Pi T_{p}N_{\mathbf{Q}_{\eta}}^{\times}
=
T_{p}\mathcal{N}_{\mathbf{Q}_{\eta}}^{\times}.
\]
Hence, the infinitesimal isometries are tangent to the null supercone
and therefore preserve the causal structure of
\(\mathbb{M}^{4|4}\).

\subsection{Action of
$(O(1,3),\mathfrak{o}(\mathbf{Q}_{\eta}),\mathrm{Ad}_{O(1,3)}\oplus \ \sigma_{-})$
on $\mathbb{M}^{4|4}$}

The exotic structure presents an important obstruction to defining an
action by both global and infinitesimal superlinear isometries.

\begin{Thm}
Let $\bigl(
O(1,3),
\mathfrak{o}(\mathbf{Q}_{\eta}),
\operatorname{Ad}_{O(1,3)}\oplus\sigma_{-}
\bigr)$ be the exotic SHCP structure. Suppose that \((\psi,\rho)\) is an
action of this SHCP on \(\mathbb{M}^{4|4}\) such that, for every Lorentz transformation 
\(M\in O(1,3)\), the morphism $\psi_{M}:
\mathbb{M}^{4|4}
\longrightarrow
\mathbb{M}^{4|4}$ is the superlinear isometry induced by \(M\). If the image of \(\rho\)
consists entirely of linear infinitesimal isometries, then
\[
\left.\rho\right|_{\Pi\mathfrak{o}(1,3)}
=
0.
\]
\end{Thm}

\begin{proof}
By the definition of an SHCP action, the pair $(\psi,\rho)$ must
satisfy
\[
\rho\bigl(\mathrm{Ad}_{O(1,3)}(M)(P_{0})\oplus\sigma_{-}(M)(\Pi P_{1})\bigr)
=
\psi_{M^{-1}}^{*}
\circ\rho(P_{0}+\Pi P_{1})\circ
\psi_{M}^{*}
\]
for every $M\in O(1,3)$ and
$P_{0}+\Pi P_{1}\in\mathfrak{o}(\mathbf{Q}_{\eta})$. Consider the central element $\mathbf{PT}=-\mathbbm{1}_{4}.$ Since $\psi_{\mathbf{PT}}$ is the superlinear isometry extending the action of
$\mathbf{PT}$ on $\mathbb{R}^{4}$, it acts in canonical coordinates as
\[
\psi_{\mathbf{PT}}^{*}(\boldsymbol{X})
=
-\boldsymbol{X},
\qquad
\psi_{\mathbf{PT}}^{*}(\boldsymbol{\Theta})
=
-\boldsymbol{\Theta}.
\]
Moreover, $(\mathbf{PT})^{-1}=\mathbf{PT},$ and hence $\psi_{(\mathbf{PT})^{-1}}^{*}
=
\psi_{\mathbf{PT}}^{*}.$ Let $\Pi Q_{1}
\in
\mathfrak{o}(\mathbf{Q}_{\eta}).$ By hypothesis, $\rho(\Pi Q_{1})$ is an odd linear infinitesimal
isometry, so we have 
\[
\rho(\Pi Q_{1})(\boldsymbol{X})=0,
\qquad
\rho(\Pi Q_{1})(\boldsymbol{\Theta})
=
\widetilde{Q_{1}}\boldsymbol{X}.
\]
Then $\begin{aligned}
\bigl(
\psi_{\mathbf{PT}}^{*}
\circ\rho(\Pi Q_{1})
\circ\psi_{\mathbf{PT}}^{*}
\bigr)(\boldsymbol{X})
&=0,
\end{aligned}$ whereas
\[
\bigl(
\psi_{\mathbf{PT}}^{*}\circ\rho(\Pi Q_{1})
\circ\psi_{\mathbf{PT}}^{*}
\bigr)(\boldsymbol{\Theta})
=
\psi_{\mathbf{PT}}^{*}
\left(\rho(\Pi Q_{1})(-\boldsymbol{\Theta})\right)
=
\psi_{\mathbf{PT}}^{*}(-\widetilde{Q_{1}}\boldsymbol{X})
=
\widetilde{Q_{1}}\boldsymbol{X}.
\] Therefore, $\psi_{\mathbf{PT}}^{*}
\circ\rho(\Pi Q_{1})
\circ\psi_{\mathbf{PT}}^{*}
=
\rho(\Pi Q_{1}).$ On the other hand, the exotic representation satisfies $\sigma_{-}(\mathbf{PT})
=
-\mathrm{id}_{\Pi \mathfrak{o}(1,3)}.$ Hence, the compatibility condition evaluated at $\mathbf{PT}$ gives \[
-\rho(\Pi Q_{1})
=
\rho(-\Pi Q_{1})
=
\rho\bigl(\sigma_{-}(\mathbf{PT})(\Pi Q_{1})\bigr)
=
\psi_{\mathbf{PT}}^{*}\circ\rho(\Pi Q_{1})\circ\psi_{\mathbf{PT}}^{*}
=
\rho(\Pi Q_{1}).
\] Thus, $2\rho(\Pi Q_{1})=0,$ and therefore $\rho( \Pi Q_{1})=0$ for every
$\Pi Q_{1}\in\Pi\mathfrak{o}(1,3)$. Consequently, $\rho\big|_{\Pi\mathfrak{o}(1,3)}
=
0.$
\end{proof}

Hence, any action of the exotic SHCP by global and infinitesimal
superlinear isometries necessarily has trivial odd infinitesimal
action. In particular, the exotic structure cannot act faithfully in
this manner. This considerably restricts its supergeometric content,
since nontrivial odd infinitesimal symmetries are one of the features
that distinguish a genuinely supergeometric model from an ordinary
geometric one.

Although the exotic SHCP cannot be realized on
\(\mathbb{M}^{4|4}\) by global and infinitesimal superlinear isometries
with a nontrivial odd infinitesimal action, the preceding action can be
modified so that, while no longer acting by superlinear isometries, it
still preserves the global causal structure of
\(\mathbb{M}^{4|4}\).

\subsection{Causal Action of the Exotic SHCP}

Let $\tau:
O(1,3)
\longrightarrow
\{1,-1\}$ be the time-orientation character, defined by
\[
\tau(M)
=
\begin{cases}
\ 1,
&
M\in SO^{+}(1,3)\cup \mathbf{P}SO^{+}(1,3),
\\[2pt]
-1,
&
M\in \mathbf{T}SO^{+}(1,3)\cup \mathbf{PT}SO^{+}(1,3).
\end{cases}
\]
Thus, $\tau$ is a group homomorphism. We define a pair $(\psi_{-},\rho)$ as follows. First, let
\[
\psi_{-}:
\bigl(O(1,3),\mathcal{C}^{\infty}_{O(1,3)}\bigr)
\times
\mathbb{M}^{4|4}
\longrightarrow
\mathbb{M}^{4|4}
\]
be the action given in canonical coordinates by
\[
\psi_{-}^{*}(\boldsymbol{X})
=
\mathbf{A}|_{O(1,3)}\boldsymbol{X},
\qquad
\psi_{-}^{*}(\boldsymbol{\Theta})
=
\tau\,\mathbf{A}|_{O(1,3)}\boldsymbol{\Theta},
\]
where $\mathbf{A}|_{O(1,3)}$ is the coordinate matrix on $O(1,3)$. For every $M\in O(1,3)$,
\[
(\psi_{-})_{M}^{*}(\boldsymbol{X})
=
M\boldsymbol{X},
\qquad
(\psi_{-})_{M}^{*}(\boldsymbol{\Theta})
=
\tau(M)M\boldsymbol{\Theta}.
\] Second, define $\rho:
\mathfrak{o}(\mathbf{Q}_{\eta})
\longrightarrow
\mathrm{Der}(\mathcal{R}^{4|4})$ by $$\rho(P_{0}+\Pi P_{1})=V_{P_{0}}+V_{P_{1}}=\begin{pmatrix}
    P_{0}&0\\
    0&P_{0}
\end{pmatrix}+\begin{pmatrix}
    0&0\\
    P_{1}&0
\end{pmatrix}.$$ We can easily verify that $\rho$ is a Lie superalgebra antimorphism. We now verify the compatibility conditions for an SHCP action. First,
let \(P_{0}\in\mathfrak{o}(1,3)\). Since the character \(\tau\) is
identically equal to \(1\) on the identity component
\(SO^{+}(1,3)\), for every \(t\in\mathbb{R}\) we have $\tau\bigl(\exp(tP_{0})\bigr)=1.$ Consequently, \[
\begin{aligned}
\left(
(P_{0}\otimes\mathrm{id}_{\mathcal{R}^{4|4}})
\circ\psi_{-}^{*}
\right)
\begin{pmatrix}
\boldsymbol{X}\\
\boldsymbol{\Theta}
\end{pmatrix}
&=
\left.\frac{d}{dt}\right|_{t=0}
\begin{pmatrix}
\exp(tP_{0})\boldsymbol{X}\\
\tau(\exp(tP_{0}))\exp(tP_{0})\boldsymbol{\Theta}
\end{pmatrix}
\\
&=
\begin{pmatrix}
P_{0}\boldsymbol{X}\\
P_{0}\boldsymbol{\Theta}
\end{pmatrix}
=
\rho(P_{0})
\begin{pmatrix}
\boldsymbol{X}\\
\boldsymbol{\Theta}
\end{pmatrix}.
\end{aligned}
\]
Thus, $\rho(P_{0})
=(P_{0}\otimes\mathrm{id}_{\mathcal{R}^{4|4}})
\circ\psi_{-}^{*}
.$ We now verify the equivariance condition. For \(M\in O(1,3)\), set
\[
S_{M}
=
\begin{pmatrix}
M&0\\
0&\tau(M)M
\end{pmatrix}.
\]
Then
\[
(\psi_{-})_{M}^{*}
\begin{pmatrix}
\boldsymbol{X}\\
\boldsymbol{\Theta}
\end{pmatrix}
=
S_{M}
\begin{pmatrix}
\boldsymbol{X}\\
\boldsymbol{\Theta}
\end{pmatrix}.
\]
For \(P_{0},P_{1}\in\mathfrak{o}(1,3)\), conjugation by \(S_M\)
gives 
\[
\begin{array}{ll}
&
\left(
(\psi_{-})_{M^{-1}}^{*}
\circ
\rho(P_{0}+\Pi P_{1})
\circ
(\psi_{-})_{M}^{*}
\right)
\begin{pmatrix}
\boldsymbol{X}\\
\boldsymbol{\Theta}
\end{pmatrix}
\\[4mm]
&\qquad=
S_{M}
\left[
\begin{pmatrix}
P_{0}&0\\
0&P_{0}
\end{pmatrix}
+
\begin{pmatrix}
0&0\\
P_{1}&0
\end{pmatrix}
\right]
S_{M}^{-1}
\begin{pmatrix}
\boldsymbol{X}\\
\boldsymbol{\Theta}
\end{pmatrix}
\\[5mm]
&\qquad=
\left[
\begin{pmatrix}
MP_{0}M^{-1}&0\\
0&MP_{0}M^{-1}
\end{pmatrix}
+
\begin{pmatrix}
0&0\\
\tau(M)MP_{1}M^{-1}&0
\end{pmatrix}
\right]
\begin{pmatrix}
\boldsymbol{X}\\
\boldsymbol{\Theta}
\end{pmatrix}
\\[5mm]
&\qquad=
\rho\left(
MP_{0}M^{-1}
+
\Pi\bigl(\tau(M)MP_{1}M^{-1}\bigr)
\right)
\begin{pmatrix}
\boldsymbol{X}\\
\boldsymbol{\Theta}
\end{pmatrix}.
\end{array}
\]
Since the exotic representation is given by $\sigma_{-}(M)(\Pi P_{1})
=
\tau(M)\Pi\bigl(MP_{1}M^{-1}\bigr),$ we conclude that
\[
(\psi_{-})_{M^{-1}}^{*}
\circ
\rho(P_{0}+\Pi P_{1})
\circ
(\psi_{-})_{M}^{*}
=
\rho\left(
\bigl(
\operatorname{Ad}_{O(1,3)}(M)
\oplus\sigma_{-}(M)
\bigr)
(P_{0}+\Pi P_{1})
\right).
\]
Therefore, the pair \((\psi_{-},\rho)\) defines an action of the exotic
SHCP
\[
\left(
O(1,3),
\mathfrak{o}(\mathbf{Q}_{\eta}),
\operatorname{Ad}_{O(1,3)}\oplus \ \sigma_{-}
\right)
\]
on \(\mathbb{M}^{4|4}\).
\\

Let $SV
=
\left(
V_{0},
\mathcal{C}_{V_{0}}^{\infty}
\otimes
\bigwedge(V_{1})^{*}
\right)
\subset\mathbb{R}^{4|4}$ be a light ray. By definition, its canonical embedding $\iota_{SV}:SV\longrightarrow\mathbb{R}^{4|4}$ satisfies $\mathbf{Q}_{\eta}\circ\iota_{SV}=0.$ Although the morphisms
\[
(\psi_{-})_{M}:\mathbb{R}^{4|4}\longrightarrow\mathbb{R}^{4|4}
\]
are not necessarily global superlinear isometries of
$\mathbf{Q}_{\eta}$, they preserve its zero locus. Indeed,\[
\begin{aligned}
\bigl(
\mathbf{Q}_{\eta}\circ(\psi_{-})_{M}\circ\iota_{SV}
\bigr)^{*}(x)
&=
\iota_{SV}^{*}\left(
(\psi_{-})_{M}^{*}\bigl(\mathbf{Q}_{\eta}^{*}(x)\bigr)
\right)
=
\iota_{SV}^{*}\left(
\boldsymbol{X}^{\top}M^{\top}\mathbf{L}M\boldsymbol{X}
\right)
\\
&=
\iota_{SV}^{*}\left(
\boldsymbol{X}^{\top}\mathbf{L}\boldsymbol{X}
\right)
=
0.
\end{aligned}
\] Similarly, \[
\begin{aligned}
\bigl(
\mathbf{Q}_{\eta}\circ(\psi_{-})_{M}\circ\iota_{SV}
\bigr)^{*}(\theta)
&=
\iota_{SV}^{*}\left(
(\psi_{-})_{M}^{*}\bigl(\mathbf{Q}_{\eta}^{*}(\theta)\bigr)
\right)
=
2\tau(M)\,
\iota_{SV}^{*}\left(
\boldsymbol{X}^{\top}M^{\top}\mathbf{L}M\boldsymbol{\Theta}
\right)
\\
&=
2\tau(M)\,
\iota_{SV}^{*}\left(
\boldsymbol{X}^{\top}\mathbf{L}\boldsymbol{\Theta}
\right)
=
0.
\end{aligned}
\]
Therefore, $\mathbf{Q}_{\eta}
\circ
(\psi_{-})_{M}
\circ
\iota_{SV}
=
0,$ and hence $(\psi_{-})_{M}(SV)$ is again a light ray. Thus, the global
action of $O(1,3)$ preserves the family of light rays and consequently
the causal structure of $\mathbb{M}^{4|4}$. 
\\

For the action $(\psi_{-},\rho)$, the fundamental vector
superfields determined by $\rho$ are the same as those associated
with the natural structure. Consequently, at the infinitesimal level,
these vector superfields are tangent to the null supercone. Moreover,
since they are infinitesimal isometries of
$\mathbb{M}^{4|4}$, their restrictions preserve
the null supercone and its induced causal structure.

Notice also that the reduced actions
\[
\psi_{\mathrm{red}}:
O(1,3)\times\mathbb{R}^{4}
\longrightarrow
\mathbb{R}^{4}
\ \
\text{and} \
\
(\psi_{-})_{\mathrm{red}}:
O(1,3)\times\mathbb{R}^{4}
\longrightarrow
\mathbb{R}^{4}
\]
both coincide with the classical action of the Lorentz group:
\[
\psi_{\mathrm{red}}(M,p)
=
(\psi_{-})_{\mathrm{red}}(M,p)
=
Mp.
\]
Thus, the natural and exotic SHCP structures are indistinguishable
at the reduced and infinitesimal geometric levels; their difference
appears only in the global action on the odd coordinates over the
time-reversing connected components of \(O(1,3)\).

\appendix

\section{The Automorphism Group
\texorpdfstring{$\mathrm{Aut}\bigl(\mathfrak{o}(\mathbf{Q}_{\eta})\bigr)$}
{Aut(o(Q eta))}}
\label{autsuplor}

We now describe the automorphism group $\mathrm{Aut}\bigl(\mathfrak{o}(\mathbf{Q}_{\eta})\bigr).$ Recall that the Lie superalgebra
\(\mathfrak{o}(\mathbf{Q}_{\eta})\) is characterized by the triple $\bigl(
\mathfrak{o}(1,3),
\operatorname{ad}^{\Pi},
0
\bigr).$ Its underlying vector superspace is
\[
\mathfrak{o}(\mathbf{Q}_{\eta})
=
\mathfrak{o}(1,3)
\oplus
\Pi\mathfrak{o}(1,3),
\]
and its Lie superbracket is given by
\[
\llbracket
P_{0}+\Pi P_{1},
Q_{0}+\Pi Q_{1}
\rrbracket
=
[P_{0},Q_{0}]
+
\Pi[P_{0},Q_{1}]
-
\Pi[Q_{0},P_{1}]
\]
for every $P_{0}+\Pi P_{1},
Q_{0}+\Pi Q_{1}
\in
\mathfrak{o}(\mathbf{Q}_{\eta}).$ Let $F
\in
\mathrm{Aut}\bigl(\mathfrak{o}(\mathbf{Q}_{\eta})\bigr).$ Since \(F\) preserves parity, there exist
\[
\varphi_{0}
\in
\mathrm{Aut}\bigl(\mathfrak{o}(1,3)\bigr),
\qquad
\varphi_{1}
\in
\mathrm{GL}\bigl(\mathfrak{o}(1,3)\bigr)
\]
such that $F(P_{0}+\Pi P_{1})
=
\varphi_{0}(P_{0})
+
\Pi\varphi_{1}(P_{1}).$ The compatibility of \(F\) with the Lie superbracket implies that, for
every \(P_{0},Q_{1}\in\mathfrak{o}(1,3)\), \[
F\bigl(\llbracket P_{0},\Pi Q_{1}\rrbracket\bigr)
=
F\bigl(\Pi[P_{0},Q_{1}]\bigr)
=
\Pi\varphi_{1}\bigl([P_{0},Q_{1}]\bigr).
\] On the other hand, \[
F\bigl(\llbracket P_{0},\Pi Q_{1}\rrbracket\bigr)
=
\llbracket F(P_{0}),F(\Pi Q_{1})\rrbracket
=
\llbracket\varphi_{0}(P_{0}),\Pi\varphi_{1}(Q_{1})\rrbracket
=
\Pi\bigl[\varphi_{0}(P_{0}),\varphi_{1}(Q_{1})\bigr].
\] Consequently,
\begin{equation}\label{autcompatibility}
\varphi_{1}\bigl([P_{0},Q_{1}]\bigr)
=
\bigl[
\varphi_{0}(P_{0}),
\varphi_{1}(Q_{1})
\bigr].
\end{equation} Define $T
:=
\varphi_{1}\circ\varphi_{0}^{-1}.$ Since \(\varphi_{0}\) is an automorphism of
\(\mathfrak{o}(1,3)\), equation \eqref{autcompatibility} yields \[
\begin{aligned}
T\bigl([P_{0},Q_{1}]\bigr)
&=
\bigl(\varphi_{1}\circ\varphi_{0}^{-1}\bigr)
\bigl([P_{0},Q_{1}]\bigr)
=
\varphi_{1}\bigl(
[\varphi_{0}^{-1}(P_{0}),\varphi_{0}^{-1}(Q_{1})]
\bigr)
\\
&=
\bigl[P_{0},
(\varphi_{1}\circ\varphi_{0}^{-1})(Q_{1})\bigr]
=
[P_{0},T(Q_{1})].
\end{aligned}
\] Therefore, $T\circ\operatorname{ad}(P_{0})
=
\operatorname{ad}(P_{0})\circ T$ for every \(P_{0}\in\mathfrak{o}(1,3)\). Thus, \(T\) is an invertible
operator belonging to the commutant of the adjoint representation:
\[
\mathrm{Comm}(\operatorname{ad})
:=
\left\{
T\in\mathrm{GL}\bigl(\mathfrak{o}(1,3)\bigr)
\;\middle|\;
T\circ\operatorname{ad}(P_{0})
=
\operatorname{ad}(P_{0})\circ T
\text{ for every }
P_{0}\in\mathfrak{o}(1,3)
\right\}.
\]

Conversely, if $\varphi_{0}
\in
\mathrm{Aut}\bigl(\mathfrak{o}(1,3)\bigr)
 \ \text{and} \ 
T\in\mathrm{Comm}(\operatorname{ad}),$
then the parity-preserving linear map
\[
F_{\varphi_{0},T}
\bigl(P_{0}+\Pi P_{1}\bigr)
:=
\varphi_{0}(P_{0})
+
\Pi\Bigl(
T\bigl(\varphi_{0}(P_{1})\bigr)
\Bigr)
\]
is an automorphism of
\(\mathfrak{o}(\mathbf{Q}_{\eta})\). Hence, the determination of
\(\mathrm{Aut}\bigl(\mathfrak{o}(\mathbf{Q}_{\eta})\bigr)\) reduces to
the computation of the commutant
\(\mathrm{Comm}(\operatorname{ad})\).

\subsection{The Commutan $\mathrm{Comm(ad)}$}

To determine
\(\mathrm{Comm}(\operatorname{ad})\), we use the canonical
identification between the second exterior power of a vector space
equipped with a nondegenerate quadratic form and its orthogonal Lie
algebra; see
\cite[Chapter~2, Proposition~2.12]{Meinrenken}. In the present
Lorentzian setting, consider the linear map
\[
\Phi:
\bigwedge^{2}\mathbb{R}^{4}
\longrightarrow
\mathfrak{gl}(4,\mathbb{R}),
\]
defined on decomposable bivectors by
\[
\Phi(u\wedge v)(w)
=
\eta_{\mathrm{red}}(v,w)u
-
\eta_{\mathrm{red}}(u,w)v,
\qquad
u,v,w\in\mathbb{R}^{4},
\]
and extended linearly to
\(\bigwedge^{2}\mathbb{R}^{4}\). Since the right-hand side is bilinear
and antisymmetric in \(u\) and \(v\), this prescription defines a
well-defined linear map \(\Phi\). For every \(u,v,w,z\in\mathbb{R}^{4}\), we have
\[
\eta_{\mathrm{red}}
\bigl(
\Phi(u\wedge v)(w),z
\bigr)
=
\eta_{\mathrm{red}}(v,w)\eta_{\mathrm{red}}(u,z)
-
\eta_{\mathrm{red}}(u,w)\eta_{\mathrm{red}}(v,z),
\]
whereas
\[
\eta_{\mathrm{red}}
\bigl(
w,\Phi(u\wedge v)(z)
\bigr)
=
\eta_{\mathrm{red}}(v,z)\eta_{\mathrm{red}}(w,u)
-
\eta_{\mathrm{red}}(u,z)\eta_{\mathrm{red}}(w,v).
\]
Since \(\eta_{\mathrm{red}}\) is symmetric, these expressions satisfy
\[
\eta_{\mathrm{red}}
\bigl(
\Phi(u\wedge v)(w),z
\bigr)
+
\eta_{\mathrm{red}}
\bigl(
w,\Phi(u\wedge v)(z)
\bigr)
=
0.
\]
Equivalently, in matrix notation,
\[
\Phi(u\wedge v)^{\top}\mathbf{L}
+
\mathbf{L}\Phi(u\wedge v)
=
0.
\] Therefore, $\Phi(u\wedge v)
\in
\mathfrak{o}(1,3),$ and hence \(\Phi\) restricts to a linear map
\[
\Phi:
\bigwedge^{2}\mathbb{R}^{4}
\longrightarrow
\mathfrak{o}(1,3).
\] Every element \(M\in O(1,3)\) induces, for each
\(k\in\{0,1,2,3,4\}\), a linear transformation
\[
\widehat{M}:
\bigwedge^{k}\mathbb{R}^{4}
\longrightarrow
\bigwedge^{k}\mathbb{R}^{4},
\]
defined on decomposable \(k\)-vectors by
\[
\widehat{M}
\bigl(
u_{1}\wedge\cdots\wedge u_{k}
\bigr)
=
Mu_{1}\wedge\cdots\wedge Mu_{k},
\]
and extended linearly to
\(\bigwedge^{k}\mathbb{R}^{4}\). In particular, for \(k=2\),
\[
\widehat{M}(u\wedge v)
=
(Mu)\wedge(Mv).
\]
With this notation, we have the following proposition.

\begin{Prop}
The linear map $\Phi:
\bigwedge^{2}\mathbb{R}^{4}
\longrightarrow
\mathfrak{o}(1,3),$ defined on decomposable bivectors by
\[
\Phi(u\wedge v)(w)
=
\eta_{\mathrm{red}}(v,w)u
-
\eta_{\mathrm{red}}(u,w)v,
\qquad
u,v,w\in\mathbb{R}^{4},
\]
is a vector space isomorphism. Moreover, \(\Phi\) is
\(O(1,3)\)-equivariant; that is,
\[
\Phi\bigl(\widehat{M}(\omega)\bigr)
=
\operatorname{Ad}_{O(1,3)}(M)
\bigl(\Phi(\omega)\bigr)
\]
for every \(M\in O(1,3)\) and
\(\omega\in\bigwedge^{2}\mathbb{R}^{4}\).
\end{Prop}

\begin{proof}
We have a linear map $\Phi:
\bigwedge^{2}\mathbb{R}^{4}
\longrightarrow
\mathfrak{o}(1,3).$ Let
\(\{e_{0},e_{1},e_{2},e_{3}\}\) be the canonical basis of
\(\mathbb{R}^{4}\). A direct computation, using the nondegeneracy of
\(\eta_{\mathrm{red}}\), shows that the six endomorphisms
\[
\Phi(e_{\mu}\wedge e_{\nu}),
\qquad
0\leq\mu<\nu\leq3,
\]
are linearly independent. Hence, \(\Phi\) is injective. Moreover,
\[
\dim\bigl(\bigwedge^{2}\mathbb{R}^{4}\bigr)
=
6
=
\dim\mathfrak{o}(1,3).
\]
It follows that \(\Phi\) is a vector space isomorphism. It remains to prove that \(\Phi\) is \(O(1,3)\)-equivariant. Let
\(M\in O(1,3)\) and \(u,v,w\in\mathbb{R}^{4}\). Since \(M\)
preserves the Lorentzian bilinear form, $\eta_{\mathrm{red}}(Mu,Mv)
=
\eta_{\mathrm{red}}(u,v),$ and therefore $$\eta_{\mathrm{red}}(Mv,w)
=
\eta_{\mathrm{red}}(v,M^{-1}w).$$ Thus,\[
\begin{aligned}
\Phi\bigl(\widehat{M}(u\wedge v)\bigr)(w)
&=
\Phi(Mu\wedge Mv)(w)
=
\eta_{\mathrm{red}}(Mv,w)Mu-\eta_{\mathrm{red}}(Mu,w)Mv\\
&=
M\left(
\eta_{\mathrm{red}}(v,M^{-1}w)u
-
\eta_{\mathrm{red}}(u,M^{-1}w)v
\right)
=
M\Phi(u\wedge v)(M^{-1}w)\\
&=
\left(
M\Phi(u\wedge v)M^{-1}
\right)(w).
\end{aligned}
\] Consequently, $\Phi\bigl(\widehat{M}(u\wedge v)\bigr)
=
M\Phi(u\wedge v)M^{-1}.$ Since decomposable bivectors span
\(\bigwedge^{2}\mathbb{R}^{4}\), linearity gives
\[
\Phi\bigl(\widehat{M}(\omega)\bigr)
=
M\Phi(\omega)M^{-1}
=
\operatorname{Ad}_{O(1,3)}(M)
\bigl(\Phi(\omega)\bigr)
\]
for every
\(\omega\in\bigwedge^{2}\mathbb{R}^{4}\). Equivalently, $\Phi\circ\widehat{M}
=
\operatorname{Ad}_{O(1,3)}(M)\circ\Phi.$ Therefore, \(\Phi\) is an \(O(1,3)\)-equivariant vector space
isomorphism.
\end{proof}

To complete the description of $\mathrm{Comm}(\mathrm{ad})$, it is necessary to introduce an important operator in differential geometry and physics (see \cite[Section~4.1, p.~243]{WardWells}): the Hodge operator on $\bigwedge^{2}\mathbb{R}^{4}$. Fix the orientation determined by the canonical basis $\{e_{0},e_{1},e_{2},e_{3}\}$ of $\mathbb{R}^{4}$, and let $\Omega
=
e_{0}\wedge e_{1}\wedge e_{2}\wedge e_{3}$. The Lorentzian metric
$\eta_{\mathrm{red}}$ induces a bilinear form on
$\bigwedge^{2}\mathbb{R}^{4}$ given by
\[
\left\langle
u_{1}\wedge u_{2},
v_{1}\wedge v_{2}
\right\rangle_{2}
=
\det
\begin{pmatrix}
\eta_{\mathrm{red}}(u_{1},v_{1})
&
\eta_{\mathrm{red}}(u_{1},v_{2})
\\[2pt]
\eta_{\mathrm{red}}(u_{2},v_{1})
&
\eta_{\mathrm{red}}(u_{2},v_{2})
\end{pmatrix}.
\]
Using the isomorphism between $\mathbb{R}^{4}$ and its dual induced by
$\eta_{\mathrm{red}}$, we define the Hodge operator
\[
\star:
\bigwedge^{2}\mathbb{R}^{4}
\longrightarrow
\bigwedge^{2}\mathbb{R}^{4}
\] by the identity \begin{equation}\label{hodge}
\alpha\wedge\star\beta
=
\langle\alpha,\beta\rangle_{2}
\,\Omega    
\end{equation} for every
$\alpha,\beta\in\bigwedge^{2}\mathbb{R}^{4}$. With respect to the canonical oriented basis, the Hodge operator acts as
\[
\begin{gathered}
\star(e_{0}\wedge e_{1})=-e_{2}\wedge e_{3},
\qquad
\star(e_{0}\wedge e_{2})=-e_{3}\wedge e_{1},
\qquad
\star(e_{0}\wedge e_{3})=-e_{1}\wedge e_{2},\\
\star(e_{2}\wedge e_{3})=e_{0}\wedge e_{1},
\qquad
\star(e_{3}\wedge e_{1})=e_{0}\wedge e_{2},
\qquad
\star(e_{1}\wedge e_{2})=e_{0}\wedge e_{3}.
\end{gathered}
\] Consequently, $\star^{2}=\star\circ\star
=
-\mathrm{id}_{\bigwedge^{2}\mathbb{R}^{4}}.$ Thus, the Hodge operator defines a complex structure on the six-dimensional
real vector space $\bigwedge^{2}\mathbb{R}^{4}$.

\begin{Lema}\label{comancom}
For every \(M\in O(1,3)\), the Hodge operator satisfies
\[
\star\circ\widehat{M}
=
\det(M)\,\widehat{M}\circ\star
\]
on \(\bigwedge^{2}\mathbb{R}^{4}\). Consequently, $\star\circ\widehat{M}
=
\widehat{M}\circ\star$ whenever \(\det(M)=1\), whereas
\[
\star\circ\widehat{M}
=
-\widehat{M}\circ\star
\]
whenever \(\det(M)=-1\).
\end{Lema}

\begin{proof}
Every \(M\in O(1,3)\) preserves the Lorentzian metric. For
all \(\alpha,\beta\in\bigwedge^{2}\mathbb{R}^{4}\),
\[
\left\langle
\widehat{M}\alpha,
\widehat{M}\beta
\right\rangle_{2}
=
\left\langle
\alpha,\beta
\right\rangle_{2}.
\]
Indeed, for decomposable bivectors,
\[
\begin{aligned}
\left\langle
\widehat{M}(u_{1}\wedge u_{2}),
\widehat{M}(v_{1}\wedge v_{2})
\right\rangle_{2}
&=
\det
\begin{pmatrix}
\eta_{\mathrm{red}}(Mu_{1},Mv_{1})
&
\eta_{\mathrm{red}}(Mu_{1},Mv_{2})
\\
\eta_{\mathrm{red}}(Mu_{2},Mv_{1})
&
\eta_{\mathrm{red}}(Mu_{2},Mv_{2})
\end{pmatrix}
\\
&=
\det
\begin{pmatrix}
\eta_{\mathrm{red}}(u_{1},v_{1})
&
\eta_{\mathrm{red}}(u_{1},v_{2})
\\
\eta_{\mathrm{red}}(u_{2},v_{1})
&
\eta_{\mathrm{red}}(u_{2},v_{2})
\end{pmatrix}
\\
&=
\left\langle
u_{1}\wedge u_{2},
v_{1}\wedge v_{2}
\right\rangle_{2},
\end{aligned}
\]
and the general identity follows by linearity. The action induced by \(M\) on the top exterior power satisfies $\widehat{M}(\Omega)
=
\det(M)\,\Omega.$ Applying \(\widehat{M}\) to the identity characterizing the Hodge
operator in \eqref{hodge}, and using the invariance of the induced
bilinear form, we obtain \[
\begin{aligned}
\widehat{M}\alpha\wedge\widehat{M}(\star\beta)
&=
\widehat{M}(\alpha\wedge\star\beta)
=
\left\langle\alpha,\beta\right\rangle_{\wedge^{2}}
\widehat{M}(\Omega)\\
&=
\det(M)
\left\langle\widehat{M}\alpha,\widehat{M}\beta\right\rangle_{\wedge^{2}}
\Omega
=
\widehat{M}\alpha\wedge
\det(M)\,\star\bigl(\widehat{M}\beta\bigr).
\end{aligned}
\] Since this equality holds for every
\(\alpha\in\bigwedge^{2}\mathbb{R}^{4}\), the nondegeneracy of the
exterior pairing implies $\widehat{M}(\star\beta)
=
\det(M)\,
\star\bigl(\widehat{M}\beta\bigr).$ Thus, $\widehat{M}\circ\star
=
\det(M)\,\star\circ\widehat{M}.$ Since \(\det(M)^{2}=1\), this is equivalent to $\star\circ\widehat{M}
=
\det(M)\,\widehat{M}\circ\star.$ The two particular cases follow immediately.
\end{proof}

Through the isomorphism $\Phi:
\bigwedge^{2}\mathbb{R}^{4}
\longrightarrow
\mathfrak{o}(1,3),$ the Hodge operator induces the linear operator \begin{equation}\label{hodges}
\star_{\mathfrak{o}}
:=
\Phi\circ\star\circ\Phi^{-1}
:
\mathfrak{o}(1,3)
\longrightarrow
\mathfrak{o}(1,3).
\end{equation} Since \(\star^{2}=-\mathrm{id}_{\wedge^{2}\mathbb{R}^{4}}\), we have $\star_{\mathfrak{o}}^{2}
=
-\mathrm{id}_{\mathfrak{o}(1,3)}.$ Thus, \(\star_{\mathfrak{o}}\) defines a complex structure on the real
vector space \(\mathfrak{o}(1,3)\). With this notation, we have the
following lemma.

\begin{Lema}
For every $z=a+\mathbf{i}b\in\mathbb{C}^{\times},$ the operator $C_{z}
:=
a\,\mathrm{id}_{\mathfrak{o}(1,3)}
+
b\,\star_{\mathfrak{o}}$ belongs to \(\mathrm{Comm}(\operatorname{ad})\).
\end{Lema}

\begin{proof}
We first show that \(\star_{\mathfrak{o}}\) commutes with the adjoint
representation of \(\mathfrak{o}(1,3)\). For every
\(M\in SO^{+}(1,3)\), the preceding lemma gives $\star\circ\widehat{M}
=
\widehat{M}\circ\star.$ Using the \(O(1,3)\)-equivariance of \(\Phi\), we obtain\[
\begin{aligned}
\star_{\mathfrak{o}}\circ\operatorname{Ad}_{O(1,3)}(M)
&=
\Phi\circ\star\circ\Phi^{-1}\circ\operatorname{Ad}_{O(1,3)}(M)
=
\Phi\circ\star\circ\widehat{M}\circ\Phi^{-1}\\
&=
\Phi\circ\widehat{M}\circ\star\circ\Phi^{-1}
=
\operatorname{Ad}_{O(1,3)}(M)\circ\star_{\mathfrak{o}}.
\end{aligned}
\] Differentiating this identity at the identity element of
\(SO^{+}(1,3)\), we find that
\[
\star_{\mathfrak{o}}\circ\operatorname{ad}(P)
=
\operatorname{ad}(P)\circ\star_{\mathfrak{o}}
\]
for every \(P\in\mathfrak{o}(1,3)\). Consequently, $C_z\circ\operatorname{ad}(P)
=
\operatorname{ad}(P)\circ C_z$ for every \(P\in\mathfrak{o}(1,3)\). It remains to verify that \(C_z\) is invertible. Since
\(\star_{\mathfrak{o}}^{2}=-\mathrm{id}_{\mathfrak{o}(1,3)}\), we
have \[
C_z\circ C_{\overline z}
=
\left(a\,\mathrm{id}+b\,\star_{\mathfrak{o}}\right)
\circ
\left(a\,\mathrm{id}-b\,\star_{\mathfrak{o}}\right)
=
\left(a^{2}+b^{2}\right)\mathrm{id}_{\mathfrak{o}(1,3)}
=
|z|^{2}\mathrm{id}_{\mathfrak{o}(1,3)}.
\] Because \(z\neq0\), it follows that $C_z^{-1}
=
\frac{1}{|z|^{2}}C_{\overline{z}}.$ Therefore, $C_z\in\mathrm{Comm}(\operatorname{ad}).$ 
\end{proof}For the next result, we introduce the complexification of the Lie
algebra \(\mathfrak{o}(1,3)\), given by
\[
\mathfrak{o}(1,3)_{\mathbb{C}}
=
\mathfrak{o}(1,3)\otimes_{\mathbb{R}}\mathbb{C}
=
\left\{
X\in\mathfrak{gl}(4,\mathbb{C})
\;\middle|\;
X^{\top}\mathbf{L}+\mathbf{L}X=0
\right\}.
\]\begin{Lema}
The complex-linear extension of the Hodge operator determines a
decomposition
\[
\mathfrak{o}(1,3)_{\mathbb{C}}
=
\mathfrak{o}(1,3)_{\mathbb{C}}^{+}
\oplus
\mathfrak{o}(1,3)_{\mathbb{C}}^{-},
\]
where $\mathfrak{o}(1,3)_{\mathbb{C}}^{\pm}
=
\left\{
X\in\mathfrak{o}(1,3)_{\mathbb{C}}
\;\middle|\;
\star_{\mathfrak{o}}(X)
=
\pm\mathbf{i}X
\right\}.$ Both eigenspaces are complex Lie ideals isomorphic to
\(\mathfrak{sl}(2,\mathbb{C})\). Consequently,
\[
\mathfrak{o}(1,3)_{\mathbb{C}}
\cong
\mathfrak{sl}(2,\mathbb{C})
\oplus
\mathfrak{sl}(2,\mathbb{C}).
\]
\end{Lema}

\begin{proof}
The Hodge operator extends uniquely by complex linearity to
\[
\star_{\mathfrak{o}}:
\mathfrak{o}(1,3)_{\mathbb{C}}
\longrightarrow
\mathfrak{o}(1,3)_{\mathbb{C}},
\]
by setting $\star_{\mathfrak{o}}(X+\mathbf{i}Y)
=
\star_{\mathfrak{o}}X
+
\mathbf{i}\star_{\mathfrak{o}}Y,
 \ \text{for every} \  
X,Y\in\mathfrak{o}(1,3).$ Since $\star_{\mathfrak{o}}^{2}
=
-\mathrm{id},$ its eigenvalues are \(\mathbf{i}\) and \(-\mathbf{i}\). Let $\{J_{1},J_{2},J_{3},K_{1},K_{2},K_{3}\}$ be the standard basis of \(\mathfrak{o}(1,3)\), chosen so that $\star_{\mathfrak{o}}(J_i)=K_i,
 \ 
\star_{\mathfrak{o}}(K_i)=-J_i.$ Define
\[
E_i^{+}
=
\frac{1}{2}
\left(
J_i-\mathbf{i}K_i
\right),
\qquad
E_i^{-}
=
\frac{1}{2}
\left(
J_i+\mathbf{i}K_i
\right).
\]
Then $\star_{\mathfrak{o}}(E_i^{+})
=
\mathbf{i}E_i^{+},
 \ 
\star_{\mathfrak{o}}(E_i^{-})
=
-\mathbf{i}E_i^{-}.$ Therefore,
\[
\mathfrak{o}(1,3)_{\mathbb{C}}^{+}
=
\operatorname{Span}_{\mathbb{C}}\{E_1^{+},E_2^{+},E_3^{+}\} \ \text{and} \ \mathfrak{o}(1,3)_{\mathbb{C}}^{-}
=
\operatorname{Span}_{\mathbb{C}}\{E_1^{-},E_2^{-},E_3^{-}\}.
\]
Since the eigenvalues are distinct and both eigenspaces have complex
dimension three, we obtain
\[
\mathfrak{o}(1,3)_{\mathbb{C}}
=
\mathfrak{o}(1,3)_{\mathbb{C}}^{+}
\oplus
\mathfrak{o}(1,3)_{\mathbb{C}}^{-}.
\] Using the Lorentz commutation relations, one finds
\[
[E_1^{\pm},E_2^{\pm}]=E_3^{\pm},
\qquad
[E_2^{\pm},E_3^{\pm}]=E_1^{\pm},
\qquad
[E_3^{\pm},E_1^{\pm}]=E_2^{\pm},
\qquad
[E_i^{+},E_j^{-}]=0.
\]
for every \(i,j\in\{1,2,3\}\). Thus,
\(\mathfrak{o}(1,3)_{\mathbb{C}}^{+}\) and
\(\mathfrak{o}(1,3)_{\mathbb{C}}^{-}\) are commuting
three-dimensional complex Lie ideals. Each is isomorphic to \(\mathfrak{sl}(2,\mathbb{C})\). Therefore,
\[
\mathfrak{o}(1,3)_{\mathbb{C}}
\cong
\mathfrak{sl}(2,\mathbb{C})
\oplus
\mathfrak{sl}(2,\mathbb{C}).
\]
\end{proof}
\begin{Thm}
The commutant is 
\[
\mathrm{Comm}(\operatorname{ad})
=
\left\{
a\,\mathrm{id}_{\mathfrak{o}(1,3)}
+
b\,\star_{\mathfrak{o}}
\;\middle|\;
a,b\in\mathbb{R},
\quad
(a,b)\neq(0,0)
\right\}.
\]
In particular, there is a group isomorphism $\mathrm{Comm}(\operatorname{ad})
\cong
\mathbb{C}^{\times}.$
\end{Thm}

\begin{proof}
The preceding results show that every operator of the form $a\,\mathrm{id}_{\mathfrak{o}(1,3)}
+
b\,\star_{\mathfrak{o}}$ commutes with the adjoint representation. It remains to prove that
these are all the elements of the commutant. Let $T\in\mathrm{Comm}(\operatorname{ad}),$ and let
\[
T_{\mathbb{C}}:
\mathfrak{o}(1,3)_{\mathbb{C}}
\longrightarrow
\mathfrak{o}(1,3)_{\mathbb{C}}
\]
be its complex-linear extension. Then \(T_{\mathbb{C}}\) commutes with
the complexified adjoint representation. Recall the decomposition
\[
\mathfrak{o}(1,3)_{\mathbb{C}}
=
\mathfrak{o}(1,3)_{\mathbb{C}}^{+}
\oplus
\mathfrak{o}(1,3)_{\mathbb{C}}^{-},
\]
where the two summands are commuting simple ideals, each isomorphic to
\(\mathfrak{sl}(2,\mathbb{C})\). As modules over
\(\mathfrak{o}(1,3)_{\mathbb{C}}\), the two ideals are irreducible and
nonisomorphic. Indeed,
\(\mathfrak{o}(1,3)_{\mathbb{C}}^{-}\) acts trivially on
\(\mathfrak{o}(1,3)_{\mathbb{C}}^{+}\), while
\(\mathfrak{o}(1,3)_{\mathbb{C}}^{+}\) acts trivially on
\(\mathfrak{o}(1,3)_{\mathbb{C}}^{-}\). Consequently,
\(T_{\mathbb{C}}\) preserves both summands. Schur's lemma
(see \cite[p.~11]{Bump}) therefore implies that there exist
\(\lambda_{+},\lambda_{-}\in\mathbb{C}^{\times}\) such that
\[
\left.
T_{\mathbb{C}}
\right|_{\mathfrak{o}(1,3)_{\mathbb{C}}^{+}}
=
\lambda_{+}\,\mathrm{id}_{\mathfrak{o}(1,3)_{\mathbb{C}}^{+}},
\qquad
\left.
T_{\mathbb{C}}
\right|_{\mathfrak{o}(1,3)_{\mathbb{C}}^{-}}
=
\lambda_{-}\,\mathrm{id}_{\mathfrak{o}(1,3)_{\mathbb{C}}^{-}}.
\] Complex conjugation exchanges the two eigenspaces:
\[
\overline{
\mathfrak{o}(1,3)_{\mathbb{C}}^{+}
}
=
\mathfrak{o}(1,3)_{\mathbb{C}}^{-}.
\]
Since \(T_{\mathbb{C}}\) is the complexification of a real linear
operator, it commutes with complex conjugation. Hence, $\lambda_{-}
=
\overline{\lambda_{+}}.$ Write
\[
\lambda_{+}
=
a+\mathbf{i}b,
\qquad
\lambda_{-}
=
a-\mathbf{i}b,
\qquad
a,b\in\mathbb{R}.
\]
On \(\mathfrak{o}(1,3)_{\mathbb{C}}^{+}\), the operator $a\,\mathrm{id_{\mathfrak{o}(1,3)}}
+
b\,\star_{\mathfrak{o}}$ acts as multiplication by \(a+\mathbf{i}b\), whereas on
\(\mathfrak{o}(1,3)_{\mathbb{C}}^{-}\) it acts as multiplication by
\(a-\mathbf{i}b\). Therefore, $T_{\mathbb{C}}
=
a\,\mathrm{id}_{\mathfrak{o}(1,3)_{\mathbb{C}}}
+
b\,\star_{\mathfrak{o}},$ and, by restriction to the real form, $T
=
a\,\mathrm{id}_{\mathfrak{o}(1,3)}
+
b\,\star_{\mathfrak{o}}.$ Finally, since
\[
\star_{\mathfrak{o}}^{2}
=
-\mathrm{id}_{\mathfrak{o}(1,3)},
\] we have $\left(a\,\mathrm{id}_{\mathfrak{o}(1,3)}+b\,\star_{\mathfrak{o}}\right)
\circ
\left(a\,\mathrm{id}_{\mathfrak{o}(1,3)}-b\,\star_{\mathfrak{o}}\right)
=
\left(a^{2}+b^{2}\right)\mathrm{id}_{\mathfrak{o}(1,3)}.$ Thus, $T$ is invertible if and only if $a^{2}+b^{2}\neq0$. Its inverse is
\[
\left(
a\,\mathrm{id}_{\mathfrak{o}(1,3)}
+
b\,\star_{\mathfrak{o}}
\right)^{-1}
=
\frac{1}{a^{2}+b^{2}}
\left(
a\,\mathrm{id}_{\mathfrak{o}(1,3)}
-
b\,\star_{\mathfrak{o}}
\right).
\] The correspondence
\[
\begin{aligned}
\mathrm{Comm}(\operatorname{ad})
&\longrightarrow
\mathbb{C}^{\times},
\\
a\,\mathrm{id}_{\mathfrak{o}(1,3)}
+
b\,\star_{\mathfrak{o}}
&\longmapsto
a+\mathbf{i}b
\end{aligned}
\]
is bijective and preserves multiplication. Therefore, $\mathrm{Comm}(\operatorname{ad})
\cong
\mathbb{C}^{\times}.$ 
\end{proof}

\subsection{Final Description of
\texorpdfstring{$\mathrm{Aut}(\mathfrak{o}(\mathbf{Q}_{\eta}))$}
{Aut(o(Q eta))}}

Having established that
\[
\mathrm{Comm}(\operatorname{ad})
\cong
\mathbb{C}^{\times},
\]
we now prove that $\mathrm{Aut}\bigl(\mathfrak{o}(\mathbf{Q}_{\eta})\bigr)
\cong
\mathbb{C}^{\times}
\rtimes
\mathrm{Aut}\bigl(\mathfrak{o}(1,3)\bigr).$ We begin by identifying
\(\mathrm{Comm}(\operatorname{ad})\) with a subgroup of
\(\mathrm{Aut}(\mathfrak{o}(\mathbf{Q}_{\eta}))\).

\begin{Prop}
Let $T\in\mathrm{Comm}(\operatorname{ad}).$ Define $F_T:
\mathfrak{o}(\mathbf{Q}_{\eta})
\longrightarrow
\mathfrak{o}(\mathbf{Q}_{\eta})$ by
\[
F_T(P_0+\Pi P_1)
=
P_0+\Pi T(P_1).
\]
Then $F_T
\in
\mathrm{Aut}\bigl(\mathfrak{o}(\mathbf{Q}_{\eta})\bigr),
 \
F_T^{-1}
=
F_{T^{-1}}.$
Moreover, the map
\[
\mathrm{Comm}(\operatorname{ad})
\longrightarrow
\mathrm{Aut}\bigl(\mathfrak{o}(\mathbf{Q}_{\eta})\bigr),
\qquad
T\longmapsto F_T,
\]
is an injective group homomorphism.
\end{Prop}

\begin{proof}
The map \(F_T\) is even, since it preserves the parity:
\[
F_T(P_0)=P_0,
\qquad
F_T(\Pi P_1)=\Pi T(P_1).
\]
Moreover, it is invertible because \(T\) is invertible, and $F_T^{-1}
=
F_{T^{-1}}.$ Notice that
\[
T^{-1}\in\mathrm{Comm}(\operatorname{ad}).
\]
Indeed, from $T\circ\operatorname{ad}(P)
=
\operatorname{ad}(P)\circ T$ we obtain $T^{-1}\circ\operatorname{ad}(P)
=
\operatorname{ad}(P)\circ T^{-1}$ for every \(P\in\mathfrak{o}(1,3)\). It remains to verify that \(F_T\) preserves the Lie superbracket. Let
\[
P_0+\Pi P_1,
\quad
Q_0+\Pi Q_1
\in
\mathfrak{o}(\mathbf{Q}_{\eta}).
\]
Since \(T\) commutes with the adjoint representation, we have $T([P,Q])
=
[P,T(Q)]$ for every \(P,Q\in\mathfrak{o}(1,3)\). Therefore\[
\begin{aligned}
F_T\bigl(\llbracket P_0+\Pi P_1,Q_0+\Pi Q_1\rrbracket\bigr)
&=
F_T\bigl([P_0,Q_0]+\Pi[P_0,Q_1]-\Pi[Q_0,P_1]\bigr)\\
&=
[P_0,Q_0]+\Pi T\bigl([P_0,Q_1]-[Q_0,P_1]\bigr)\\
&=
[P_0,Q_0]+\Pi[P_0,T(Q_1)]-\Pi[Q_0,T(P_1)]\\
&=
\llbracket P_0+\Pi T(P_1),Q_0+\Pi T(Q_1)\rrbracket\\
&=
\llbracket F_T(P_0+\Pi P_1),F_T(Q_0+\Pi Q_1)\rrbracket.
\end{aligned}
\]
Thus, $F_T\bigl(\llbracket X,Y\rrbracket\bigr)
=
\llbracket F_T(X),F_T(Y)\rrbracket$ for all
\(X,Y\in\mathfrak{o}(\mathbf{Q}_{\eta})\). Hence, $F_T
\in
\mathrm{Aut}\bigl(\mathfrak{o}(\mathbf{Q}_{\eta})\bigr).$ Finally, for every
\(T,S\in\mathrm{Comm}(\operatorname{ad})\), $F_T\circ F_S
=
F_{T\circ S}.$ Therefore, \(T\mapsto F_T\) is a group homomorphism. It is injective
because \(F_T=\mathrm{id}_{\mathfrak{o}(\mathbf{Q}_{\eta})}\) implies \(T=\mathrm{id}_{\mathfrak{o}(1,3)}\).
\end{proof}

\begin{Thm}
Every automorphism of the Lie superalgebra
\(\mathfrak{o}(\mathbf{Q}_{\eta})\) is uniquely determined by a pair $(\varphi_{0},T)
\in
\mathrm{Aut}\bigl(\mathfrak{o}(1,3)\bigr)
\times
\mathrm{Comm}(\operatorname{ad}).$ More precisely, for
\[
\varphi_{0}
\in
\mathrm{Aut}\bigl(\mathfrak{o}(1,3)\bigr),
\qquad
T\in\mathrm{Comm}(\operatorname{ad}),
\]
the map $F_{\varphi_{0},T}:
\mathfrak{o}(\mathbf{Q}_{\eta})
\longrightarrow
\mathfrak{o}(\mathbf{Q}_{\eta}),$ defined by $F_{\varphi_{0},T}(P_{0}+\Pi P_{1})
=
\varphi_{0}(P_{0})
+
\Pi T\bigl(\varphi_{0}(P_{1})\bigr),$ 
is an automorphism of
\(\mathfrak{o}(\mathbf{Q}_{\eta})\), and every automorphism is obtained
uniquely in this way. We conclude that $\mathrm{Aut}\bigl(\mathfrak{o}(\mathbf{Q}_{\eta})\bigr)
\cong
\mathbb{C}^{\times}
\rtimes
\mathrm{Aut}\bigl(\mathfrak{o}(1,3)\bigr).$
\end{Thm}

\begin{proof}
Let $P_{0}+\Pi P_{1},
 \ 
Q_{0}+\Pi Q_{1}
\in
\mathfrak{o}(\mathbf{Q}_{\eta}).$ The map \(F_{\varphi_{0},T}\) is even and invertible because both
\(\varphi_{0}\) and \(T\) are invertible. We verify that it preserves
the Lie superbracket. Since \(\varphi_{0}\) is a Lie algebra
automorphism and \(T\in\mathrm{Comm}(\operatorname{ad})\), we have\[
\begin{aligned}
F_{\varphi_{0},T}
\bigl(\llbracket P_{0}+\Pi P_{1},Q_{0}+\Pi Q_{1}\rrbracket\bigr)
&=
F_{\varphi_{0},T}
\bigl([P_{0},Q_{0}]+\Pi[P_{0},Q_{1}]-\Pi[Q_{0},P_{1}]\bigr)\\
&=
\varphi_{0}([P_{0},Q_{0}])
+\Pi T\bigl(\varphi_{0}([P_{0},Q_{1}])-\varphi_{0}([Q_{0},P_{1}])\bigr)\\
&=
[\varphi_{0}(P_{0}),\varphi_{0}(Q_{0})]
+\Pi T\bigl([\varphi_{0}(P_{0}),\varphi_{0}(Q_{1})]
-[\varphi_{0}(Q_{0}),\varphi_{0}(P_{1})]\bigr)\\
&=
[\varphi_{0}(P_{0}),\varphi_{0}(Q_{0})]
+\Pi[\varphi_{0}(P_{0}),T(\varphi_{0}(Q_{1}))]\\
&\qquad
-\Pi[\varphi_{0}(Q_{0}),T(\varphi_{0}(P_{1}))]\\
&=
\llbracket
\varphi_{0}(P_{0})+\Pi T(\varphi_{0}(P_{1})),
\varphi_{0}(Q_{0})+\Pi T(\varphi_{0}(Q_{1}))
\rrbracket\\
&=
\llbracket
F_{\varphi_{0},T}(P_{0}+\Pi P_{1}),
F_{\varphi_{0},T}(Q_{0}+\Pi Q_{1})
\rrbracket.
\end{aligned}
\]
Therefore, $F_{\varphi_{0},T}
\in
\mathrm{Aut}\bigl(\mathfrak{o}(\mathbf{Q}_{\eta})\bigr).$ Conversely, let $F
\in
\mathrm{Aut}\bigl(\mathfrak{o}(\mathbf{Q}_{\eta})\bigr).$ Since \(F\) preserves parity, there exist $\varphi_{0}
\in
\mathrm{Aut}\bigl(\mathfrak{o}(1,3)\bigr),
 \ 
\varphi_{1}
\in
\mathrm{GL}\bigl(\mathfrak{o}(1,3)\bigr),$ such that
\[
F(P_{0})
=
\varphi_{0}(P_{0}),
\qquad
F(\Pi P_{1})
=
\Pi\varphi_{1}(P_{1}).
\]
As established above, the compatibility of \(F\) with the mixed
superbracket implies that $T
:=
\varphi_{1}\circ\varphi_{0}^{-1}
\in
\mathrm{Comm}(\operatorname{ad}).$ Therefore, $\varphi_{1}
=
T\circ\varphi_{0},$ and hence $F
=
F_{\varphi_{0},T}.$ This expression is unique. Indeed, if $F_{\varphi_{0},T}
=
F_{\psi_{0},S},$ then restriction to the even part gives $\varphi_{0}
=
\psi_{0}.$ Restriction to the odd part then gives $T\circ\varphi_{0}
=
S\circ\varphi_{0}.$ Since \(\varphi_{0}\) is invertible, it follows that $T=S.$ Therefore,
\[
\mathrm{Aut}\bigl(\mathfrak{o}(\mathbf{Q}_{\eta})\bigr)
\cong
\mathrm{Comm}(\operatorname{ad})
\rtimes
\mathrm{Aut}\bigl(\mathfrak{o}(1,3)\bigr).
\]
Using $\mathrm{Comm}(\operatorname{ad})
\cong
\mathbb{C}^{\times},$ we finally obtain $\mathrm{Aut}\bigl(\mathfrak{o}(\mathbf{Q}_{\eta})\bigr)
\cong
\mathbb{C}^{\times}
\rtimes
\mathrm{Aut}\bigl(\mathfrak{o}(1,3)\bigr).$ \end{proof} In particular, the restriction homomorphism
\[
\mathrm{res}(\mathfrak{o}(\mathbf{Q}_{\eta}))_{0}:
\mathrm{Aut}\bigl(
\mathfrak{o}(\mathbf{Q}_{\eta})
\bigr)
\longrightarrow
\mathrm{Aut}\bigl(\mathfrak{o}(1,3)\bigr),
\]
defined by $\mathrm{res}_{0}(F_{\varphi_{0},T})
=
\varphi_{0},$ is surjective. Indeed, every $\varphi_{0}
\in
\mathrm{Aut}\bigl(\mathfrak{o}(1,3)\bigr)$ admits the extension $F_{\varphi_{0},\mathrm{id}}
\in
\mathrm{Aut}\bigl(
\mathfrak{o}(\mathbf{Q}_{\eta})
\bigr).$ Therefore, the Lie superalgebra
$\mathfrak{o}(\mathbf{Q}_{\eta})$ imposes no obstruction at the level of
the restriction homomorphism: every automorphism of the even Lie
algebra $\mathfrak{o}(1,3)$ extends to an automorphism of
$\mathfrak{o}(\mathbf{Q}_{\eta})$. In this precise sense, the
supersymmetrization preserves the full automorphism geometry of
$\mathfrak{o}(1,3)$.

\section*{Funding, Conflict of Interest, and Data Availability}

This work was supported by a doctoral scholarship from the
Secretaría de Ciencia, Humanidades, Tecnología e Innovación
(Secihti), scholarship no.~848752. The author declares that there is
no conflict of interest. Data sharing is not applicable to this
article, as no datasets were generated or analyzed during the course
of this research.


\begin{thebibliography}{99}

\bibitem{BartocciBruzzoHernandez}
\textsc{Bartocci, C., Bruzzo, U. and Hernández-Ruipérez, D.},
\textit{The Geometry of Supermanifolds},
Mathematics and Its Applications, vol.~71,
Kluwer Academic Publishers, Dordrecht, 1991.

\bibitem{Batchelor}
\textsc{Batchelor, M.},
\textit{The Structure of Supermanifolds},
\textit{Transactions of the American Mathematical Society}
\textbf{253} (1979), 329--338.

\bibitem{Berezin}
\textsc{Berezin, F. A.},
\textit{Introduction to Superanalysis},
D.~Reidel Publishing Company, Dordrecht, 1987.

\bibitem{Berezin2}
\textsc{Berezin, F. A.},
\textit{The Method of Second Quantization},
Academic Press, New York, 1966.

\bibitem{Boyer-SanchezValenzuela}
\textsc{Boyer, C. P.; Sánchez-Valenzuela, O. A.},
\textit{Lie Supergroup Actions on Supermanifolds},
\textit{Transactions of the American Mathematical Society}
\textbf{323} (1991), no.~1, 151--175.

\bibitem{Bump}
\textsc{Bump, D.}
\textit{Lie Groups}.
Second edition, Graduate Texts in Mathematics, vol.~225,
Springer, New York, 2013.
DOI: 10.1007/978-1-4614-8024-2.

\bibitem{Fioresi}
\textsc{Carmeli, C.; Caston, L.; Fioresi, R.},
\textit{Mathematical Foundations of Supersymmetry},
EMS Series of Lectures in Mathematics,
European Mathematical Society Publishing House, Zürich, 2011.

\bibitem{Frankel}
\textsc{Frankel, T.}
\textit{The Geometry of Physics: An Introduction}.
Third edition, Cambridge University Press, Cambridge, 2012.
DOI: 10.1017/CBO9781139061377.

\bibitem{Green}
\textsc{Green, P.},
\textit{On Holomorphic Graded Manifolds},
\textit{Proceedings of the American Mathematical Society}
\textbf{85} (1982), no.~4, 587--590.
\url{https://doi.org/10.2307/2044071}.

\bibitem{JiPapadopoulos}
\textsc{Ji, L.; Papadopoulos, A.} (eds.),
\textit{Sophus Lie and Felix Klein: The Erlangen Program and Its
Impact in Mathematics and Physics},
IRMA Lectures in Mathematics and Theoretical Physics, vol.~23,
European Mathematical Society Publishing House, Zürich, 2015.

\bibitem{KosmannSchwarzbachNoether}
\textsc{Kosmann-Schwarzbach, Y.},
\textit{The Noether Theorems: Invariance and Conservation Laws in the
Twentieth Century},
translated by B.~E. Schwarzbach,
Sources and Studies in the History of Mathematics and Physical
Sciences, Springer, New York, 2011.
\url{https://doi.org/10.1007/978-0-387-87868-3}.

\bibitem{Kostant}
\textsc{Kostant, B.},
\textit{Graded Manifolds, Graded Lie Theory, and Prequantization},
in \textit{Differential Geometrical Methods in Mathematical Physics},
Lecture Notes in Mathematics, vol.~570,
Springer-Verlag, Berlin, 1977, 177--306.

\bibitem{Leites}
\textsc{Leites, D. A.},
\textit{Introduction to the Theory of Supermanifolds},
\textit{Russian Mathematical Surveys}
\textbf{35} (1980), no.~1, 1--64.


\bibitem{Manin}
\textsc{Manin, Y. I.},
\textit{Gauge Field Theory and Complex Geometry},
Springer-Verlag, Berlin--Heidelberg, 1988.


\bibitem{Meinrenken}
\textsc{Meinrenken, E.}
\textit{Clifford Algebras and Lie Theory}.
Ergebnisse der Mathematik und ihrer Grenzgebiete, vol.~58,
Springer, Berlin, Heidelberg, 2013.
DOI: 10.1007/978-3-642-36216-3.



\bibitem{PenicheSalgadoSanchez}
\textsc{Peniche, R.; Salgado, G.; Sánchez-Valenzuela, O. A.},
\textit{On Natural Superhomogeneous Models for Minkowski
Superspacetime},
\textit{Annales Henri Poincaré}
\textbf{10} (2010), 1605--1610.
\url{https://doi.org/10.1007/s00023-010-0023-x}.

\bibitem{PenOasv}
\textsc{Peniche, R.; Sánchez-Valenzuela, O. A.},
\textit{On Heisenberg-Like Supergroup Structures},
\textit{Annales Henri Poincaré}
\textbf{10} (2010), 1395--1417.

\bibitem{SalgadoSanchezValenzuela}
\textsc{Salgado, G. and Sánchez-Valenzuela, O. A.},
\textit{Lie Superalgebras Based on $\mathfrak{gl}_{n}$ Associated to the
Adjoint Representation, and Invariant Geometric Structures Defined on Them},
\textit{Communications in Mathematical Physics}
\textbf{241} (2003), 505--518.

\bibitem{OASV}
\textsc{Sánchez-Valenzuela, O. A.},
\textit{Linear Supergroup Actions. I: On the Defining Properties},
\textit{Transactions of the American Mathematical Society}
\textbf{307} (1988), no.~2.

\bibitem{Varadarajan}
\textsc{Varadarajan, V. S.},
\textit{Supersymmetry for Mathematicians: An Introduction},
Courant Lecture Notes in Mathematics, vol.~11,
New York University, Courant Institute of Mathematical Sciences,
New York, and American Mathematical Society, Providence, RI, 2004.

\bibitem{Vishnyakova}
\textsc{Vishnyakova, E. G.},
\textit{On Complex Lie Supergroups and Split Homogeneous
Supermanifolds},
\textit{Transformation Groups}
\textbf{16} (2011), no.~1, 265--285.
\url{https://doi.org/10.1007/s00031-010-9114-5}.

\bibitem{WardWells}
\textsc{Ward, R. S.; Wells, R. O., Jr.}
\textit{Twistor Geometry and Field Theory}.
Cambridge Monographs on Mathematical Physics,
Cambridge University Press, Cambridge, 1990.
DOI: 10.1017/CBO9780511524493.

\bibitem{Warner}
\textsc{Warner, F. W.},
\textit{Foundations of Differentiable Manifolds and Lie Groups},
Springer-Verlag, New York, 1983.

\bibitem{WeinbergI}
\textsc{Weinberg, S.}
\textit{The Quantum Theory of Fields. Vol.~I: Foundations}.
Cambridge University Press, Cambridge, 1995.
DOI: 10.1017/CBO9781139644167.


\bibitem{WeylGroups}
\textsc{Weyl, H.}
\textit{The Theory of Groups and Quantum Mechanics}.
Translated from the second revised German edition by H.~P.~Robertson.
Dover Publications, New York, 1950.

\end{thebibliography}
\end{document}